\documentclass[11pt]{amsart}

\usepackage{fullpage} 
\usepackage{mathrsfs} 
\usepackage{amsmath, amssymb, amsthm}
\usepackage{tikz-cd} 
\usepackage{hyperref}
\hypersetup{colorlinks=true,linkcolor=.,citecolor=black,urlcolor=black}

\usepackage[alphabetic]{amsrefs}
\usepackage[title]{appendix}
\usepackage{geometry}
\numberwithin{equation}{section}

\theoremstyle{definition}
\theoremstyle{definition}

\newcommand{\dist}{{\text {dist}}}

\def\fnum{equation}
\newtheorem{Thm}[\fnum]{Theorem}
\newtheorem{Cor}[\fnum]{Corollary}
\newtheorem{Key Lemma}[\fnum]{Key Lemma}

\newtheorem{Lem}[\fnum]{Lemma}
\newtheorem{Claim}[\fnum]{Claim}

\newtheorem{Rem}[\fnum]{Remark}
\newtheorem{Pro}[\fnum]{Proposition}

\newcommand{\RR}{\mathbb R}

\newcommand{\cA}{\mathcal{A}}

\newcommand{\cC}{\mathcal{C}}

\newcommand{\cE}{\mathcal{E}}

\newcommand{\cH}{\mathcal{H}}

\newcommand{\cL}{\mathcal{L}}

\newcommand{\cS}{\mathcal{S}}

\newcommand{\ep}{\varepsilon}

\newcommand{\na}{\nabla}
\newcommand{\la}{\langle}
\newcommand{\ra}{\rangle}
\newcommand{\spt}{\text{spt}}
\newcommand{\Sing}{\text{Sing}}

\title[Cylindrical Simons cones]{Cylindrical Simons cones\\at singular points and at infinity}
\author{Yiqi Huang and Xinrui Zhao}
\date{October 2024}
\address{MIT, Dept. of Math., 77 Massachusetts Avenue, Cambridge, MA 02139-4307}\address{Department of Mathematics, Yale University, 219 Prospect St, Floors 7–9
New Haven, CT 06511}
\email{yiqih777@mit.edu} 
\email{xinrui.zhao@yale.edu}

\date{\today}

\begin{document}
	\begin{abstract}
We prove rigidity and uniqueness of the cylindrical quadratic cones $C_{3,3}\times \mathbb{R}^k$ and $C_{2,4}\times\mathbb{R}^k$ as multiplicity-one tangent cones of stationary integral varifolds for any $k\ge 1$ and in any codimension, both at singular points and at infinity. At these singularities, we obtain the sharp logarithmic rate of convergence and prove that those singular points are contained in countably many $k$-dimensional $C^1$ graphs without discarding any exceptional subset. At infinity, we rule out a leading term of degree one, obtain a power rate of convergence and characterize the leading term of the graph expansion. Unless the varifold is a translation of a Hardt-Simon leaf times $\mathbb{R}^k$, the maximum distance to the cylinder in $B_R$ grows either like $R^{1/3}$ or like $R^{2/3}$.

\end{abstract}

\maketitle

\begingroup
\setcounter{tocdepth}{1}
\tableofcontents
\endgroup

\section{Introduction}

\subsection{Background}

The uniqueness of tangent cones is a fundamental question in understanding the regularity and properties of minimal hypersurfaces. More precisely, given a stationary integral $n$-varifold $M$ and $p\in  \text{spt } M$, the monotonicity formula and compactness imply that for any sequence of rescalings $\rho_j^{-1}(M-p)$ with $\rho_j\to0$, there is a subsequence $j_k$ and a minimal cone $C$ such that 
\begin{align*}
    \rho_{j_k}^{-1}(M-p)\to C\,\,\text{as varifolds.} 
\end{align*}

The uniqueness problem asks whether this limit is independent of the choice of rescalings ${\rho_{j_k}}$. Uniqueness of the tangent cone, together with the quantitative control of the convergence rate, is a basic step toward understanding the regularity of $M$ near $p$. 

The first results on the uniqueness in this setting is due to Allard-Almgren \cite{AA81}, who showed that if a multiplicity-one tangent cone is smooth away from the vertex and all degree-one Jacobi fields satisfy an integrability assumption, then it is the unique tangent cone at this point. Later Simon \cite{S83a}  removed the integrability requirement using an infinite dimensional {\L}ojasiewicz inequality. Note that the smoothness of the link is essential to these arguments, as Allard's regularity theorem \cite{A72} would imply that sufficiently close hypersurfaces can be represented as normal graphs on annuli of such cones,  and the question can be studied through an equation on the smooth cross-section. 

However, the situation changes for  a cylindrical cone $C\times \RR^k$, where $C$ is a non-flat minimal cone and smooth away from the origin. Note that its singular set is $\{0\}\times \RR^k$ and $C\times \RR^k$'s link is a spherical suspension of the link of $C$, which in general is not smooth. Thus the previous theorems do not apply. Although Allard regularity theorem \cite{A72} still gives the graphical control away from  $\{0\}\times \RR^k$, but it does not control the behavior of the minimal hypersurface uniformly as it approaches $\{0\}\times \RR^k$. A central difficulty is therefore to exclude concentration of the deviation from $C\times \RR^k$ when approaching  $\{0\}\times \RR^k$.  Simon's work on cylindrical tangent cones and singular sets \cite{S93} and \cite{S94} developed a framework to address this difficulty and the key technique is a non-concentration estimate. In particular in \cite{S94}, Simon showed the uniqueness under additional assumptions on $C$ and its Jacobi fields. See also \cite{Sz26}*{Theorem 1.2} for a formulation with arbitrary $k\geq 1$.

Among cylindrical cones, the products of quadratic cones with Euclidean spaces are closely related to the dimension bound for the singular set of area-minimizing hypersurfaces. More precisely, for integers $p,q\geq 1$, define
\begin{align*}
    C_{p,q} := \{(x,z)\in\RR^{p+1}\times \RR^{q+1}\,:\,q|x|^2=p|z|^2\}.
\end{align*}
Its link is $S^p(\sqrt{\frac{p}{p+q}})\times S^q(\sqrt{\frac{q}{p+q}})\subset S^{p+q+1}.$

By Simons \cite{S68} and Federer \cite{F70}, the singular set of an $n$-dimensional area-minimizing hypersurface has Hausdorff dimension at most $n-7$. The Simons cone $C_{3,3}$ and the cone $C_{2,4}$ are area-minimizing in $\RR^8$ by Bombieri-De Giorgi-Giusti \cite{BDG69} and Simoes \cite{S74}, respectively. Thus for $n=7+k$ both give equality in this estimate,
\begin{align*}
    \Sing(C_{3,3}\times\RR^k) = \Sing(C_{2,4}\times\RR^k)=\{0\}\times\RR^k.
\end{align*}
More generally, at a point of the top stratum, some tangent cone splits off $\RR^k$ and the remaining factor is a seven-dimensional area-minimizing cone in $\RR^8$. The cones $C_{3,3}$ and $C_{2,4}$ are the only known nonflat area-minimizing hypercones in $\RR^8$. Whether they exhaust all such cones is a fundamental open problem. This is why the uniqueness question for these two cones arises in every dimension $n\geq 8$. For other minimizing cones see for example \cites{L72,D04}.

For $p+q\geq 7$, Simon's result applies to $C_{p,q}\times\RR^k$. For the two seven-dimensional cones above, the Jacobi field assumption fails. Indeed, some cubic polynomial is a degree-one Jacobi field which does not come from a rotation.

The breakthrough on this question is given by Sz\'ekelyhidi \cite{Sz26}, where he showed the uniqueness of $C_{3,3}\times \RR$ as a multiplicity-one tangent cone of integral stationary varifolds in $\RR^9$. Building on this approach, Firester-Tsiamis-Wang \cite{FTW26} showed that $C_{2,4}\times \RR$ also has uniqueness by a refined asymptotic analysis of the Hardt-Simon leaves for $C_{2,4}$.  For $k\geq 2$ the key difficult is due to the singular set of the link which has positive dimension. We explain in Section \ref{s:difficulty} how the behavior near this set enters the proofs.

\subsection{Main results}

The first main theorem of this paper is the uniqueness of these two cylindrical cones $C_{3,3}\times \RR^k$ and $C_{2,4}\times \RR^k$ as tangent cones for arbitrary $k\geq 2$, and in arbitrary codimensions.

Let $\cC$ be either $C_{3,3}\times \RR^k$ or $C_{2,4}\times \RR^k$. Set $\Theta_M(\rho)=\mu_M(B_\rho(0))/(\omega_n\rho^n)$ be the volume ratio of some stationary varifold.  

\begin{Thm}\label{t:main}
Let $M$ be a stationary integral $n$-varifold in a neighborhood of the origin in $\RR^{n+1+l}$. If $\cC$ occurs as a multiplicity-one tangent cone of $M$ at the origin, then it is the unique tangent cone there. Moreover, there exists some constant $C_M>0$ such that
\begin{align*}
    0\leq\Theta_M(\rho)-\Theta_\cC&\leq C_M(-\log\rho)^{-7}\label{e:introvolume}.
\end{align*}
\end{Thm}

For $p+q>6$, the proof is section \ref{s:codim} also gives uniqueness in arbitrary codimension with a power rate of volume ratio; see Remark \ref{r:largercones}.
Combined with \cites{S94, Sz26, FTW26}, this gives uniqueness of multiplicity-one tangent cones of the form $C_{p,q}\times\RR^k$ for any stationary integral varifold in arbitrary codimensions whenever $C_{p,q}$ is area-minimizing.

The exponent $7$ above is optimal. In a forthcoming paper we will construct a minimal hypersurface with an isolated singularity at the origin and tangent cone $C_{3,3}\times\RR$ such that
\begin{align*}
    C^{-1} (-\log\rho)^{-7} \leq \Theta_M(\rho)-\Theta_{C_{3,3} \times\RR} \leq C(-\log\rho)^{-7}
\end{align*}
for some $C>0$ and all sufficiently small $\rho$. Taking products with $\RR^{k-1}$ gives examples for every $k\geq 1$. See \cite{Sz} for similar examples with polynomial convergence. 

We also prove rigidity of $\cC$ among stationary integral cones. As in Section \ref{s:rigidity}, let $\mathbf d_{B_1}$ be a metric inducing weak convergence of varifolds in $B_1$.

\begin{Thm}\label{t:rigidity}
There exists $\ep>0$ such that if $M$ is a stationary integral $n$-cone in $\RR^{n+1+l}$ with
\begin{align*}
    \mathbf d_{B_1}(M,\cC)<\ep,
\end{align*}
then $M$ is a rotation of $\cC$.
\end{Thm}

As a consequence of uniqueness and the convergence rate, we get a finer description of the singular set. Let $M$ be a stationary integral $n$-varifold in an open subset of $\RR^{n+1+l}$ and denote by $\cS$ the set of points where, up to rotation, either $C_{3,3}\times\RR^k$ or $C_{2,4}\times\RR^k$ occurs as a multiplicity-one tangent cone.

\begin{Thm}\label{t:intro-singular}
$\cS$ is contained in countably many $k$-dimensional $C^1$ graphs. Moreover, for some $\beta>0$ and $k$-dimensional $C^{1,\beta}$ graphs $G_j$, the following holds: suppose $M$ is an area-minimizing hypersurface, assuming that at each interior singular point where some tangent cone splits off $\RR^{k}$, one of the above two cones occurs, then
\begin{align*}
    \Sing(M)\subset E\cup\bigcup_{j=1}^\infty G_j,\quad \dim_{\cH}E\leq k-1.
\end{align*}
\end{Thm}

Recall that in \cites{S93,NV20} the rectifiability structure was obtained with estimate $\cH^k(E) = 0$. Here we improve the dimension estimate assuming these two cylindrical Simons cone are the singularity models on the top stratum. 

Lastly we prove the uniqueness of these two cones at infinity, and furthermore characterize the leading term of the graph expansion at infinity.

\begin{Thm}\label{t:infty}
    Let $M$ be a stationary integral $n$-varifold in $\RR^{n+1+l}$. Suppose $s_i^{-1}M \to \cC$ with multiplicity one for some $s_i \to \infty$. Then $\cC$ is the unique tangent cone at infinity. Moreover, for sufficiently large $R$, we have
    \begin{equation*}
        \sup_{Y\in (R^{-1}M)\cap B_1} \dist(Y, \cC) \le C_MR^{-1/3}, \quad 0\le \Theta_\cC - \Theta_M(R) \le C_M R^{-2}.
    \end{equation*}
After a translation, $M\subset \RR^{n+1}$ and exactly one of the following holds. Let $u_R(x,y)$ denotes the normal graph function of $R^{-1}M$ over $C\times \RR^k$, $r=|x|$ and the convergence is in $C^{\infty}_{loc}$ away from $\{r=0\}$ as $R\to \infty$.
\begin{enumerate}
    \item $M = H_{a} \times \RR^k$ and $R^3 u_R \to a/r^2$ for some $a\in \RR$, where $H_a$ is the Hardt-Simon leaf in \eqref{e:leave coeff}. 
    \item For some nonzero linear function $P_1$ on $\RR^k$, we have
    \begin{equation*}
        R^2 u_R(x,y) \to \frac{P_1(y)}{r^2}, \quad C_M^{-1} R^{1/3} \le  \sup_{Y\in M\cap B_R} \dist(Y, \cC)  \le C_MR^{1/3}.
    \end{equation*}
    \item For some nonzero homogeneous quadratic polynomial $P_2$ on $\RR^k$, we have
    \begin{equation*}
        R u_R(x,y) \to \frac{P_2(y)}{r^2}- \frac{\Delta_y P_2}{6}, \quad C_M^{-1} R^{2/3} \le  \sup_{Y\in M\cap B_R} \dist(Y, \cC)  \le C_MR^{2/3}.
    \end{equation*}
\end{enumerate}
\end{Thm}

In particular, if $ \sup_{Y\in M\cap B_R} \dist(Y, \cC)  = o(R^{1/3})$, then $M$ is a translation of $H_a \times \RR^k \times \{0\}$. Simon \cite{S21} and Edelen-Sz\'ekelyhidi \cite{ES24} proved Liouville theorems for hypersurfaces on one side of a cylinder. Here $M$ may cross the cylinder. For $C_{3,3} \times \RR$, the entire graph of Bombieri-De Giorgi-Giusti \cite{BDG69} and the example of Halavati-Spolaor \cite{HaSp26} realize (ii) and (iii) respectively, see Remark \ref{r:inftyexamples}.

The nonzero limits in (i)--(iii) have degrees $-2,-1,0$ respectively. The main point is to rule out a leading term of degree one. Indeed, for any homogeneous cubic polynomial $P$, the Jacobi field $\Phi_P$ in \eqref{e:non-int-Jac} satisfies $R^{-1}\Phi_P(RX)= \Phi_P(X)$. Thus convergence to $\cC$ alone does not exclude a term of the form $(\log R)^{-3}\Phi_P$. We show that the sign of the boundary term which gives the logarithmic rate at a singular point rules out this possibility at infinity. 

\subsection{Difficulties and strategy}\label{s:difficulty}

To understand more on the difficulty for $k\geq 2$, let us denote $(x,y)\in C\times \RR^k,\,|x|=r$ and recall that there are degree one Jacobi fields $\Phi_P(x,y)$ over $C\times \RR^k$, where $P$ is a homogeneous degree three polynomial such that
\begin{align}\label{e:non-int-Jac}
    \Phi_P(x,y)=\frac{P(y)}{r^2}-\frac{1}{6}\Delta_yP(y).
\end{align}
Note that when $k=1$, this family of Jacobi fields is spanned by $\Phi_{y^3}=\frac{y^3}{r^2}-y$, while when $k\geq 2$, the dimension is ${\binom{k+2}3}>1$. Also these are the only degree one Jacobi fields satisfying $\|r^2\Phi\|_{L^\infty({B_1})}<\infty$ besides rotations. Dealing with these non-integrable degree one Jacobi fields is the main difficulty in proving uniqueness of tangent cone.

Recall that Hardt-Simon \cite{HS85} constructed foliations using smooth minimal hypersurfaces on two sides of $C$, which play a central role in understanding hypersurfaces close to $C$. This picture is further illustrated by the asymptotic classification of Simon-Solomon \cite{SS86} and the regularity theory of \cite{ES23}. See also \cite{M17} and one-sided rigidity results for cylinders in \cite{ES24}.

Write $H_a$ for the Hardt-Simon leaf whose graph function has leading term $ar^{-2}$, with $H_0=C$. For $C_{3,3}\times\RR$, Sz\'ekelyhidi \cite{Sz26} smoothed the link near the two singular points by gluing in the two Hardt-Simon leaves and constructed minimal hypersurfaces on annuli for comparison. When $k\geq 2$, the singular set of the link is $S^{k-1}$, see \cite{Sz26}*{Remark 7.7}. In particular, since $P$ is odd, there is always some $y\in S^{k-1}$ with $P(y)=0$. Gluing in $H_{P(y)}$ would still give a singular link as $H_0=C$ is the Simons cone.

Our idea is to compute the obstruction directly on the minimal hypersurface without modifying the link. Let us first consider the hypersurface case. Recall that $x\in H_{a(x)}$. Suppose $|a(x)|\leq Cd_i$ on a fixed annulus of the rotated rescalings $M_i$, where $d_i\to0$. If the drop in the volume ratio is
$o(d_i^2)$, passing to a subsequence we get
\begin{align*}
    u_i/d_i\to u_0,\quad Lu_0=0, \quad u_0-\rho \partial_\rho u_0=0
\end{align*}
away from the axis by the monotonicity formula. Thus after a further rotation we may assume
\begin{align*}
    u_0=\Phi_P=\frac{P(y)}{r^2}-\frac16\Delta_yP.
\end{align*}
Here $P\ne 0$ by the minimizing property of $d_i$ and the non-concentration estimate in \cites{ES24,Sz26}. As $r^2\Phi_P\to P(y)$ when $r\to0$, one would expect $M_i$ to look like $H_{d_iP(y)}\times\RR^k$ near $(0,y)$. Indeed, for any $y_i\to y$ with $(0,y)$ in the annulus, we prove in Propositions \ref{p:boundary-behavior} and \ref{p:codimgraph} that
\begin{align*}
    d_i^{-1/3} (M_i-(0,y_i)) \to H_{P(y)} \times\RR^k.
\end{align*}

Let us multiply the minimal surface equation by $\Phi_P$ and integrate by parts on $\{r>A_0d_i^{1/3}\}$ for $A_0$ sufficiently large. In the boundary term
\begin{align*}
    \int_{r=A_0d_i^{1/3}}\chi(\rho) (\partial_r u_i\cdot\Phi_P-u_i\cdot\partial_r\Phi_P),
\end{align*}
the leading terms of order $r^{-2}$ in $u_i$ and $\Phi_P$ cancel. Recall that the graph functions $h_{\pm}$ of $H_{\pm}$ satisfy
\begin{align*}
    h_1(r) = r^{-2} + b_+ r^{-3}+ O(r^{-5}), \quad h_{-1}(r)=- r^{-2} -b_-r^{-3}+O(r^{-5}).
\end{align*}
Since $P(-y)=-P(y)$, adding the contributions from $y$ and $-y$ gives, up to a positive constant, the leading term
\begin{align*}
    -\frac{b_++b_-}{2}d_i^{\frac43} \int_{S^{k-1}}|P(y)|^{\frac73}>0,
\end{align*}
where $b_++b_-<0$ by \cite{Sz26} for $C_{3,3}$ and \cite{FTW26} for $C_{2,4}$. On the other hand, the term coming from the radial cutoff involves $u_i-\rho\partial_\rho u_i$, which vanishes identically for cones. This gives the rigidity.

\emph{Motivation from the PDE-ODI principle.}
Next let us give a formal calculation motivated by the PDE-ODI principle of Bamler-Lai \cite{BL25}, which can also explain the exponent $7$ in the convergence rate. For simplicity fix $P$ and suppose
\begin{align*}
    u(\rho,\theta) \approx \rho A(t)\phi(\theta),\quad t=-\log\rho,\quad \theta=X/\rho,\quad  \phi(\theta)=\Phi_P(\theta).
\end{align*}
Since $L\Phi_P=0$, a direct calculation gives
\begin{align*}
    \rho L(\rho A(t)\phi)=(A''-nA')\phi.
\end{align*}
Testing against $\Phi_P$ as above, we expect for $A>0$,
\begin{align*}
    A''-nA'+CbA^{\frac43}\approx0,\quad  b=\frac{b_++b_-}{2}<0.
\end{align*}
If $A$ decays slowly, ignoring the higher order term $A''$ gives
\begin{align*}
    -A'\approx CA^{\frac43},
\end{align*}
so $A(t)\approx Ct^{-3}$ and $-A'(t)\approx Ct^{-4}$. Since $(u-\rho\partial_\rho u)/\rho\approx A'(t)\cdot\phi$, the monotonicity formula suggests
\begin{align*}
    \Theta_M(\rho)-\Theta_\cC\approx C\int_{-\log\rho}^\infty |A'(t)|^2dt \approx C\int_{-\log\rho}^\infty t^{-8}dt=\frac{C}{7}(-\log\rho)^{-7}.
\end{align*}

In the proof we argue in the reverse order, using the change of $\Theta_M$ to control the degree one component. Here the cubic may vary with the scale. Fix $Q$ large and set $E_i=\Theta_M(Q^{-i})-\Theta_\cC$ and $\cE_i=E_{i-1}-E_i$. Monotonicity bounds the cutoff term by $C\cE_i^{1/2}$. Combining this with an area estimate gives, for $d_i$ as in \eqref{d:di-1} and \eqref{d:di-2} and $d_{i-1}+d_{i+1}\leq4d_i$,
\begin{align*}
    d_i^{4/3}\leq C\cE_i^{1/2},\quad
    E_i\leq C(d_i\cE_i^{1/2}+d_i^{7/3}).
\end{align*}
See Propositions \ref{p:lower-bound} and \ref{p:upper-bound}. Thus $E_i^{8/7}\leq C(E_{i-1}-E_i)$ at these scales. Accounting for the remaining scales in Section \ref{s:unique}, we get $E_i\leq C_Mi^{-7}$ and $\sum_i d_i<\infty$. The latter gives convergence of the rotations.

\emph{Higher codimension.} We follow the idea of Colding-Minicozzi \cites{CM20,CM23} where they consider the mean curvature flow in higher codimensions. Let $V$ be the $(n+1)$-subspace spanned by the cone $\cC$. The coordinate functions $w$ perpendicular to $V$ are harmonic on $M$. Since any homogeneous harmonic function of degree one on $\cC$ bounded on the link is linear, after a suitable rotation we get $\sup_{M\cap B_\rho} |w| \leq C_M \rho^{1+\alpha}$ for some $\alpha>0$. By projecting onto $V$, the only additional term in the minimal surface equation is of order $O(|Dw|^2|A|)$, which can be controlled by the above power estimate, see Section \ref{s:codim}.

\emph{The singular set.} The main idea is to compare the tangent cones at two nearby points of $\cC$. This gives control of their axes and hence the $C^1$ covering. Using the same argumenets, the power convergence rate will imply $C^{1,\beta}$ graph covering. At each remaining point, along any sequence of scales, we can pass to a subsequence with a nonzero cubic $P$ as above. If singular points $(x_i,y_i,w_i)$ converge to $(0,y,0)$ in these rescalings, then $|x_i|+|w_i|\leq C d_i^{1/3}$ by the graph estimates. Thus $P(y)=0$, since otherwise $H_{P(y)}$ is smooth and the convergence at scale $d_i^{1/3}$, which contradicts Allard regularity. Therefore, the limiting singular points lie in the zero set of a nonzero cubic polynomial on the axis. This gives the dimension bound $k-1$.

\emph{Tangent cones at infinity.} Here the sign of the boundary integral is essential. If power decay fails, we show that the norm of the cubic component is strictly increasing on successive annuli towards infinity. This contradicts its convergence to zero. After a translation, a leading term of degree $0$ or $-1$ gives growth of order $R^{2/3}$ or $R^{1/3}$, respectively, for the maximum distance to $\cC$ in $B_R$. If both terms vanish, the leaf parameter tends to a constant $a$ at infinity. The maximum principle then gives $M=H_a\times\RR^k$ in $V$.

\subsection{Related research}

For isolated singularities, Adams-Simon \cite{AS88} studied the convergence rates in the non-integrable case and constructed examples of slow convergence. See also \cites{ESV19,ESV24} for the logarithmic epiperimetric inequalities. See also the uniqueness of certain cylindrical singularities in other geometric equations, such as exact special Lagrangians \cite{CL23}, Einstein metrics \cite{HO25} and mean curvature flow \cites{CM15a,CM23}. For related results on the structure of the singular set see \cites{S93,S95,CM15b,NV20}.

For more discussion on uniqueness, regularity theory and examples, see for example \cites{W83,DLSS17,LZ21,CES22,CL23,DLMS23,S23,EM24,MPSS24,LW25,LZZ25,Y26,MP26,CMS26}.

\subsection*{Acknowledgment}
The authors are very grateful to Tobias Colding for his invaluable support and encouragement throughout this project. Xinrui Zhao would also like to thank Lu Wang for her support and several invaluable discussions. During the project, Yiqi Huang is supported by a Simons Dissertation Fellowship, and Xinrui Zhao was supported by NSF Grant DMS 1812142, NSF Grant DMS 1811267 and NSF Grant DMS 2104349.

\subsection*{AI disclosure}
The authors have been working on this problem since the beginning of 2026 and developed the main ideas and arguments independently. In preparing this manuscript, the authors used AI tools to help check the arguments, identify and correct errors, and assist with the exposition of parts of the paper, particularly Section \ref{s:infty} and the Appendices. The authors take full responsibility for the mathematical content of the paper.

\section{Preliminary}

In this section, let us recall the notation for Hardt-Simon leaves and prove some lemmas used in the following sections.

Let $C=C_{3,3}$, $\cC=C\times \RR^k$ and $\Gamma(C)=C \cap S^7$. For $X=(x,y)= (r\theta,y)\in \cC$, denote
\begin{equation*}
    r=|x|, \quad \rho=|X|=(r^2+|y|^2)^{1/2},\quad
 d\mu_{\cC}=r^6 dr d\mu_{\Gamma(C)} dy .
\end{equation*}
Since $|A_C|^2=6r^{-2}$, the Jacobi operator on $\cC$ is
\begin{equation*}
    L= \Delta_{\cC}+\frac6{r^2} =\partial_{rr} +\frac6r\partial_r + \frac{\Delta_{\Gamma(C)}+6}{r^2}+ \Delta_y, \quad Lr^\gamma=(\gamma+2)(\gamma+3)r^{\gamma-2}.
\end{equation*}

Recall that by Hardt-Simon \cite{HS85}, the two components of $\RR^8\setminus C$ are foliated by dilations of two smooth area-minimizing hypersurfaces $H_+$ and $H_-$. They are invariant under $O(4)\times O(4)$ and are interchanged by switching the factors. Choose $\nu_C$ pointing towards $H_+$ and normalize the leading terms of their graph functions to be $\pm r^{-2}$. For each $x\in \RR^8$ define $a(x)$ by
\begin{align}\label{e:leave coeff}
    x\in H_{a(x)},\,\,H_a:=\left\{\begin{array}{cc}
    a^{\frac{1}{3}}H_+, &a>0  \\
C,     &a=0\\
|a|^{\frac{1}{3}}H_-, &a<0
\end{array}\right..
\end{align}We also write $a(x,y)=a(x)$. Denote by $h_a$ the graph function of $H_a$ over $C$ for $r$ large. Since $H_{\lambda^3 a}=\lambda H_a$, for $\lambda>0$ we have
\begin{align}
    a(\lambda x)=\lambda^3a(x).
\end{align}
For $a\neq 0$, writing $s=|a|^{1/3}$, we have $h_a(r) = s h_{\operatorname{sgn}(a)}(r/s)$. By \cite{Sz26}*{Proposition 3.3} and interior estimates for the minimal graph equation, for $r\geq A_0|a|^{1/3}$, $r>0$, and  $b<0$
\begin{align*}
 h_a(r)&= ar^{-2}+b a|a|^{1/3}r^{-3}+O(|a|^3r^{-8}), \\
 h_a'(r)&=-2ar^{-3}-3b a|a|^{1/3}r^{-4}+O(|a|^3r^{-9}).
\end{align*}
In particular, if $x=r \theta+ u\nu_C$ is on this graph and $|a(x)|\leq d$, then $u= h_{a(x)}(r)$ and for $d>0$
\begin{equation*}
    \big|a(x)-r^2u\big|\leq C\frac{|a(x)|^{4/3}}r, \quad  \big|\frac{a(x)}d-r^2\frac ud \big|\leq C\frac{d^{1/3}}r.
\end{equation*}
Differentiating the scaling formula gives $\partial_a h_a=(h_a-rh'_a)/(3a) \to r^{-2}$ as $a\to 0$. Thus $a$ is $C^1$ across $C\setminus\{0\}$ and by homogeneity
\begin{equation*}
    D_{\nu_C}a(r\theta)= r^2, \quad |Da(x)|\leq C|x|^2.
\end{equation*}

In the following we identify stationary integral varifolds with their supports in set notation and count multiplicities in volume. We write $Lu+Q(u)= 0$ for the minimal graph equation over $\cC$, where $Q(u)$ denotes the nonlinear terms.  
\begin{Lem}[Graph estimates (cf. \cite{Sz26}*{Proposition 6.5})]\label{l:graph-C2}
    There exists $Q_0,C_0,d_0>0$ such that if for a minimal hypersurface $M$ in $B_{2Q}$ with $0\in M$, $\mu_M(B_{Q})\leq \frac{3}{2}\mu_{C\times \RR^k}(B_{Q})$ and  $|a(x)|\leq d<d_0$ in  $M\cap (B_{Q}\setminus B_{\frac{1}{Q^2}})$ for $Q>Q_0$, then over $\Omega=(C\times \RR^k)\cap (B_{\frac{Q}{2}}\setminus B_{\frac{2}{Q^2}})\cap\{r>(10\cdot C_0d)^{\frac{1}{3}}\}$, $M$ can be written as graph of a function $u$ satisfying \begin{align}
        Lu+Q(u)&=0,\\
     |u|+r|\na u|+r^2|\na^2 u|&\leq C_0dr^{-2},\\
        |Q(u)|&\leq C_0d^2r^{-7}.
    \end{align}

\end{Lem}
For completeness, the proof is given in Appendix \ref{a:Lemma proof}

\begin{Pro}[cf. \cite{Sz26}*{Proposition 5.6}]
    \label{p:boundary-behavior} 
   Given a sequence of minimal hypersurfaces $M_i$ satisfying the assumptions of Lemma \ref{l:graph-C2} with $|a(x)|<d_i\to 0$, then upto taking a subsequence, we have for some $Lv=0$ with $|v|\leq C_0r^{-2}$
    \begin{align}
        \frac{u_i}{d_i}&\to v\text{ in $C_{\text{loc}}^\infty((C\times \RR^k)\cap (B_{\frac{Q}{2}}\setminus B_{\frac{2}{Q^2}}))$}\cap\{r\neq 0\}.
    \end{align}
    And we have 
    \begin{enumerate}
        \item If $v=0$, then 
        \begin{align}
            \sup_{M_i\cap (B_\frac{Q}{3}\setminus B_{\frac{3}{Q^2}})}|a(X)|=o(d_i)
        \end{align}
        \item  If $v=\Phi_P,$ where
$    \Phi_P(r,\theta,y)=\frac{P(y)}{r^2}-\frac{1}{6}\Delta_yP,$ and $P$ is a homogeneous cubic polynomial in $\RR^k$.
Then for any $y_i\to y_0\in (\{0\}\times\RR^k)\cap (B_\frac{Q}{3}\setminus B_{\frac{3}{Q^2}})$ we have 
\begin{align}
    d_i^{-\frac{1}{3}}(M_i-(0,y_i))\to H_{P(y_0)}\times \RR^k \text{ as varifolds}.
\end{align}
 \end{enumerate}
 \end{Pro}
    \begin{Rem}\label{r:barrier-asymp}
    In particular, from Proposition \ref{p:boundary-behavior} we have that for any fixed $A>A_0>0$ and a compact region $\Omega\subset\Gamma(C)\times \RR^k$, where we used $\Gamma(C)=S^3\times S^3$ to denote $C$'s link, then
\begin{align}
    \sup_{(\theta,z)\in L}|d_i^{-\frac{1}{3}}u_i(Ad_i^{\frac{1}{3}},\theta,z)-h_{P(z)}(A)|+|\partial_ru_i(Ad_i^{\frac{1}{3}},\theta,z)-h'_{P(z)}(A)|=o(1),
\end{align}
where we used $h_{P(z)}$ to denote the graph function for Hardt-Simon leaf $H_{P(z)}$ and from \cite{Sz26}*{Proposition 3.3} we have
\begin{align}
    h_a(r)&=ar^{-2}+b\cdot a|a|^{\frac{1}{3}}r^{-3}+O(a^{3}r^{-8}),\\
     h'_a(r)&=-2ar^{-3}-3b\cdot a|a|^{\frac{1}{3}}r^{-4}+O(a^{3}r^{-9}).
\end{align}
     
    \end{Rem}
  For completeness, the proof of Proposition \ref{p:boundary-behavior} is contained in Appendix \ref{a:barrier}.

\begin{Lem}\label{l:perp-est}
    For the $u$ defined in Lemma \ref{l:graph-C2}, let us parametrize $C\times \RR^k$ by $x=(r,\theta,z)$ and denote $X(x)=u(x)\cdot \nu_C+x$, $\rho=\sqrt{r^2+|z|^2}$, then
    \begin{align}\label{e:normal-est}
      \frac{1}{2}|u-u_\rho\cdot\rho|&\leq   |(u(r,\theta,z)\cdot\nu_C+r\theta+z)\cdot \nu_M|\leq |u-u_\rho\cdot\rho|,\\
      \frac{1}{2} d\mu_{C\times \RR^k}&\leq X^*d\mu_M\leq 2 d\mu_{C\times \RR^k}.\label{e:volume-est}
    \end{align}
\end{Lem}
\begin{proof}
    Since we know that $\rho\partial_\rho=r\partial_r+z\cdot\na_z$ and $\partial_\rho\nu_C=0$, we have \begin{align}
(\rho\partial_\rho)(u(r,\theta,z)\cdot\nu_C+r\theta+z)=(r\partial_r+z\cdot\na_z)(u(r,\theta,z)\cdot\nu_C+r\theta+z)=\rho\cdot\partial_\rho u\cdot \nu_C+r\theta+z.
    \end{align}
And since $\nu_M$ is orthogonal to this vector, we have 
    \begin{align}
        0=\rho\cdot\partial_\rho u\cdot\la\nu_C,\nu_M\ra+\la \nu_M,r\theta+z\ra.
    \end{align}
    And thus 
\begin{align}
    (u(r,\theta,z)\cdot\nu_C+r\theta+z)\cdot \nu_M=(u-\rho\cdot\partial_\rho u)\cdot\la \nu_C,\nu_M\ra.
\end{align}
Similarly, by denoting $A_C$ as the second fundamental form of $C$ such that $D_w\nu_C=-A_C(w)$, we have for any tangent vector $v$ of $C\times \RR^k$, \begin{align}dX(v)=d((u(r,\theta,z)\cdot\nu_C+r\theta+z))(v)=(\text{Id}-uA_C)(v)+\la v,Du\ra\cdot\nu_C.\label{e:graph-tangent}\end{align}
And thus\begin{align}\label{e:volume element}
    |X^*d\mu_M|&=|\det((\text{Id}-uA_C)(\cdot)+\la \cdot,Du\ra\cdot\nu_C,\,\nu_M)|\cdot d\mu_{C\times \RR^k}\\ &=|\det((\text{Id}-uA_C)(\cdot)+\la \cdot,Du\ra\cdot\nu_C,\,\frac{\nu_C}{\la \nu_C,\nu_M\ra})|\cdot d\mu_{C\times \RR^k},\notag\\ &=|\frac{\det(\text{Id}-uA_C)}{\la \nu_C,\nu_M\ra})|\cdot d\mu_{C\times \RR^k}.\notag
\end{align}

Thus it remains to estimate $\la \nu_C,\nu_M\ra$ and $\det(\text{Id}-uA_C)$. From \eqref{e:graph-tangent}, we have \begin{align}
    \nu_M=&\frac{(\text{Id}-uA_C)^{-1}(Du)+\nu_C}{|(\text{Id}-uA_C)^{-1}(Du)+\nu_C|},\\
    \la\nu_M,\nu_C\ra=&\frac{1}{|(\text{Id}-uA_C)^{-1}(Du)+\nu_C|}\label{e:normal product}
\end{align}
So from \eqref{e:u-C2}, we have 
\begin{align}
(1-C_0dr^{-3})^n\leq\det(\text{Id}-uA_C)&\leq (1+C_0dr^{-3})^n,\\
    |\la \nu_C,\nu_M\ra-1|&\leq C_0dr^{-3}.
\end{align}
 And thus by $r\geq (10\cdot C_0d)^{\frac{1}{3}}$, we finish the proof.
\end{proof}

\section{Rigidity of minimal cone \texorpdfstring{$C_{3,3}\times \RR^k$}{}}\label{s:rigidity}

In this section, we will prove the rigidity of minimal cone $C_{3,3}\times \RR^k$ for $k\geq 2$. For a ball $B\subset\RR^{n+1+l}$, let $\mathbf d_B$ be a metric inducing weak convergence of $n$-varifolds in $B$. Thus, writing $G$ for the Grassmannian of $n$-planes in $\RR^{n+1+l}$, we have
\begin{align*}
    \mathbf d_B(M_i,M)\to 0 \quad \Longleftrightarrow \quad \int \phi dM_i \to \int \phi dM \quad \text{for all } \phi \in C_c(B\times G).
\end{align*} The main theorem in this section is 
\begin{Pro}\label{p:rig-cone-k>1}
    There is an $\ep>0$ such that if $M$ is a stationary integral $(7+k)$-cone in $\RR^{8+k}$ and $\mathbf d_{B_1}(M,C\times\RR^k)< \ep$, then $M$ is a rotation of $C\times\RR^k$.
\end{Pro}

\begin{proof}

Assume that there exists a sequence of minimal cones $M_i$ such that \begin{align}
    d_i=\sup_{M_i\cap (B_1\setminus B_{\frac{1}{2}})}|a(x)|\leq \frac{1}{i},
\end{align}where $a(x)$ is defined in \eqref{e:leave coeff} as the corresponding leaf $x$ lives in. We also assume that 
 \begin{align}
    \sup_{M_i\cap (B_1\setminus B_{\frac{1}{2}})}|a(x)|\leq \sup_{RM_i\cap (B_1\setminus B_{\frac{1}{2}})}|a(x)|,\quad \forall \, \text{rotation R}.\label{e:best-gauge}
\end{align}That is, we already find the best rotation for $M_i$. Note that at the end we we will drop this assumption to cancel all rotation terms. From the Allard compactness of stationary varifolds with bounded mass \cite{A72}, we have that a subsequence of $M_i$ converges to $C\times \RR$ as varifolds. Without loss of generality, we assume that $M_i$ converges to $C\times \RR^k$ as varifolds. Also from \cite{A72}, we know that the convergence can be upgraded to $C^{1,\alpha}$ and then to $C^\infty$ on $(C\setminus\{0\})\times \RR$. Thus on fixed annuli $M_i$ can be written as the graph  of  a function $u_i$ over $C\times \RR^k$ on $(C\setminus B_{r_i})\times \RR^k$, where $r_i\to 0$ and $u_i\to 0$ in $C^\infty_{\text{loc}}((C\setminus\{0\})\times \RR^k)$. 

Since we know that $|a(x)|\leq d_i$ on $M_i\cap (B_1\setminus B_{\frac{1}{2}})$, from Lemma \ref{l:graph-C2} we have that on $|x|=r\geq C_0{d_i^{\frac{1}{3}}}$, 
\begin{align}
    |u_i|+r|\na u_i|+r^2|\na^2{u_i|}&\leq C_0d_i(r^{-2}+d_i^{\frac{1}{3}}\cdot br^{-3}+O(d_i^2r^{-8})).
\end{align}

And thus by Proposition \ref{p:boundary-behavior}, we have upto a subsequence $\frac{u_i}{d_i}$ converges with respect to $C_{\text{loc}}^\infty$ in $(C\setminus \{0\})\times \RR^k$ to $v$ satisfying that on the link
\begin{align}
    L_{C\times \RR^k}v=0,\,\,|v|\leq C_0r^{-2}.
\end{align}
By homogeneity $v$ has degree one. Thus by separation of variables as in Lemma \ref{l:codimspectrum} we have that
\begin{align}
      v=f+\frac{g(y)}{r^2}-\frac{1}{6}\Delta_{\RR^k} g(y),
\end{align}
where $g\neq 0$ is a homogeneous degree 3 polynomial with respect to $y\in\RR^k$ and $f$ generates rotations. 

Let us firstly show that $v\neq 0$. Since otherwise Proposition \ref{p:boundary-behavior}  implies that $|a(x)|=o(d_i) $  on $(x,y)\in M_i\cap (B_{\frac{4}{5}}\setminus \overline{B_{\frac{3}{5}}})$. However, since $M_i$ is a cone, we have $\sup\limits_{(x,y)\in M_i\cap (B_{\frac{4}{5}}\setminus \overline{B_{\frac{3}{5}}})}|a(x)|=(\frac{4}{5})^3d_i>\frac{1}{2}d_i$, which is a contradiction. Note that this step does not require \eqref{e:best-gauge}.

Let us then show that $g\neq 0$. Since otherwise we can find rotations $R(s)$ generated by $f$  and write $R(-d_i)M_i$ on $(C\times \RR^k)\cap\{|r|\geq C_0d_i^{\frac{1}{3}}\}$ as graph of $\tilde{u}_i$.  From \eqref{e:best-gauge} and   Proposition \ref{p:boundary-behavior} we have  
\begin{align}
    d_i\le \tilde{d}_i:=\sup_{R(-d_i)M_i\cap (B_1\setminus B_{\frac{1}{2}})}|a(x)|,\\
    \lim_{i\to\infty} \frac{\tilde{u}_i}{\tilde{d}_i}\leq\lim_{i\to\infty} \frac{\tilde{u}_i}{{d}_i}=0.
\end{align}
This is a contradiction for the same reason as $v\neq 0$.

Finally let us show that we can assume $f= 0$ upto a rotation and dropping \eqref{e:best-gauge}. Since  we know that similar as above, after writing $R(-d_i)M_i$ on $(C\times \RR^k)\cap\{|r|\geq C_0d_i^{\frac{1}{3}}\}$ as graph of $\tilde{u}_i$, we have \begin{align}
    d_i<\tilde{d}_i:=\sup_{R(-d_i)M_i\cap (B_1\setminus B_{\frac{1}{2}})}|a(x)|.
\end{align}
On the other hand, we claimed that $\limsup\limits_{i\to \infty}\frac{\tilde{d}_i}{d_i} <\infty$. Since otherwise choosing a subsequence $\lim\limits_{j\to\infty}\frac{\tilde{d}_{i_j}}{{d}_{i_j}}=\infty$,
\begin{align}
        \lim_{j\to\infty} \frac{\tilde{u}_{i_j}}{\tilde{d}_{i_j}}=\lim_{j\to\infty} \frac{\tilde{u}_{i_j}}{{d}_{i_j}}\cdot\lim\limits_{j\to\infty}\frac{{d}_{i_j}}{\tilde{d}_{i_j}}=0,
\end{align}
which is again a contradiction for the same reason as $v\neq 0$.

Thus $\limsup\limits_{i\to \infty}\frac{\tilde{d}_i}{d_i} <\infty$. Take a subsequence $\lim\limits_{k\to\infty}\frac{\tilde{d}_{i_k}}{{d}_{i_k}}=c<\infty$, then 
\begin{align}
        \lim_{k\to\infty} \frac{\tilde{u}_{i_k}}{\tilde{d}_{i_k}}=\lim_{k\to\infty} \frac{\tilde{u}_{i_k}}{{d}_{i_k}}\cdot\lim\limits_{k\to\infty}\frac{{d}_{i_k}}{\tilde{d}_{i_k}}=\frac{1}{c}(\frac{g(y)}{r^2}-\frac{1}{6}\Delta_{\RR^k} g(y))=\Phi_{\frac{g}{c}}.
\end{align}

So from now on, we will work in the case that $v=\Phi_P$, where $P$ is a homogeneous cubic polynomial in $\RR^k$ and we dropped the assumption \eqref{e:best-gauge}. Now it exactly lies in the case (2) in Proposition \ref{p:boundary-behavior}. 

Recall that on fixed annuli over $(C\setminus B_{C_0d_i^{\frac{1}{3}}})\times \RR^k$, $M_i$ is the graph of $u_i$
and satisfies 
\begin{align}\label{e:ui-equ}
    Lu_i+Q(u_i)=0.
\end{align}

And since we are dealing with sequence of cones, it suffices to understand the behavior on links. Let us  denote
\begin{align}
    (C\times \RR^k)\cap \partial B_1=\Sigma.
\end{align} 
WE compute the obstruction directly using integration by parts on $\Sigma\setminus (B_{Ad_i^{\frac{1}{3}}}\times \RR^k)$, as \eqref{e:ui-equ} is only true in $(C\setminus B_{Ad_i^{\frac{1}{3}}})\times \RR^k$, which implies that any integration by parts would have a boundary term. But the good news is that from \eqref{e:Q-est} we have that 
\begin{align}\label{e:Q-pt-est}
    |Q(u_i)|\leq C_0d_i^2r^{-7},
\end{align}
which implies that it is a small error. Our goal is to show that the other term  definitely has larger absolute value, which would be a contradiction.

Let us integrate on $(1+(Ad_i^{\frac{1}{3}})^2)^{\frac{1}{2}}\Sigma\setminus (B_{Ad_i^{\frac{1}{3}}}\times \RR^k)$. The factor is to simplify calculation on the boundary. Since $ C\times \RR^k$ is a cone, by denoting $\rho=\sqrt{r^2+|y|^2}=\sqrt{|x|^2+|y|^2}$ and $n=7+k$,\begin{align}
    \label{e:decomp-L}L_{C\times \RR^k}=\partial_\rho^2+\frac{n-1}{\rho}\partial_\rho+\frac{1}{\rho^2}\Delta_\Sigma+\frac{6}{r^2}.
\end{align}
Also since both $u_i$ and $\Phi_P$ are linear with respect to $\rho$, we have
\begin{align}
     L_{C\times \RR^k}u_i\cdot \Phi_P- u_i\cdot L_{C\times \RR}\Phi_P=&\frac{1}{\rho^2}(\Delta_\Sigma u_i)\cdot\Phi_P-\frac{1}{\rho^2} u_i\cdot\Delta_\Sigma\Phi_P\\ \notag=&\frac{1}{\rho}\text{div}_{\Sigma}(\na_\Sigma u_i\cdot\Phi_P-u_i\cdot\na_\Sigma\Phi_P).
\end{align}
Thus
\begin{align}\label{e:IBP}
    0=\int_{(1+(Ad_i^{\frac{1}{3}})^2)^{\frac{1}{2}}\Sigma\setminus (B_{Ad_i^{\frac{1}{3}}}\times \RR)}(Lu_i+Q(u_i))\cdot\Phi_P=&\int_{(1+(Ad_i^{\frac{1}{3}})^2)^{\frac{1}{2}}\Sigma\setminus (B_{Ad_i^{\frac{1}{3}}}\times \RR^k)}Q(u_i)\cdot\Phi_P\\ &+\int_{\partial B_{Ad_i^{\frac{1}{3}}}\times S^{k-1}}(\na u_i\cdot\Phi_P-u_i\cdot\na\Phi_P)\cdot \nu\notag
\end{align}

For the boundary behavior, note that as $\frac{u_i}{d_i}$ converges to $\Phi_P$ in $C_{\text{loc}}^\infty((C\setminus\{0\})\times \RR^k)$ and from Proposition \ref{p:boundary-behavior} we have after rescaling $M_i$ around $(0,y)$ by a factor $d_i^{-\frac{1}{3}}$, where $|y|=1$ and denote
\begin{align}
    \tilde{M}_{i,y}=\frac{M_i-(0,y)}{{d_i^{\frac{1}{3}}}}
\end{align} we can get that 
\begin{align}
 \tilde{M}_{i,y}\cap (B_{\ep_0d_i^{-\frac{1}{3}}})\to H_{P(y)}\times \RR\,\,\text{as varifolds}.
\end{align}
From Allard regularity, we know that the convergence can be upgraded to $C^{\infty}$ convergence on the regular part, and combining with Remark \ref{r:barrier-asymp} we have that  on $ {\partial B_{Ad_i^{\frac{1}{3}}}\times S^{k-1}}$,\begin{align}\label{e:IBP-EST-K>1}
   &((\na u_i)(\frac{P}{r^2}-\frac{1}{6}\Delta_{\RR^k} P)-u_i\na(\frac{P}{r^2}-\frac{1}{6}\Delta_{\RR^k} P)\cdot \nu\\ =&\text{sgn}(P(y))(-2(\frac{|P(y)|^{\frac{1}{3}}}{A})^{3}-3b(\frac{|P(y)|^{\frac{1}{3}}}{A})^{4}+O((\frac{|P(y)|^{\frac{1}{3}}}{A})^{9})+o(1))\cdot(\frac{{P(y)}}{(Ad_i^{\frac{1}{3}})^2}-\frac{1}{6}{\Delta P(y)})\notag\\ &-(-\frac{2P(y)}{(Ad_i^{\frac{1}{3}})^3}+\frac{4P(y)}{Ad_i^{\frac{1}{3}}}+O(Ad_i^{\frac{1}{3}}))\cdot d_i^{\frac{1}{3}}(P(y)^{\frac{1}{3}}((\frac{|P(y)|^{\frac{1}{3}}}{A})^{2}+b(\frac{|P(y)|^{\frac{1}{3}}}{A})^{3}+O((\frac{|P(y)|^{\frac{1}{3}}}{A})^{8})+o(1)))\notag \\ =&-b\frac{|P(y)|^{\frac{7}{3}}}{A^6d_i^{\frac{2}{3}}}+O(A^{-11}d_i^{-\frac{2}{3}}+A^{-3})+A^{-2}o(d_i^{-\frac{2}{3}})\notag.
\end{align}
Thus by \eqref{e:IBP} and  \eqref{e:IBP-EST-K>1}, we have 
\begin{align}\label{e:inner-upper-k>1}
    |\int_{(1+(Ad_i^{\frac{1}{3}})^2)^{\frac{1}{2}}\Sigma\setminus (B_{Ad_i^{\frac{1}{3}}}\times \RR^k)}Q(u_i)(\frac{g(y)}{{r}^2}-\frac{1}{6}\Delta_{\RR^k} g(y))|\leq Cd_i^2\int_{r=Ad_i^{\frac{1}{3}}}^{(1+(Ad_i^{\frac{1}{3}})^2)^{\frac{1}{2}}}r^{-9}r^6dr\leq A^{-2}C d_i^{\frac{4}{3}},
\end{align}
and 
\begin{align}\label{e:boundary-lower-k>1}
    &\int_{\partial B_{Ad_i^{\frac{1}{3}}}\times S^{k-1}}((\na u_i)(\frac{P}{r^2}-\frac{1}{6}\Delta_{\RR^k} P)-u_i\na(\frac{P}{r^2}-\frac{1}{6}\Delta_{\RR^k} P)\cdot \nu\\ \notag =&- (Ad_i^{\frac{1}{3}})^6[\int_{S^{k-1}}b\frac{|P(y)|^{\frac{7}{3}}}{A^6d_i^{\frac{2}{3}}}+O(A^{-11}d_i^{-\frac{2}{3}}+A^{-3})+A^{-2}o(d_i^{-\frac{2}{3}})]\\ \notag=&-bd_i^{\frac{4}{3}}\int_{S^{k-1}}|P(y)|^{\frac{7}{3}}+O(A^{-5}d_i^{\frac{4}{3}}+A^3d_i^{2})+A^4o(d_i^{\frac{4}{3}}).
\end{align}

Combining with \eqref{e:IBP}, we have 
\begin{align}
|-b\int_{S^{k-1}}|P(y)|^{\frac{7}{3}}+O(A^{-5}+A^3d_i^{\frac{2}{3}})+A^4o(1)|\leq CA^{-2}. 
\end{align}
After taking $i\to\infty$ we have
\begin{align}
|-b\int_{S^{k-1}}|P(y)|^{\frac{7}{3}}+O(A^{-5})|\leq CA^{-2}. 
\end{align}
However, by taking $A\gg1$, we know that this is a contradiction with $P\neq 0$. This shows that all $M_i=C\times \RR^k$ for up to rotation $i\gg 1$.
\end{proof}

\section{Uniqueness of the tangent cone}\label{s:unique}

Now we are considering a minimal hypersurface $M\subset \RR^8\times \RR^k$ such that it has $C\times \RR^k$ as a tangent cone at $(\mathbf{0},\mathbf{0})$. 

Similarly as in the cone case, let us choose $Q$ as a large number to be fixed later and for any rotation $R$, define\begin{align}\label{d:di-1}
    d_i(R)=&\max_{Q^i\cdot RM\cap(\overline{B_1}\setminus B_{\frac{1}{Q}})}|a(x)|,\\ \label{d:di-2}
d_i=&d_i(R_i)=\inf_{R\in SO(8+k)}d_i(R),
\end{align}
where $a(x)$ is defined in \eqref{e:leave coeff} and we used $R_i$ to denote the best rotation realizing $d_i$. Then from the assumption that $C\times \RR^k$ is a tangent cone, we have that there exists a sequence $i_k$ such that 
\begin{align}\label{e:tangent-assump}
    \lim_{k\to\infty}d_{i_k}(\text{Id})=0.
\end{align}
Then from Proposition \ref{p:rig-cone-k>1}, we have 
\begin{Claim}\label{claim:rig}
    \begin{align}
   & \lim_{j\to\infty}|d_{j}-d_{j+1}|=0\label{e:d-1}\\
    &    \lim_{i\to\infty}d_i=0.\label{e:d-2}
    \end{align}
\end{Claim}
\begin{proof}[Proof of Claim \ref{claim:rig}]
    Let us prove by contradiction. For \eqref{e:d-1}, assume that exists a subsequence such that $$|d_{j_m}-d_{j_m+1}|>\ep$$ but from Allard compactness and monotonicity formula, upto a subsequence $Q^{j_m}\cdot M$ converges  locally to a cone $K$ with respect to Hausdorff distance, which implies  $Q^{j_m+1}\cdot M$ also converges locally to $K$ with respect to Hausdorff distance. But this contradicts with $|d_{j_m}-d_{j_m+1}|>\ep$. So we have established \eqref{e:d-1}.
    
    Given \eqref{e:d-1}, let us prove \eqref{e:d-2} also be contradiction. Otherwise assume $\lim\limits_{j\to\infty}d_{i_j}=\delta>0$. Note that from \eqref{e:tangent-assump} and \eqref{e:d-1}, a basic calculus argument shows that for any $\ep<\delta$, exists a subsequence $i_l$ such that $$\lim\limits_{l\to\infty}d_{i_l}=\ep.$$ 
    Again from  Allard compactness and monotonicity formula, upto a subsequence $Q^{i_l}\cdot M$ converges  locally to a cone $K$. But $\lim\limits_{l\to\infty}d_{i_l}=\ep$ implies that $d_H(\tilde{R}K\cap B_1,(C\times \RR^k)\cap B_1)\leq\ep$ for some rotation $\tilde{R}$. By Proposition \ref{p:rig-cone-k>1}, if we choose $\ep\ll1$ we would get $K=R(C\times \RR^k)$ for some rotation $R$, which contradicts with $\lim\limits_{l\to\infty}d_{i_l}=\ep$ and $Q^{i_l}\cdot M$ converges  locally to $K=R(C\times \RR^8)$.
\end{proof}

Now let us continue to prove that the sequence $d_i$ has some finer properties.

First of all, let us estimate the change $R_i$ using $d_i,d_{i+1}$
\begin{Lem}\label{l:Rot-con-d}
    Given $d_i,R_i$ defined in \eqref{d:di-1},\eqref{d:di-2}, we have $C=C(Q)$ such that \begin{align}\label{e:Rot-con-d-1}
        \|R_i-R_{i+1}\|&\leq C(d_i+d_{i+1}),\\ \label{e:Rot-con-d-2}
        \max_{Q^{i}\cdot R_iM\cap(\overline{B_Q}\setminus B_{\frac{1}{Q^2}})}|a(x)|&\leq C(d_{i-1}+d_i+d_{i+1}),
    \end{align}
    where here we define $\|R_i-R_{i+1}\|=\min\limits_{\gamma\in \Gamma}|R_i-\gamma R_{i+1}|$ and $\Gamma\subseteq SO(\RR^8\times \RR^k)$ is the subgroup fixing $C\times \RR^k$.
\end{Lem}

\begin{proof}
    Without loss of generality, assume that $R_i=\text{Id}$ and $ \|R_i-R_{i+1}\|=|R_i-R_{i+1}|$, which means that $\gamma=\text{Id}$. Also  we only need to consider the case when $d_i,d_{i+1}$ are sufficiently small, since $\|R_i-R_{i+1}\|$ is bounded. Then since $  \max\limits_{Q^{i}\cdot M\cap(\overline{B_1}\setminus B_{\frac{1}{Q}})}|a(x)|=d_i$ and   $  \max\limits_{Q^{i+1}\cdot R_{i+1}M\cap(\overline{B_1}\setminus B_{\frac{1}{Q}})}|a(x)|=d_{i+1}$, in particular 
    \begin{align}
        \max\limits_{Q^{i}\cdot M\,\cap \,\partial B_{\frac{1}{Q}}}&|a(x)|\leq d_i,\\
         \max\limits_{Q^{i}\cdot R_{i+1}M\,\cap \,\partial B_\frac{1}{Q}}|a(x)|=&\frac{1}{Q^3}\max\limits_{Q^{i+1}\cdot R_{i+1}M\,\cap \,\partial B_1}|a(x)|\leq \frac{1}{Q^3}d_{i+1}.
    \end{align}
Since we further know that if we consider an element $A\in so(8+k)/(so(4)\oplus so(4)\oplus so(k))$ with $|A|=1$, then $ \frac{\max\limits_{\exp(tA)\cdot(C\times \RR^k)\,\cap \,\partial B_1}|a(x)|}{t}\in [\frac{1}{C_0},C_0]$ as $a(x)$ is approximately the signed distance to $C\times \RR^k$ on $\partial B_1$. In particular we have $|\log(R_{i+1})|\leq 2C_0(d_i+d_{i+1})$. So we have \eqref{e:Rot-con-d-1} and consequently \eqref{e:Rot-con-d-2}.\end{proof}

So to prove the tangent cone is unique at $(\mathbf{0},\mathbf{0})$, as we have \eqref{e:tangent-assump}, the statement it equivalent to \begin{align}
    \lim_{i\to\infty} d_i(\text{Id})=0.
\end{align}
Combining with \eqref{d:di-1}, \eqref{d:di-2}, \eqref{e:d-2} and Lemma \ref{l:Rot-con-d}, it suffices to prove
\begin{align}
    \label{e:Goal}
    \sum_{i=1}^\infty d_i<\infty.
\end{align}

Intuitively, similarly as in the discussion in \cite{Sz26}, if the dominate mode in $(B_{Q^{-i+1}}\setminus B_{Q^{-i}})\cap M$ is a Jacobi field that is not linear, then either $d_i$ will multiply or be divided by a factor $Q^\alpha>1$ from the spectrum gap. For example, if $d_i\leq \frac{1}{4}(d_{i-1}+d_{i+1})$ for all $i$, then by summing all $d_i$ and combining with \eqref{e:d-2}, we get  $\frac{1}{2}\sum\limits_{i=j}^{j+m}d_i\leq (d_{j-1}+d_{j+m+1})$ and thus $\sum\limits_{i=j}^{\infty}d_i<\infty$ from $\lim\limits_{i\to\infty}d_i=0$. So the key difficulty is the situation that the dominate mode is the linear Jacobi field. In other words, let us consider the all the $i$ such that 
\begin{align}\label{e:good-i}
   I_{\text{linear}}=\{i\geq i_0 : d_i\geq \frac{1}{4}(d_{i-1}+d_{i+1})\}.
\end{align}
And denote
\begin{align}
    I_{\text{non-linear}}=\{i\geq i_0: i\notin I_{\text{linear}}\}=\{ i\geq i_0 : d_i< \frac{1}{4}(d_{i-1}+d_{i+1}) \}.
\end{align}
As said before, $i\in   I_{\text{linear}}$ are the indices when $d_i$ needs further control. To control them, let us consider the volume ratio, where $n=7+k$,
\begin{align}
    \Theta_M(R):=\frac{\text{Vol}(B_R(\mathbf{0},\mathbf{0})\cap M)}{\omega_{n}\cdot R^{n}}.
\end{align}
From monotonicity formula, we have 
\begin{align}
    \label{e:monotonicity-vol-ratio}
    \Theta_M(R_1)-\Theta_M(R_2)= \frac{1}{\omega_n}\int_{(B_{R_1}\setminus B_{R_2})\cap M}\frac{|X^\perp|^2}{|X|^{n+2}}\cdot d\mu_M.
\end{align}

And define the change between scale $Q^{-i}$ and $Q^{-i+1}$ as 
\begin{align}
    \label{e:excess-ith}
    \mathcal{E}_{i}=\mathcal{E}_{i}(M):=\Theta_M(Q^{-i+1})-\Theta_M(Q^{-i})=\frac{1}{\omega_n} \int_{(B_{Q^{-i+1}}\setminus B_{Q^{-i}})\cap M}\frac{|X^\perp|^2}{|X|^{n+2}}\, d\mu_M.
\end{align}
Then we have 
\begin{Pro}\label{p:lower-bound}
    There exist $d_0\ll 1$, $i_0=i_0(M)\gg1$ and $C_M>0$ such that if  $i\geq i_0$ and $\frac{1}{4}(d_{i-1}+d_{i+1})\leq d_i\leq d_0$, where $d_i$ is defined in \eqref{d:di-1} and \eqref{d:di-2}, then  
    \begin{align}\label{e:lower bound}
        \mathcal{E}_i=\Theta_M(Q^{-i+1})-\Theta_M(Q^{-i})\geq C_M d_i^\frac{8}{3}.
    \end{align}
\end{Pro}
\begin{proof}
    Let us prove by contradiction. If there exists a sequence of $i_k>k$ such that  \begin{align}
        \frac{1}{4}(d_{i_k-1}+d_{i_k+1})\leq d_{i_k}&\leq \frac{1}{k},\label{e:graph-est}\\
        \cE_{i_k}=\Theta_M(Q^{-i_k+1})-\Theta_M(Q^{-i_k})&<\frac{1}{k}d_{i_k}^\frac{8}{3}.
    \end{align}

    From Lemma \ref{l:graph-C2} and \eqref{e:graph-est}, we have $Q^{i_k}M\,\cap\,(B_Q\setminus B_{\frac{1}{Q^2}})\,\cap \{r\geq (10\cdot C_0d_{i_k})^\frac{1}{3}\}$ can be expressed as graphs of $u_{i_k}$ over some subset of $(C\times \RR^k)\cap \{r\geq (10\cdot C_0d_{i_k})^\frac{1}{3}\}$ and from Lemma \ref{l:perp-est}, by denoting the corresponding  domain for $u_{i_k}$ as $\Omega_{i_k}\subset (C\times \RR^k)\cap (B_Q\setminus B_{\frac{1}{Q^2}})\cap\{r>(10\cdot C_0d_{i_k})^{\frac{1}{3}}\}$ we have 
\begin{align}\label{e:contradiction-lower}
\int_{\Omega_{i_k}\cap (B_{\frac{Q}{3}}\setminus B_1)}{|\frac{u_{i_k}}{d_{i_k}}-\rho\cdot \partial_\rho \frac{u_{i_k}}{d_{i_k}}|^2}\leq C_0Q^{n+2}\frac{1}{d_{i_k}^2}\int_{(B_{Q^{-i_k+1}}\setminus B_{Q^{-i_k}})\cap M}\frac{|X^\perp|^2}{|X|^{n+2}}\leq  \frac{C_0Q^{n+2}}{k}d_{i_k}^\frac{2}{3}.
\end{align}

Moreover, since $\Omega_{i_k}\to(C\times \RR^k)\cap (B_Q\setminus B_{\frac{1}{Q^2}})$ and  $\frac{u_{i_k}}{d_{i_k}}\leq C_0r^{-2}$ as in Lemma \ref{l:graph-C2}, by Proposition \ref{p:boundary-behavior} we have that upto another subsequence, $\frac{u_{i_k}}{d_{i_k}}$ converges to $v$ in $C_{\text{loc}}^\infty$ and \begin{align}
    L_{C\times \RR^k}v=0,\\
    |v|\leq Cr^{-2}.
\end{align}
Moreover, from \eqref{e:contradiction-lower} we have 
\begin{align}
    \int_{(C\times \RR^k)\cap (B_{\frac{Q}{3}}\setminus B_{1})}|v-\rho\cdot\partial_\rho v|^2=0.
\end{align}
Thus from the structure of Linear growth Jacobi fields on $C\times \RR^k$, where for $k=1$ see for example \cite{Sz26}*{Lemma 2.2}, we have $$v=f_R+\Phi_P,$$ where $f_R$ corresponds to a rotation $R$ and  
\begin{align}
    \Phi_P(r,\theta,z)=\frac{P(z)}{r^2}-\frac{1}{6}\Delta_zP,\,\,P\text{ is a homogeneous cubic polynomial in $\RR^k$.}
\end{align}
And thus from the same argument as in Proposition \ref{p:rig-cone-k>1}, after a possible rotation, we can reduce the situation to $v=\Phi_P$ and $P\neq 0$.

To derive a contradiction, let us generalize the argument in the cone case by considering integration of $(Lu_i+Q(u_i))\cdot P(z)$ on an annulus. To be precise, let us firstly define a cutoff function $\chi_Q\geq 0$ such that 
\begin{align}\label{d:cutoff}
\text{supp }\chi_Q&\subset (1,\frac{Q}{3}),\,\ \\
\chi_Q\left.\right|_{[2,\frac{Q}{4}]}&=1.
\end{align}
And then we have for some $A\geq A_0\gg C_0$
\begin{align}\label{e:non-cone 1}
   0= \int_{(C\times \RR^k)\cap (B_{\frac{Q}{3}}\setminus B_{1})\cap \{r\geq Ad_i^{\frac{1}{3}}\}}\chi_Q(\rho)(Lu_i+Q(u_i))\cdot \Phi_P.
\end{align}
Since from Lemma \ref{l:graph-C2}, we have $|Q(u_i)|\leq C_0d_i^2r^{-7}$, and thus
\begin{align}\label{e:non-cone 2}
    |\int_{(C\times \RR^k)\cap (B_{\frac{Q}{3}}\setminus B_{1})\cap \{r\geq Ad_i^\frac{1}{3}\}}\chi_Q(\rho)Q(u_i)\cdot \Phi_P|\\ \notag\leq C_0d_i^2\int_{r=Ad_i^\frac{1}{3}}^{Q}r^{-7}\cdot r^{6}\cdot r^{-2}dr=C_0A^{-2}d_i^{\frac{4}{3}}.
\end{align}
Intuitively this reflects that $Q$ corresponds to the error term. Now let us estimate $\int_{(C\times \RR^k)\cap (B_{\frac{Q}{3}}\setminus B_{1})\cap \{r\geq Ad_i^{\frac{1}{3}}\}}\chi_Q(\rho)\cdot Lu_i\cdot \Phi_P$ to get a contradiction. Since $L\Phi_P=0$ and 
\begin{align}
  Lu_i\cdot \Phi_P-u_i\cdot L\Phi_P=\text{div}_{C\times \RR^k}(\na u_i\cdot \Phi_P-u_i\cdot \na \Phi_P),
\end{align}
combining with $\text{supp }\chi_Q\subset (1,\frac{Q}{3})$, we have
\begin{align}\label{e:non-cone 3}
    \int_{(C\times \RR^k)\cap (B_{\frac{Q}{3}}\setminus B_{1})\cap \{r\geq Ad_i^{\frac{1}{3}}\}}\chi_Q(\rho)\cdot Lu_i\cdot \Phi_P=&\int_{(C\times \RR^k)\cap (B_{\frac{Q}{3}}\setminus B_{1})\cap \{r\geq Ad_i^{\frac{1}{3}}\}}-\na\chi_Q(\rho)\cdot(\na u_i\cdot \Phi_P-u_i\cdot \na \Phi_P)\\&-\int_{(C\times \RR^k)\cap (B_{\frac{Q}{3}}\setminus B_{1})\cap \{r= Ad_i^{\frac{1}{3}}\}}\chi_Q(\rho)\cdot(\partial_r u_i\cdot \Phi_P-u_i\cdot \partial_r \Phi_P).\notag
\end{align}
By Proposition \ref{p:boundary-behavior}, the same calculation as in Proposition \ref{p:rig-cone-k>1} gives us 
\begin{align}\label{e:non-cone 4}
    (\partial_r u_i\cdot \Phi_P-u_i\cdot \partial_r \Phi_P) \Big|_{r=Ad_i^{\frac{1}{3}}}=&(-2P(z)A^{-3}-3bP(z)|P(z)|^{\frac{1}{3}}A^{-4}+O(P(z)^2A^{-9})+o(1))\cdot(\frac{P(z)}{(Ad_i^{\frac{1}{3}})^2}-\frac{1}{6}\Delta P(z))\\ \notag &-d_i^{\frac{1}{3}}(P(z)A^{-2}+bP(z)|P(z)|^\frac{1}{3}A^{-3}+O(P(z)^3A^{-8})+o(1))\frac{-2P(z)}{(Ad_i^{\frac{1}{3}})^3}\\ \notag =&-b|P(z)|^{\frac{7}{3}}A^{-6}d_i^{-\frac{2}{3}}+O(A^{-11}d_i^{-\frac{2}{3}})+o(1)\cdot A^{-2}d^{-\frac{2}{3}}.
\end{align}
And from the $\Phi_P$ is linear, we have 
\begin{align}\label{e:non-cone 5}
    \na\chi_Q(\rho)\cdot(\na u_i\cdot \Phi_P-u_i\cdot \na \Phi_P)=\chi'_Q(\rho)(\partial_\rho u_i\cdot \Phi_P-u_i\cdot \frac{\Phi_P}{\rho})=\frac{\chi'_Q(\rho)}{\rho}\cdot\Phi_P\cdot(\rho\cdot\partial_\rho u_i-u_i).
\end{align}

And from Lemma \ref{l:perp-est} \begin{align}\label{e:non-cone 6}
   &| \int_{(C\times \RR^k)\cap (B_{\frac{Q}{3}}\setminus B_{1})\cap \{r\geq Ad_i^{\frac{1}{3}}\}}\frac{\chi_Q'(\rho)}{\rho}\cdot\Phi_P\cdot (\rho\cdot \partial_\rho u_i-u_i)|\\ \leq&  ( \int_{(C\times \RR^k)\cap (B_{\frac{Q}{3}}\setminus B_{1})\cap \{r\geq Ad_i^{\frac{1}{3}}\}}|\rho\cdot \partial_\rho u_i-u_i|^2)^{\frac{1}{2}}\cdot  (\int_{(C\times \RR^k)\cap (B_{\frac{Q}{3}}\setminus B_{1})\cap \{r\geq Ad_i^{\frac{1}{3}}\}}|\frac{\chi_Q'(\rho)}{\rho}\cdot\Phi_P|^2|)^\frac{1}{2}\notag\\ \leq& C_P\mathcal{E}_{i}^{\frac{1}{2}},\notag
\end{align}
where $C_P$ is a constant depend on $P$ and $Q$.
So combining \eqref{e:non-cone 1}, \eqref{e:non-cone 2}, \eqref{e:non-cone 3}, \eqref{e:non-cone 4}, \eqref{e:non-cone 5} and \eqref{e:non-cone 6}, we have that 
\begin{align}\label{e:lower-est-semifinal}
    0=O(C_0A^{-2}d_i^{\frac{4}{3}})-C'_P\cdot b\cdot d_i^{\frac{4}{3}}+O(\mathcal{E}_{i}^{\frac{1}{2}}),
\end{align}
where \begin{align}
    C'_P=|\Gamma(C)|\int_{\RR^k\cap(B_{\frac{Q}{3}}\setminus B_{1})}\chi_Q(\sqrt{|z|^2+(Ad_i^{\frac{1}{3}})^2})\cdot |P(z)|^{\frac{7}{3}}>0.
\end{align}
However, from the contradiction assumption, $\mathcal{E}_{i}=o(d_i^{\frac{8}{3}})$. After taking $A\gg (C_P'\cdot b)^{-\frac{1}{2}}$ and $i\gg 1$, this would contradict to \eqref{e:lower-est-semifinal}, which finishes the proof.
\end{proof}

On the other hand, let us prove a sharp upper bound for the difference of volume ratio using $d_i$ and $\mathcal{E}_{i}$.
\begin{Pro}\label{p:upper-bound}
     There exist $d_0\ll 1$, $i_0=i_0(M)\gg1$ and $C_M>0$ such that if  $i\geq i_0$ and $d_{i-1}+d_i+d_{i+1}\leq d\leq d_0$, where $d_i$ is defined in \eqref{d:di-1} and \eqref{d:di-2}, then  
    \begin{align}\label{e:upper bound}
        \Theta_M(Q^{-i})-\Theta_{C\times \RR^k}\leq C_M(d\mathcal{E}_{i}^\frac{1}{2}+d^{\frac{7}{3}}),
    \end{align}
    where $\mathcal{E}_i=\Theta_M(Q^{-i+1})-\Theta_M(Q^{-i})$ defined in \eqref{e:excess-ith}.
\end{Pro}

\begin{proof}
First of all, from the monotonicity formula and the tangent cone assumption, we have that $\Theta_M(Q^{-i}\rho)-\Theta_{C\times \RR^k}=\Theta_{Q^iM}(\rho)-\Theta_{C\times \RR^k}\geq 0$ is an increasing function and the limit as $\rho\to0$ is 0. Then in particular using a new cutoff function $\chi_{[1,Q]}(r)\geq 0$ such that 
\begin{align*}
\text{supp }\chi_{[1,Q]}&\subset (1+\frac{1}{Q},Q-\frac{1}{Q}),\,\ \\ 
\chi_{[1,Q]}\left.\right|&_{[1+\frac{2}{Q},Q-\frac{2}{Q}]}=1,\\
\chi_{[1,Q]}(\rho)&=\chi_{[1,Q]}(1+Q-\rho),\\
\chi_{[1,Q]}'(\rho)&\leq0\,\,\text{on } [Q-\frac{2}{Q},Q],
\end{align*} we have 
\begin{align}\label{e:change to cutoff}
        &\int\chi_{[1,Q]}(\rho)d\mu_{Q^iM}- \int\chi_{[1,Q]}(\rho)d\mu_{C\times \RR^k}=\int_{\rho=1}^{Q}\chi_{[1,Q]}(\rho)\cdot\frac{d}{d\rho}(\omega_n\rho^n\cdot(\Theta_{Q^iM}(\rho)-\Theta_{C\times \RR^k}))\\ \notag=&\int_{\rho=Q-\frac{2}{Q}}^{Q-\frac{1}{Q}}(-\frac{d}{d\rho}\chi_{[1,Q]})\cdot[\omega_n\rho^n\cdot(\Theta_{Q^iM}(\rho)-\Theta_{C\times \RR^k})-\omega_n(Q+1-\rho)^n\cdot(\Theta_{Q^iM}(Q+1-\rho)-\Theta_{C\times \RR^k})]\\
        \notag \geq & (\int_{\rho=Q-\frac{2}{Q}}^{Q-\frac{1}{Q}}(-\frac{d}{d\rho}\chi_{[1,Q]}))\cdot((Q-\frac{2}{Q   })^n-(\frac{2}{Q})^n)\cdot (\Theta_{Q^iM}(1)-\Theta_{C\times \RR^k})\\ \notag = & C\cdot(\Theta_{Q^iM}(1)-\Theta_{C\times \RR^k}),
\end{align}
where we used the symmetry of $\chi_{[1,Q]}$, $\chi_{[1,Q]}'(\rho)\leq0\,\,\text{on } [Q-\frac{2}{Q},Q]$ and  that $\Theta_M(\rho)-\Theta_{C\times \RR^k}\geq 0$ is an increasing function in the inequality.

So now we only need to control the upper bound of $$\int\chi_{[1,Q]}(\rho)(d\mu_{Q^iM}-d\mu_{C\times \RR^k}).$$ Let us estimate the integration on $\{r\geq (10\cdot  C_0d)^{\frac{1}{3}}\}$ and $\{r< (10\cdot  C_0d)^{\frac{1}{3}}\}$ separately.

For the $\{r\geq (10\cdot  C_0d)^{\frac{1}{3}}\}$ part, we have graphicality. More precisely, similarly as in the proof of Proposition \ref{p:lower-bound}, from Lemma \ref{l:graph-C2} and \eqref{e:graph-est}, we have $Q^{i}M\,\cap\,(B_Q\setminus B_{\frac{1}{Q^2}})\,\cap \{r\geq (10\cdot C_0d)^\frac{1}{3}\}$ can be expressed as graphs of $u_{i}$ over some subset $\Omega_i$ and $(C\times \RR^k)\cap (B_{Q(1-C_0d^{\frac{1}{3}})}\setminus B_{\frac{1}{Q^2}})\cap\{r>(10\cdot C_0d)^{\frac{1}{3}}\}\subset \Omega_{i}\subset (C\times \RR^k)\cap (B_Q\setminus B_{\frac{1}{Q^2}})\cap\{r>(10\cdot C_0d)^{\frac{1}{3}}\}$

From \eqref{e:volume element} and \eqref{e:normal product} in the proof of Lemma \ref{l:perp-est} and that $A_C$ is $\frac{\text{Id}}{r}$ on the first $S^3$ direction and  $-\frac{\text{Id}}{r}$ on the second $S^3$ direction, we have that  \begin{align}\label{e:volume-expand}
    X^*(d\mu_{Q^iM})=&(1-\frac{u_i^2}{r^2})^3\cdot|(\text{Id}-u_iA_C)^{-1}(Du_i)+\nu_C|\cdot d\mu_{C\times \RR^k}\\ \notag =&(1+\frac{1}{2}(|Du_i|^2-6\cdot\frac{u_i^2}{r^2})+O((\frac{|u_i|}{r}+|Du_i|)^3))\cdot d\mu_{C\times \RR^k}.
\end{align}

And note that 
\begin{align}
    \chi_{[1,Q]}(\sqrt{\rho^2+u_i^2})-   \chi_{[1,Q]}(\rho)= \frac{\chi'_{[1,Q]}(\rho)}{2\rho}\cdot u_i^2+O((\frac{|u_i|}{\rho})^4\cdot \rho).
\end{align}
Combining with Lemma \ref{l:graph-C2}, we have that in this domain, $\frac{|u_i|}{r}+|Du_i|\leq C_0dr^{-3}$ and 
$$\int_{\{r\geq (10\cdot C_0d)^{\frac{1}{3}}\}} \chi_{[1,Q]}\cdot O(((\frac{|u_i|}{\rho})^4\cdot \rho+(\frac{|u_i|}{r}+|Du_i|)^3))\cdot d\mu_{C\times \RR^k}=O(\int_{ r=(10\cdot C_0d)^{\frac{1}{3}}}^Qr^6(d^4r^{-8}+d^3r^{-9})dr)=O(d^{\frac{7}{3}})$$
So we have 
\begin{align}
    &\int_{\{r\geq (10\cdot C_0d)^{\frac{1}{3}}\}}\chi_{[1,Q]}(\rho)(d\mu_{Q^iM}-d\mu_{C\times \RR^k})\\ =&\int_{(C\times \RR^k)\cap (B_{Q(1-C_0d^{\frac{1}{3}})}\setminus B_{\frac{1}{Q^2}})\cap\{r>(10\cdot C_0d)^{\frac{1}{3}}\}}\chi_{[1,Q]}(\sqrt{\rho^2+u_i^2})\cdot X^*(d\mu_{Q^iM})-\chi_{[1,Q]}(\rho)\cdot d\mu_{C\times \RR^k}\notag\\ =&\int_{(C\times \RR^k)\cap (B_{Q(1-C_0d^{\frac{1}{3}})}\setminus B_{\frac{1}{Q^2}})\cap\{r>(10\cdot C_0d)^{\frac{1}{3}}\}}\frac{1}{2}\cdot[\chi_{[1,Q]}(\rho)\cdot(|Du_i|^2-6\cdot\frac{u_i^2}{r^2})+\frac{\chi'_{[1,Q]}(\rho)}{\rho}\cdot u_i^2]\cdot d\mu_{C\times \RR^k}+O(d^{\frac{7}{3}}).\notag
\end{align}
Let us use integration by part to estimate it. As $Lu_i+Q(u_i)=0$ and combining with Lemma \ref{l:graph-C2} we have\begin{align}
    &\text{div}(\chi_{[1,Q]}(\rho)(u_i\cdot D u_i))-\chi_{[1,Q]}(\rho)(|Du_i|^2-\frac{6}{r^2}u_i^2)-\chi'_{[1,Q]}(\rho)(u_i\cdot\partial_\rho u_i)\\=&\chi_{[1,Q]}\cdot u_i\cdot Lu_i=-\chi_{[1,Q]}\cdot u_i\cdot Q(u_i)=O(d^3r^{-9})\notag
\end{align}
and as before $\int_{ r=(10\cdot C_0d)^{\frac{1}{3}}}^Qr^6\cdot d^3r^{-9}\cdot dr=O(d^{\frac{7}{3}})$, so by integration by part, we have  
\begin{align}\label{e:ourside-1}
    &\int_{\{r\geq (10\cdot C_0d)^{\frac{1}{3}}\}}\chi_{[1,Q]}(\rho)(d\mu_{Q^iM}-d\mu_{C\times \RR^k})\\ =&\int_{(C\times \RR^k)\cap (B_{Q(1-C_0d^{\frac{1}{3}})}\setminus B_{\frac{1}{Q^2}})\cap\{r=(10\cdot C_0d)^{\frac{1}{3}}\}}\chi_{[1,Q]}(\rho)(u_i\cdot  \partial_ru_i)\notag\\ \notag&+\int_{(C\times \RR^k)\cap (B_{Q(1-C_0d^{\frac{1}{3}})}\setminus B_{\frac{1}{Q^2}})\cap\{r>(10\cdot C_0d)^{\frac{1}{3}}\}}\frac{\chi'_{[1,Q]}(\rho)}{\rho}\cdot (u_i^2- u_i\cdot \rho\cdot\partial_\rho u_i)+O(d^{\frac{7}{3}}).\end{align}
 From Lemma \ref{l:perp-est}
\begin{align}\label{e:ourside-2}
&|\int_{(C\times \RR^k)\cap (B_{Q(1-C_0d^{\frac{1}{3}})}\setminus B_{\frac{1}{Q^2}})\cap\{r>(10\cdot C_0d)^{\frac{1}{3}}\}}\frac{\chi'_{[1,Q]}(\rho)}{\rho}\cdot  u_i\cdot(u_i- \rho\cdot\partial_\rho u_i)|\\ \leq& (\int_{(C\times \RR^k)\cap (B_{Q(1-C_0d^{\frac{1}{3}})}\setminus B_{\frac{1}{Q^2}})\cap\{r>(10\cdot C_0d)^{\frac{1}{3}}\}}u_i^2)^\frac{1}{2}\cdot(\int_{(B_{Q^{-i+1}}\setminus B_{Q^{-i}})\cap M}\frac{|X^\perp|^2}{|X|^{n+2}})^{\frac{1}{2}}\notag\\ \leq& Cd(\int_{r=(10\cdot C_0d)^{\frac{1}{3}}}^Q r^6r^{-6})\cdot \mathcal{E}_{i}^{\frac{1}{2}}\leq Cd\mathcal{E}_{i}^{\frac{1}{2}}.\notag
\end{align}
And as from Lemma \ref{l:graph-C2}
\begin{align}\label{e:ourside-3}
|    \int_{(C\times \RR^k)\cap (B_{Q(1-C_0d^{\frac{1}{3}})}\setminus B_{\frac{1}{Q^2}})\cap\{r=(10\cdot C_0d)^{\frac{1}{3}}\}}\chi_{[1,Q]}(\rho)(u_i\cdot  \partial_ru_i)|\leq Cr^6\cdot (C_0dr^{-2})\cdot (C_0dr^{-3})\leq Cd^{\frac{7}{3}}.
\end{align}
So combining \eqref{e:ourside-1}, \eqref{e:ourside-2} and  \eqref{e:ourside-3}, we have 
\begin{align}\label{e:outside}
    \int_{\{r\geq (10\cdot C_0d)^{\frac{1}{3}}\}}\chi_{[1,Q]}(\rho)(d\mu_{Q^iM}-d\mu_{C\times \RR^k})\leq C(d^{\frac{7}{3}}+d\mathcal{E}_{i}^{\frac{1}{2}}).
\end{align}

 On the other hand, $\int_{\{r\leq (10\cdot C_0d)^{\frac{1}{3}}\}}\chi_{[1,Q]}(\rho)(d\mu_{Q^iM}-d\mu_{C\times \RR^k})$ can be estimated in a standard way using monotonicity formula. More precisely,  we can find a covering of $\{r\leq (10\cdot C_0d)^{\frac{1}{3}}\}\cap Q^iM\cap (B_Q\setminus B_{1}) $ by $\{B_{2(10\cdot C_0d)^{\frac{1}{3}}}(\mathbf{0},z_i)\}_{i=1}^N$, where $|z_i|\in [1,Q]$ and $B_{(10\cdot C_0d)^{\frac{1}{3}}}(\mathbf{0},z_i)$ are mutually disjoint. From monotonicity formula, we further know that 
 \begin{align}
     \frac{\mu_{Q^iM}(B_{2(10\cdot C_0d)^{\frac{1}{3}}}(\mathbf{0},z_i))}{(2(10\cdot C_0d)^{\frac{1}{3}})^n}\leq C\mu_{Q^iM}(B_{Q^2})= CQ^{2n}\cdot\frac{\mu_{M}(B_{Q^{2-i}})}{Q^{{(2-i)}n}}\leq C_M.
 \end{align}
And the disjointness implies $N\leq C\cdot (2(10\cdot C_0d)^{\frac{1}{3}})^{-k}$. So combining with $n=7+k$ we know that 
\begin{align}
    \mu_{Q^iM}(\{r\leq (10\cdot C_0d)^{\frac{1}{3}}\}\cap (B_Q\setminus B_{1}) )\leq C\cdot (2(10\cdot C_0d)^{\frac{1}{3}})^{-k}\cdot C_M\cdot (2(10\cdot C_0d)^{\frac{1}{3}})^n\leq Cd^\frac{7}{3}.\end{align}

Similarly for $C\times \RR^k$. So we have 
\begin{align}\label{e:inside}
    \int_{\{r\leq (10\cdot C_0d)^{\frac{1}{3}}\}}\chi_{[1,Q]}(\rho)(d\mu_{Q^iM}-d\mu_{C\times \RR^k})\leq Cd^{\frac{7}{3}}.
\end{align}
So combining \eqref{e:change to cutoff}, \eqref{e:outside} and \eqref{e:inside}, we have 
\begin{align}
    \Theta_{Q^iM}(1)-\Theta_{C\times \RR^k}\leq C(d^{\frac{7}{3}}+d\mathcal{E}_{i}^\frac{1}{2}),
\end{align}
which finishes the proof.

\end{proof}

Now we are ready to prove the uniqueness of tangent cone and give an estimate of convergence rate.
\begin{Thm}[Uniqueness of tangent cone and convergence rate]
   Given  a minimal hypersurface $M\subset \RR^8\times \RR^k$ such that it has $C\times \RR^k$ as a tangent cone at $(\mathbf{0},\mathbf{0})$. Then all rescaling of $\lambda_iM$ converges to $C\times \RR^k$ for any $\lambda_i\to\infty$. And also we have 
   \begin{align}
       E_N&\leq C_M\cdot N^{-7}.
   \end{align}
\end{Thm}

\begin{proof}
   As we discussed in the begining of this section, from \eqref{d:di-1}, \eqref{d:di-2}, \eqref{e:d-1}, \eqref{e:d-2} and Lemma \ref{l:Rot-con-d}, we have that it suffices to prove \eqref{e:Goal}, that is     $$\sum_{i=1}^\infty d_i<\infty.$$

Then let us  recall the notation \begin{align}
   I_{\text{linear}}&=\{ i\geq i_0: d_i\geq \frac{1}{4}(d_{i-1}+d_{i+1})\}\\
    I_{\text{non-linear}}&=\{i\geq i_0: i\notin I_{\text{linear}}\}=\{i\geq i_0:  d_i< \frac{1}{4}(d_{i-1}+d_{i+1})\}.
\end{align}
And \begin{align}
        \mathcal{E}_i&=\Theta_M(Q^{-i+1})-\Theta_M(Q^{-i}),\\
         {E}_{i}:&= \Theta_M(Q^{-i})-\Theta_{C\times \RR^k}.
    \end{align}\textbf{}
Then from Proposition \ref{p:lower-bound} and  Proposition \ref{p:upper-bound}, we know that for $i\in I_{\text{linear}}$,
\begin{align}\label{e:linear-1}
   E_{i-1}-E_i&\geq C_Md_i^\frac{8}{3},\\ \label{e:linear-2}
  E_i&\leq C_M(d_i( E_{i-1}-E_i)^{\frac{1}{2}}+d_i^{\frac{7}{3}})\, \leq C_M(E_{i-1}-E_i)^{\frac{7}{8}}.    
\end{align}

Thus intuitively we would expect $E_i=O(i^{-7})$ and $d_i=O(i^{-3})$ and thus would expect to control $d_i$  by the $E_i^{\frac{2}{7}}-E_{i-1}^{\frac{2}{7}}$ for $i\in I_{\text{linear}}$. Indeed we can accomplish this by 
\begin{align}
{E}_{i-1}^{\frac{2}{7}}-E_{i}^{\frac{2}{7}}\geq& \frac{2}{7}E_{i-1}^{-\frac{5}{7}}(E_{i-1}-E_i)\geq C(E_i+E_{i-1}-E_{i})^{-\frac{5}{7}}\cdot(E_{i-1}-E_i)\\ \geq& C((E_{i-1}-E_i)^{\frac{7}{8}}+(E_{i-1}-E_i))^{-\frac{5}{7}}\cdot (E_{i-1}-E_i)\geq C(E_{i-1}-E_i)^{\frac{3}{8}}\geq C_Md_i\notag
\end{align}
where we used $E_{i-1}-E_i\leq C_M$ from monotonicity formula.

Combining with that for $i\in I_{\text{non-linear}}$ we have $ d_i< \frac{1}{4}(d_{i-1}+d_{i+1})$, we know that for any $i\geq i_0$,  
\begin{align}
    d_i\leq  \frac{1}{4}(d_{i-1}+d_{i+1})+C_M'({E}_{i-1}^{\frac{2}{7}}-E_{i}^{\frac{2}{7}}).
\end{align}
So sum from $i_0$ to $i_0+k$ we get
\begin{align}
    \sum_{i=i_0}^{i_0+k}d_i\leq \frac{1}{4}(d_{i_0-1}+d_{i_0+k+1})+\frac{1}{2}\sum_{i=i_0}^{i_0+k}d_i+C_M'(E_{i_0-1}^{\frac{2}{7}}-E_{i+k}^{\frac{2}{7}}),
\end{align}
and thus 
\begin{align}\label{e:sum-control}
    \sum_{i=i_0}^{i_0+k}d_i\leq \frac{1}{2}(d_{i_0-1}+d_{i_0+k})+C_M'(E_{i_0-1}^{\frac{2}{7}}-E_{i+k}^{\frac{2}{7}}).
\end{align}

As we know that from  \eqref{e:d-2} that $d_{i_0+k}\to0$ and as $E_{i+k}\to 0$ as $k\to \infty$ from monotonicity, we have that \begin{align}
    \sum_{i=i_0}^{\infty}d_i<\infty.
\end{align}
And this proves \eqref{e:Goal} and finishes the proof of uniqueness of tangent cone. 

For the convergence rate estimate, we denote the sum of $d_i$ omitting the first $m$ terms as  
\begin{align*}
    S_m=\sum_{i=m+1}^\infty d_i.
\end{align*}
Then from \eqref{e:sum-control} we have
\begin{align*}
    S_{i}\leq \frac{1}{2}(S_{i-1}-S_{i})+C_ME_{i}^{\frac{2}{7}}
\end{align*}
    and thus 
    \begin{align}\label{e:sum-est}
    S_{i}\leq \frac{1}{3}S_{i-1}+C_ME_{i}^{\frac{2}{7}}.
\end{align}
 And from Proposition \ref{p:upper-bound} we have 
 \begin{align}\label{e:ei-est}
     E_i\leq C_M(S_{i-2}-S_{i+1})[(E_{i-1}-E_i)^{\frac{1}{2}}+(S_{i-2}-S_{i+1})^{\frac{4}{3}}].
 \end{align}
Note that both $E_i$ and $S_i$ are decreasing with respect to $i$. To get a growth estimate, since an easy contradiction argument shows that for any $N\gg 1$ there is an $i_N\in[2N+1,4N]$ such that  
\begin{align*}
    E_{i_N-1}-E_{i_N}\leq& \frac{2}{N}(E_{2N}-E_{4N})<\frac{2}{N}E_{2N},\\
    S_{i_N-2}-S_{i_N+1}\leq& \frac{6}{N}(S_{2N}-E_{4N})<\frac{6}{N}S_{2N}.
\end{align*}
Thus combining with \eqref{e:ei-est} and the monotonicity of $E_i$, we have 
\begin{align}
    E_{4N}\leq E_{i_N}\leq C_M\frac{S_{2N}}{N}((\frac{2}{N}E_{2N})^{\frac{1}{2}}+(\frac{2}{N}S_{2N})^{\frac{4}{3}}).
\end{align}
And from \eqref{e:sum-est} we have 
\begin{align*}
    \sum_{j=0}^N\frac{1}{3^j}S_{2N-j}\leq \sum_{j=0}^N(\frac{1}{3^{j+1}}S_{2N-j-1}+\frac{C_M}{3^j}E^{\frac{2}{7}}_{2N-j}),
\end{align*}
which after cancellation we get that 
\begin{align}\label{e:sum-upper}
    S_{2N}\leq C_M(3^{-N}+E_{N}^{\frac{2}{7}})
\end{align}
Plugging \eqref{e:sum-upper} into \eqref{e:ei-est} and using the monotonicity of $E_i,S_i$ gives
\begin{align}\label{e:Ei-induction}
    E_{4N}\leq C_M\frac{3^{-N}+E_{N}^{\frac{2}{7}}}{N}[(\frac{1}NE_N)^{\frac{1}{2}}+(\frac{1}{N}(3^{-N}+E_{N}^{\frac{2}{7}}))^{\frac{4}{3}}].
\end{align}
As we aimed at showing $E_i=O(i^{-7})$ suggested by \eqref{e:linear-2}, let us prove it by induction. Assume $E_N\leq C_0^7N^{-7}$ for some $C_0\gg 1$, then from \eqref{e:Ei-induction} and that $3^{-N}<N^{-2}$ we have 
\begin{align}
    E_{4N}\leq C_M\frac{(1+C_0^{2})N^{-2}}{N}[C_0^{\frac{7}{2}}N^{-4}+\frac{1}{N^{\frac{4}{3}}}((1+C_0^{{2}})N^{-2})^{\frac{4}{3}}]\leq (C_MC_0^{\frac{11}{2}})(4N)^{-7}<C_0^7(4N)^{-7},
\end{align}
given $C_0\gg C_M$. Thus by induction $E_{4^kN}\leq C_0(4^kN)^{-7}$ and for all $4^kN\leq i< 4^{k+1}N$, $E_i\leq E_{4^kN}\leq C_0(4^kN)^{-7}=4^7C_0(4^{k+1}N)^{-7}<4^7C_0i^{-7}$. So we know 
\begin{align}
    E_i\leq C_0i^{-7},\,i\geq i_0 .
\end{align}
\end{proof}

\section{Proof for \texorpdfstring{$C_{2,4}\times \RR^k$}{}}\label{s:C24 unique}
In this section, we will prove that the argument for $C_{3,3}\times \RR^k$ works for $C_{2,4}\times \RR^k$. Due to the similarity of the arguments, we will only highlight the difference. 

First of all, Proposition \ref{p:non-concentration} holds for $C_{2,4}$ directly and the precise estimate on $b_\pm$ is not needed in this step. Also note that the linear Jacobi fields are same as in $C_{3,3}\times \RR^k$ and the only non-integrable one is also of the form $\Phi_P(r,\theta_1,\theta_2,y)=\frac{P(y)}{r^2}-\frac{1}{6}\Delta_yP$ where $y\in\RR^k$, $\theta_1\in S^2$ and $\theta_2\in S^4$.

And then we can go through the same arguments and the key difference is that the $H_1$ and $H_{-1}$ are not invariant with respect to reflection as $C_{2,4}$ is not. More precisely, from \cite{FTW26} we have that $H_1$ and $H_{-1}$ can be written as graph of $h_1$ and $h_{-1}$ such that
\begin{align}
    h_1(r)=r^{-2}+b_+r^{-3}+O(r^{-5}),\\
     h_{-1}(r)=-r^{-2}-b_-r^{-3}+O(r^{-5}).
    \end{align}
    And \begin{align}
        b_++b_-<0.
    \end{align}

Then we know that Remark \ref{r:barrier-asymp} also holds for 
\begin{align}
    h_a(r)&=ar^{-2}+b_{\text{sgn(a)}}\cdot a\cdot |a|^{\frac{1}{3}}r^{-3}+O(|a|^2r^{-5}),\\
    h'_a(r)&=-2ar^{-3}-3b_{\text{sgn(a)}}\cdot a\cdot |a|^{\frac{1}{3}}r^{-4}+O(|a|^2r^{-6}).
    \end{align}

Thus for \eqref{e:non-cone 4} we have 
\begin{align}\label{e:c24-boundary}
     (\partial_r u_i\cdot \Phi_P-u_i\cdot \partial_r \Phi_P)\big|_{r=Ad_i^{\frac{1}{3}}}=-b_{\text{sgn}(P(y))}|P(y)|^{\frac{7}{3}}A^{-6}d_i^{-\frac{2}{3}}+O(A^{-8}d_i^{-\frac{2}{3}})+o(1)\cdot A^{-2}d_i^{-\frac{2}{3}}.
\end{align}
So for the boundary term in \eqref{e:non-cone 3}, we have 
\begin{align}
    &\int_{(C\times \RR^k)\cap (B_{1}\setminus B_{\frac{1}{Q}})\cap \{r= Ad_i^{\frac{1}{3}}\}}\chi_Q(\rho)\cdot(\partial_r u_i\cdot \Phi_P-u_i\cdot \partial_r \Phi_P)\\ \notag=& |\Gamma(C)| \int_{\RR^k\cap(B_1\setminus B_{\frac{1}{Q}})}-b_{\text{sgn}(P(y))}\cdot\chi_Q(\sqrt{|y|^2+(Ad_i^{\frac{1}{3}})^2})\cdot |P(y)|^{\frac{7}{3}}+O(A^{-2}d_i^{\frac{4}{3}})\\ \notag=&|\Gamma(C)| \int_{\RR^k\cap(B_1\setminus B_{\frac{1}{Q}})}-\frac{b_{+}+b_-}{2}\cdot\chi_Q(\sqrt{|y|^2+(Ad_i^{\frac{1}{3}})^2})\cdot |P(y)|^{\frac{7}{3}}+O(A^{-2}d_i^{\frac{4}{3}})\\ \notag=&-C_P'\cdot\frac{b_{+}+b_-}{2}\cdot d_i^{\frac{4}{3}}+O(A^{-2}d_i^{\frac{4}{3}}),
\end{align}
where we used $P(-y)=-P(y)$ as $P$ is a homogeneous degree 3 polynomial and that $b_-+b_+<0$ from \cite{FTW26}. All other arguments are the same as $C_{3,3}\times \RR^k$.

\section{Higher codimensions}\label{s:codim}

In this section we prove rigidity and uniqueness in higher codimension. Let $n=7+k$ and 
\begin{equation*}
    \cC = C_0 \times \RR^k \subset V = \RR^8 \times \RR^k, \quad \RR^{n+1+l} = V \times V^{\perp}, \quad Y=(x,y,w),
\end{equation*}
where $C_0 = C_{3,3}$ or $C_{2,4}$ and $w\in V^{\perp}$. We still use $a(x)$ defined in \eqref{e:leave coeff}.

\begin{Thm}\label{t:codim}
    Given $k\ge 1$ and $l\ge 0$, let $M$ be a stationary integral $n$-varifold in a neighborhood of $0$ in $\RR^{n+1+l}$. If $\cC$ occurs as a multiplicity-one tangent cone of $M$ at $0$, then it is the unique tangent cone at $0$. Moreover, for any $0<\alpha<\frac{\sqrt{73}-7}{2}$ and all sufficiently small $\rho$, we have
    \begin{align}
        0\le \Theta_M(\rho) - \Theta_\cC \le C_M (-\log \rho)^{-7}, \label{e:higherexcess} \\
        \sup_{Y\in M\cap B_{\rho}} \dist(Y,V)\le C_{M,\alpha}\rho^{1+\alpha}. \label{e:higherfixed}   \end{align}
        Theorem $\ref{t:rigidity}$ also holds in this setting.
\end{Thm}

\begin{Rem}
    The exponent $(\sqrt{73} - 7)/2$ is the gap between $1$ and the next homogeneity $(\sqrt{73} - 5)/2$ for harmonic functions on $\cC$, as computed below.
\end{Rem}

Our treatment of the extra normal directions is motivated by the work of Colding-Minicozzi \cites{CM20,CM23} on round shrinking cylinders. In their proof of uniqueness, the components of a Jacobi field perpendicular to the span of the cylinder come from rotations, see \cite{CM23}*{Section 3}. See also Zhu \cite{Z25} for a different proof and for more general cylindrical shrinkers. 

Here, for $X\in\cC$, the observation is that a degree one harmonic function on $\cC$ bounded on the link is the restriction of a linear function. The gap to the next homogeneity gives the decay of the distance to an affine $(n+1)$-plane in Lemma \ref{l:codimheight}.

Since $a(x)=0$ only gives $(x,y)\in \cC$, we also need to estimate $w$. We will use the equation $\Delta_M w=0$ and the fact that the error in the equation for the projection onto $V$ is quadratic in $Dw$.

\subsection{The distance to the span}
Let us first compute the Jacobi fields used in Section 3 and the harmonic functions on $\cC$. For the expansion in homogeneous solutions see Simon \cite{S21}*{Section 3 and Appendix} and, for harmonic functions, Wang \cite{W25}*{Section 3}. We give the calculation for the two cones here.

\begin{Lem}\label{l:codimspectrum}
Let $L=\Delta_{\cC}+6r^{-2}$, where $r=|x|$. If $Lu=0$, $u$ is homogeneous of degree one and $r^2u$ is bounded on the link, then
\begin{align}\label{e:codimjac}
    u(X) = \langle AX, \nu_C \rangle + \frac{P(y)}{r^2} - \frac{1}{6}\Delta_y P, \quad X=(r\theta,y),
\end{align}
where $A$ is skew-symmetric on $V$ and $P$ is a homogeneous cubic polynomial. Suppose $\Delta_{\cC} f =0$ on $\cC \cap B_1 \cap \{r>0\}$ and $\sup_{\cC \cap B_s \cap \{r>0\}} |f|< \infty$ for each $s<1$. Then for some affine function $l$ on $V$ and for any $0<t<1$ we have
\begin{align}\label{e:codimaff}
 t^{-n-2} \int_{ \cC\cap B_t} |f-l|^2 \leq t^{2\alpha_*} \int_{\cC\cap B_1} |f|^2,\quad \alpha_*=\frac{\sqrt{73}-7}{2}.
\end{align}
\end{Lem}

\begin{proof}
    Let us give the calculation for $\cC = C_{p,q} \times \RR^k$, $m=p+q\ge 6$. Denote the link of $C_{p,q}$ by $\Gamma$. For the eigenfunction $-\Delta_\Gamma \varphi = \lambda \varphi$ and $\kappa = m$ or $0$, we have
    \begin{equation*}
        (\Delta_{\cC} + \frac{\kappa}{r^2} )(r^{\gamma} \varphi g(r,y)) = r^\gamma \varphi ( g_{rr} + \frac{m+2\gamma}{r}g_r + \Delta_y g), \quad \gamma(\gamma+m-1) = \lambda - \kappa, \quad \gamma> - \frac{m-1}{2}.
    \end{equation*}

For a homogeneous polynomial $P_j$ of degree $j$ in $y$, take
\begin{align*}      v=r^\gamma \varphi \sum_{i=0}^{\lfloor j/2 \rfloor} c_i r^{2i} \Delta_y^i P_j, \quad c_0=1, \quad c_i = -\frac{c_{i-1}}{2i(2\gamma+m+2i-1)}.
\end{align*}
Then $(\Delta_\cC + \kappa/r^2) v=0$ and $v$ is homogeneous of degree $d=\gamma+j$.

We now take $m=6$. Denote $\Sigma=\cC \cap S^n$ in $V$ and $\psi = v|_\Sigma$. Then
\begin{align*}
    -(\Delta_\Sigma + \kappa/r^2) \psi = d(d+n-2) \psi.
\end{align*}

For fixed $\varphi$, denote by $\psi_j$ the above eigenfunction corresponding to $P_j$. Since $\gamma\geq -2$, for $j\ne l$, integrating by parts gives
\begin{align*}
    (j-l)(2\gamma+j+l+n-2) \int_{\Sigma\cap\{r>\delta\}}\psi_j\psi_l = \int_{\Sigma\cap\{r=\delta\}} (\psi_j\partial_\nu\psi_l - \psi_l\partial_\nu\psi_j) = O(\delta^{2\gamma+5}) \to 0.
\end{align*}
Thus $\psi_j$ and $\psi_l$ are orthogonal.

On $\Sigma$, we have
\begin{align*}
    \psi_j = r^\gamma \varphi Q_j, \quad  Q_j = \sum_{i=0}^{\lfloor j/2 \rfloor} c_i(1 - |y|^2)^i \Delta_y^i P_j.
\end{align*}

As $Q_j= P_j$ on $\partial B_1^k$, $Q_j$ determines $P_j$. Thus by orthogonality, counting dimensions shows that the $Q_j$'s with $j\leq N$ span all polynomials of degree at most $N$.
Recall that
\begin{align*}
    d\mu_\Sigma = r^5 d\mu_\Gamma dy.
\end{align*}
The density of polynomials in $L^2(B_1^k,r^{2\gamma+5}dy)$ then gives an orthonormal basis of $L^2(\Sigma)$ after varying $\varphi$ and orthonormalizing for each $j$.

For $\kappa =6$, since $u$ is homogeneous of degree one, on $\Sigma$ we have
\begin{align*}
    -(\Delta_\Sigma + 6/r^2)u=(n-1)u.
\end{align*}
By interior estimates, $|u|+r|\na u|\leq Cr^{-2}$. Integrating by parts as above gives
\begin{align*}
    (d(d+n-2) -(n-1)) \int_\Sigma u\psi=0.
\end{align*}
Since $d\geq-2$, only the terms with $d=1$ occur in the expansion of $u$.

Recall that
\begin{align*}
    \lambda = \frac{6}{p}l_1 (l_1+p-1) + \frac{6}{q}l_2 (l_2+q-1), \quad  l_1, l_2= 0, 1, \ldots.
\end{align*}
For $\kappa = 6$, $d = 1$ gives
\begin{align*}
    (\lambda,\gamma,j) = (0,-2,3), \quad  (6,0,1), \quad  (12,1,0).
\end{align*}
The last two give rotations mixing $\RR^8$ with $\RR^k$ and rotations mixing the two factors of $\RR^8$, respectively. The first gives $r^{-2}(P_3-r^2 \Delta_y P_3/6)$, proving \eqref{e:codimjac}.

For $\kappa = 0$, let $g(\rho) = \int_\Sigma f(\rho X) \psi(X) d\mu_\Sigma (X)$.
Integrating by parts as above gives
\begin{align*}
    \rho^2g'' + (n-1) \rho g' = d (d+n-2) g,
\end{align*}
so $g(\rho)=b_1\rho^d+b_2\rho^{2-n-d}$. Since $f$ is bounded near the origin and $d\geq0$, we have $b_2=0$. The first three values of $\gamma$ are $0,1,(\sqrt{73}-5)/2$. The terms of degree $0$ and $1$ give an affine function $l$. Writing $f-l= \sum_{d \geq 1+\alpha_*}\rho^d f_d$, we have
\begin{align*}
    t^{-n-2} \int_{\cC\cap B_t}|f-l|^2 =\sum_{d\geq 1+\alpha_*}\frac{t^{2d-2}}{n+2d}\int_\Sigma |f_d|^2 \leq t^{2\alpha_*}\int_{\cC\cap B_1}|f|^2.
\end{align*}
\end{proof}

For a stationary integral $n$-varifold $M$, denote
\begin{align}\label{e:heightdef}
    h_M(s)^2 = s^{-n-2} \inf_\Pi \int_{B_s} \dist^2 (Y,\Pi) d\mu_M(Y)
\end{align}
where $\Pi$ runs over all affine $(n+1)$-planes. We allow translations since the constant term of $f$ in Lemma \ref{l:codimspectrum} need not vanish. 

\begin{Lem}\label{l:codimheight}
Given $0< \alpha< \alpha_*$, if $\mathbf d_{B_2}(M,\cC)$ is sufficiently small, then
\begin{align}\label{e:heightdecay}
h_M(1/2) \le 2^{-\alpha}h_M(1).
\end{align}
\end{Lem}

\begin{proof}
Suppose by contradiction that $M_i\to\cC$ and $h_{M_i}(1/2)>2^{-\alpha}h_i$, where $h_i=h_{M_i}(1)>0$. Let $\Pi_i$ be a minimizing affine plane in \eqref{e:heightdef} at scale $1$. Since $\cC$ spans $V$, $\Pi_i\to V$. After rotations converging to the identity, we may assume $\Pi_i=V+b_i$ for some $b_i\in V^\perp$ with $b_i\to0$.

Set $f_i=(w-b_i)/h_i$. By stationarity,
\begin{align*}
    \Delta_{M_i}f_i=0,\quad \int_{B_1}|f_i|^2d\mu_{M_i}=1.
\end{align*}
For $s<1$, by the mean value inequality,
\begin{align*}
    \sup_{M_i\cap B_s}|f_i|^2\leq C_s\int_{B_1}|f_i|^2d\mu_{M_i}=C_s.
\end{align*}
By Allard regularity and interior estimates, passing to a subsequence, $f_i\to f$ smoothly on compact subsets of $\cC\cap B_1\cap\{r>0\}$, where
\begin{align*}
    \Delta_\cC f=0,\quad \sup_{\cC\cap B_s\cap\{r>0\}}|f|^2\leq C_s, \quad \int_{\cC\cap B_1}|f|^2\leq1.
\end{align*}
Moreover,
\begin{align*}
    \limsup_{i\to\infty} \int_{B_s\cap\{r<\delta\}}|f_i|^2d\mu_{M_i} \leq C_s\mu_\cC(B_s\cap\{r<\delta\})\leq C_s\delta^7.
\end{align*}

Let $l:V\to V^\perp$ be the affine function given by Lemma \ref{l:codimspectrum} applied to each component of $f$.
Taking the graph of $b_i+h_i l$ over $V$ in \eqref{e:heightdef}, we get
\begin{align*}
    2^{-2\alpha} &\leq\limsup_{i\to\infty}\frac{h_{M_i}(1/2)^2}{h_i^2}\\
    &\leq 2^{n+2}\lim_{i\to\infty} \int_{B_{1/2}}|f_i-l(x,y)|^2d\mu_{M_i}\\
    &=2^{n+2}\int_{\cC\cap B_{1/2}}|f-l|^2
    \leq 2^{-2\alpha_*},
\end{align*}
contradicting $\alpha<\alpha_*$.
\end{proof}

\subsection{Graph estimates and the behavior near the axis} \label{s:codimgraph}

In the rest of this section write $C=C_0$, $\Gamma= C\cap S^7$ and $\rho=|X|$ for $X=(r\theta,y)\in\cC$. Let us consider a sequence of stationary integral $n$-varifolds $M_i\to\cC$ with multiplicity one on a fixed open annulus. Assume on this annulus that
\begin{align}\label{e:codimassumption}
 |a(x)|\leq Kd_i,\quad |w|\leq\sigma_i\leq Kd_i,\quad 0<d_i\to 0.
\end{align}
Here $d_i$ may be any sequence satisfying \eqref{e:codimassumption}.

\begin{Pro}\label{p:codimgraph}
On compactly contained annuli, for $r>A_0 d_i^{1/3}$, $M_i$ can be written as the graph
\begin{align*}
 Y_i(X)=(S_i(X),v_i(X)),
\end{align*}
where $S_i(X)=X+u_i(X)\nu_C(X)$, and $v_i$ takes values in $V^\perp$. For $A_0$ sufficiently large depending on $K$ and the annuli, we have
\begin{align}
 \sum_{j=0}^2 r^j|\nabla^ju_i|&\leq C d_i r^{-2},\quad \sum_{j=0}^2 r^j|\nabla^jv_i|\leq C\sigma_i,\label{e:codimC2}\\
 |Lu_i+Q(u_i)|&\leq C\sigma_i^2r^{-3}, \quad |Q(u_i)|\leq Cd_i^2r^{-7}.\label{e:higherforced}
\end{align}
Moreover, if $u_i/d_i \to \la BX,\nu_C \ra + \Phi_P$ away from the axis, where $B$ is skew-symmetric on $V$ and $P$ is a homogeneous cubic polynomial, then for $y_i\to y_0$ with $(0,y_0,0)$ in the annulus,
\begin{align}\label{e:leafblowup}
    d_i^{-1/3}(M_i-(0,y_i,0)) \to H_{P(y_0)} \times\RR^k\subset V.
\end{align}
In particular, Proposition  \ref{p:boundary-behavior} holds in this setting.
\end{Pro}

\begin{proof}
As in Appendix \ref{a:Lemma proof}, we first show graphicality when $r/d_i^{1/3} \to \infty$. By Allard regularity \cite{A72} we only need to consider $r_i\to 0$ and centers $(0,y_i,0)$ converging to a point in the annulus. At any scale $s_i\to 0$ with $s_i \geq r_i$ we have
\begin{align*}
    |a(x/s_i)|\leq Kd_i/s_i^3\to 0,\quad |w|/s_i\to 0.
\end{align*}
By monotonicity and constancy, any limit of $s_i^{-1}(M_i-(0,y_i,0))$ is an integer multiple of $\cC$, possibly zero. The multiplicity is one. Otherwise, varying the scale from a small fixed radius to $s_i$ gives a limit with $\mathbf d_{B_2}$-distance from $\cC$ equal to a small fixed positive number, which is impossible. Allard regularity at $|x|=1$ after rescaling by $r_i^{-1}$ gives the single graph for $r>A_0 d_i^{1/3}$ by contradiction.

By Remark \ref{r:barrier-asymp} and Section \ref{s:C24 unique}, for $x = r\theta + u_i\nu_C$,
\begin{align}\label{e:leaferror}
    |u_i|= |h_{a(x)}(r)|\leq Cd_ir^{-2}, \quad  |a(x)-r^2u_i| \leq Cd_i^{4/3}r^{-1}.
\end{align}
Note also that
\begin{align*}
    \partial_a h_a = \frac{h_a - rh_a'}{3a}\to r^{-2}
    \quad \text{as }a\to 0.
\end{align*}
Thus $D_{\nu_C}a(r\theta)=r^2$ and by homogeneity $|Da(x)|\leq C|x|^2$.

Let us omit the index $i$. Denote the induced metrics of the projection $S$ and $Y$ by $g$ and $G$ respectively. Since $G_{ab}=g_{ab}+ \la \partial_a v,\partial_b v \ra$ and $(\nu_S,0)$ is normal to $M$, by minimality,
\begin{align*}
    0 = \la \Delta_G Y,(\nu_S,0) \ra = G^{ab} \la \partial_{ab} S,\nu_S \ra= G^{ab}A^S_{ab}.
\end{align*}
In particular,
\begin{align}\label{e:projectedH}
    |H_S|= |(g^{ab}-G^{ab}) A^S_{ab}|
    \leq C|\na v|^2|A_S|.
\end{align}
By interior estimates at scale $r$ and $\Delta_Gv= 0$, we have
\begin{align*}
    |A_S|\leq C r^{-1},\quad r^j|\na^jv|\leq C_j \sigma.
\end{align*}
Thus $|H_S|\leq C\sigma^2r^{-3}$ with the corresponding H\"older estimate. Applying interior estimates to the mean curvature equation
of $S$ and using \eqref{e:leaferror} gives
\begin{align*}
    |u|+r|\na u|+r^2|\na^2u|
    \leq C (dr^{-2}+\sigma^2r^{-1}) \leq C dr^{-2}.
\end{align*}
By \eqref{e:Q-exp},
\begin{align*}
    |Lu+Q(u)| \leq C|H_S|\leq C\sigma^2r^{-3},\quad |Q(u)|\leq Cd^2r^{-7},
\end{align*}
proving \eqref{e:codimC2} and \eqref{e:higherforced}. As in Lemma  \ref{l:perp-est}, we also have
\begin{align}\label{e:highertilt}
    |u-\rho\partial_\rho u| =\frac{|\la Y,(\nu_S,0)\ra|}{|\la\nu_C,\nu_S\ra|}
    \leq 2|Y^\perp|.
\end{align}

Let us prove \eqref{e:leafblowup}. By \eqref{e:codimC2} and \eqref{e:higherforced}, passing to a subsequence, $u_i/d_i\to u_0$ smoothly away from the axis with $Lu_0=0$. Suppose $u_0=\la BX,\nu_C\ra+\Phi_P$. Then
\begin{align*}
    r^2u_0=r^2\la BX,\nu_C\ra + P(y)-\frac{r^2}{6} \Delta_y P \to P(y)\quad\text{as }r\to 0.
\end{align*}

Set $\lambda_i=d_i^{1/3}$ and $W_i=r^2(u_i/d_i-u_0)$. Recall that
\begin{align*}
    L(r^{-2}W)=r^{-2}\cL W,\quad \cL=\partial_{rr}+\frac2r\partial_r +\frac1{r^2}\Delta_\Gamma + \Delta_y.
\end{align*}
By \eqref{e:higherforced} and $\sigma_i\leq Kd_i$,
\begin{align*}
    |W_i|\leq C, \quad |\cL W_i|\leq C\big(d_ir^{-5}+\frac{\sigma_i^2}{d_ir}\big)
    \leq Cd_ir^{-5}.
\end{align*}
Fix $A>A_0$ sufficiently large. For $A\lambda_i\leq r\leq\delta<h$ and $|y-y_c|\leq h$ in the annulus, we have
\begin{align*}
    \cL\big(|y-y_c|^2+\frac{k}{3}(\delta^2-r^2)\big)=0, \quad \cL\big(\frac{2A\lambda_i}{r}  -\frac{A^3\lambda_i^3}{r^3}\big) = -\frac{6A^3d_i}{r^5}.
\end{align*}
Thus by the maximum principle,
\begin{align*}
    |W_i|\leq \sup_{r=\delta,|y-y_c|\leq h}|W_i|  +C\big(\frac{|y-y_c|^2+\frac{k}{3}(\delta^2-r^2)}{h^2} +\frac{2A\lambda_i}{r}-\frac{A^3\lambda_i^3}{r^3}\big).
\end{align*}
Taking $y=y_c$ and using \eqref{e:leaferror} gives
\begin{align}\label{e:codimphase}
    \big|\frac{a(x)}{d_i}-r^2u_0\big|  \leq \sup_{r=\delta,|y-y_c|\leq h}|W_i| +C\frac{\delta^2}{h^2}+C_A\frac{\lambda_i}{r}.
\end{align}

For $y_i\to y_0$ as in \eqref{e:leafblowup}, passing to a subsequence,
\begin{align*}
    \lambda_i^{-1}(M_i-(0,y_i,0))\to N.
\end{align*}
By monotonicity $\mu_N(B_R(Z))\leq CR^n$ for all $Z$ and $R>0$. Since $\sigma_i/\lambda_i\to0$, $N$ is contained in $V$. Moreover, by \eqref{e:codimC2} the convergence is smooth for $r>A$ and $N$ is a single graph there.

Taking $r=\lambda_i R$ and $y_c=y_i+\lambda_i z$ in
\eqref{e:codimphase}, using $a(x/\lambda_i)=a(x)/d_i$ and letting
$i\to\infty$ and then $\delta\to0$, we get
\begin{align*}
    |a(x)-P(y_0)|\leq C_A/R
\end{align*}
on the graph of $N$ at $r=R>A$, uniformly in $z\in\RR^k$. Since $|x|^2=r^2+O(r^{-4})$, the same estimate holds on $|x|=R$ for $R$ sufficiently large.

We claim that $a(x)=P(y_0)$ on $N$. Let $F$ be the closure of the projection of $\spt N$ onto $\RR^8$. It suffices to show that for
$R$ sufficiently large,
\begin{align}\label{e:codimmax}
    \max_{F\cap \overline B_R}a=\max_{ F\cap \partial B_R} a,\quad  \min_{F \cap \overline B_R}a=\min_{F \cap \partial B_R}a.
\end{align}
Suppose otherwise that
\begin{align*}
    \max_{F\cap\overline B_R}a > \max_{F\cap\partial B_R} a.
\end{align*}
The same holds for $a(x-q)$ for $|q|$ sufficiently small. We may choose $q$ so that at some $x_*\in F\cap B_R$,
\begin{align*}
    a(x_*-q)=\max_{F\cap\overline B_R}a(x-q)=c\ne0.
\end{align*}
Indeed, if the original maximum is zero, we can translate a maximizing point to the positive side of $C$.

Take $(x_j,z_j)\in\spt N$ with $x_j\to x_*$. Passing to a subsequence, $N-(0,z_j)$ converges to a stationary integral varifold touching $(q+H_c)\times\RR^k$ at $(x_*,0)$ from one side in $B_R\times\RR^k$. By the strong maximum principle \cite{SW89}, its support contains the connected component of this hypersurface in $B_R\times\RR^k$ through $(x_*,0)$. Since $H_c$ is connected and unbounded, there is $x\in F\cap\partial B_R$ with $a(x-q)=c$, a contradiction. The same argument applies to the minimum, proving \eqref{e:codimmax}.

Letting $R\to\infty$ proves the claim. By the constancy theorem and multiplicity one for $r>A$, $N=H_{P(y_0)}\times\RR^k$, proving \eqref{e:leafblowup}.

In particular, for $(x_i,y_i,w_i) \in \spt M_i$ with $x_i\to 0$ and
$y_i\to y_0$,
\begin{align}\label{e:axisphase}
    \frac{a(x_i)}{d_i} \to P(y_0).
\end{align}
Indeed, if $|x_i|/\lambda_i$ is bounded, this follows from \eqref{e:leafblowup} and the convergence of supports. If $|x_i|/\lambda_i\to\infty$, it follows from \eqref{e:codimphase}. When $u_0=0$, combining \eqref{e:axisphase} with the convergence away from the axis gives $\sup|a|=o(d_i)$ on smaller closed annuli.

\end{proof}

\subsection{The decay of volume ratio}

Let $Q$ be as in Section \ref{s:unique}. Given a stationary integral $n$-varifold $N$ close to $\cC$ in $B_{2Q}$, denote
\begin{align*}
    \cA= \overline B_Q \setminus B_{1/Q^2} ,\quad  d(N)= \min_R \max_{RN\cap(\overline B_1\setminus B_{1/Q})}|a(x)|, \quad
    \sigma = \sup_{N\cap\cA}|w|,
\end{align*}
where $R$ runs over rotations of $V$ extended by the identity on $V^\perp$. We prove both estimates on the annulus $B_Q \setminus B_1$, which corresponds to the drop $\Theta_N(Q) - \Theta_N(1)$. In particular, taking $N = Q^i R_i M$ and $w=0$ gives the estimates in Propositions \ref{p:lower-bound} and \ref{p:upper-bound} by Lemma \ref{l:Rot-con-d}.

\begin{Lem}\label{l:codimdrop}
Given $K>0$, suppose $\mathbf d_{B_{2Q}}(N,\cC)$ is sufficiently small and
$\sup_{N\cap\cA}|a(x)| + \sigma \leq Kd$ for some $d>0$ sufficiently small. Then
\begin{align}
    \Theta_N(Q)-\Theta_N(1)& \geq c_Kd^{8/3} \quad \text{if }d=d(N),\label{e:higherdrop} \\
    \Theta_N(1)-\Theta_\cC &\leq  C_K \big(d(\Theta_N(Q)-\Theta_N(1))^{1/2}+d^{7/3}+\sigma^2 \big).\label{e:higherupper}
\end{align}
\end{Lem}

\begin{proof}
Let us first prove \eqref{e:higherdrop} by contradiction. Suppose $M_i\to\cC$, $d_i=d(M_i)>0$ and
\begin{align*}
    \sup_{M_i\cap \cA}|a(x)| + \sigma_i\leq K d_i, \quad
    \Theta_{M_i}(Q) - \Theta_{M_i}(1) = o(d_i^{\frac83}).
\end{align*}
By Proposition \ref{p:codimgraph}, passing to a subsequence, $u_i/d_i\to u_0$ smoothly away from the axis with $Lu_0=0$. For any compact subset $U$ of the regular part of $\cC\cap(B_Q\setminus\overline B_1)$, by \eqref{e:highertilt} and the monotonicity formula,
\begin{align*}
    \int_U|u_i-\rho\partial_\rho u_i|^2 \leq C_U(\Theta_{M_i}(Q)-\Theta_{M_i}(1))
    =o(d_i^{\frac83}).
\end{align*}
Thus $u_0$ is homogeneous of degree one by unique continuation. By Lemma \ref{l:codimspectrum}, after a rotation we may assume $u_0=\Phi_P$. Indeed, if $u_0=\la BX,\nu_C\ra+\Phi_P$, we can replace $M_i$ by $\exp(-d_iB)M_i$ without changing $d_i$ and the volume ratio. In particular $P \ne 0$ as otherwise Proposition \ref{p:codimgraph} gives $d_i = d(M_i) = o(d_i)$.

Taking $\chi = \chi_{[1,Q]}$ as in \eqref{e:change to cutoff} and integrating by parts as in \eqref{e:non-cone 3}, we get
\begin{align*}
    &\int_{r=A d_i^{\frac13}} \chi(\rho) (\partial_r u_i \cdot \Phi_P u_i \cdot \partial_r \Phi_P)\\
    =&\int_{r>Ad_i^{\frac13}}\frac{\chi'(\rho)}{\rho} \Phi_P(u_i-\rho\partial_\rho u_i) - \int_{r>Ad_i^{\frac13}}\chi(\rho)\Phi_P Lu_i\\
    =&o(d_i^{\frac43})+O_P(A^{-2}d_i^{\frac43}),
\end{align*}
where for the first term we used \eqref{e:highertilt} and the monotonicity formula, and for the second one we used
\eqref{e:higherforced} and
\begin{align*}
    \int_{A d_i^{\frac13}}^Q  (d_i^2r^{-7}+\sigma_i^2r^{-3})r^{-2}r^6dr  \leq C(A^{-2}d_i^{\frac43}+d_i^2).
\end{align*}
On $r=Ad_i^{\frac13}$, by \eqref{e:leafblowup} and Allard regularity, for fixed $A$ sufficiently large,
\begin{align*}
    d_i^{-\frac13}u_i\to h_{P(y)}(A), \quad \partial_r u_i\to h'_{P(y)}(A)
\end{align*}
uniformly on the support of $\chi$. Thus as in Section \ref{s:unique},
\begin{align*}
    &d_i^{-\frac43}r^6 (\partial_r u_i\cdot\Phi_P-u_i\cdot\partial_r\Phi_P)\\
    \to &P(y)(A^4h'_{P(y)}(A)+2A^3h_{P(y)}(A))\\
    =&-b_{\text{sgn}(P(y))}|P(y)|^{\frac73}+O_P(A^{-2}).
\end{align*}
Combining the above estimates, dividing by $d_i^{\frac43}$ and letting $i\to\infty$, since $\sigma_i\leq Kd_i$ and
$P(-y)=-P(y)$, we get
\begin{align*}
    |\Gamma| \Big|\frac{b_++b_-}{2} \Big| \int_{\RR^k}\chi(|y|)|P(y)|^{\frac73}dy\leq C_PA^{-2}.
\end{align*}
Letting $A\to\infty$ gives a contradiction since $b_++b_-<0$.

Let us now prove \eqref{e:higherupper}. As in \eqref{e:change to cutoff}, we have
\begin{align*}
    c(\Theta_N(1)-\Theta_\cC) \leq \int\chi(|Y|)d\mu_N-\int\chi(\rho)d\mu_\cC.
\end{align*}
As in \eqref{e:inside}, the contribution from $|x|\leq 2A_0d^{\frac13}$ is bounded by $Cd^{\frac73}$. For $r>A_0d^{\frac13}$, by \eqref{e:codimC2},
\begin{align*}
    |Y|^2=|S|^2+|v|^2,\quad d\mu_Y=(1+O(\sigma^2r^{-2}))d\mu_S.
\end{align*}
Thus replacing $Y$ by $S$ gives an error bounded by $C\sigma^2\int_0^Q(1+r^{-2})r^6dr\leq C\sigma^2$. By \eqref{e:volume-expand} and integrating by parts as in Section 4, we get
\begin{align*}
    &\int\chi(|Y|)d\mu_N-\int\chi(\rho)d\mu_\cC\\
    =&\frac12 int_{r>A_0d^{\frac13}}   \Big(\frac{\chi'(\rho)}{\rho}u (u-\rho \partial_\rho u) -\chi(\rho) u Lu \Big) d\mu_\cC +O(d^{\frac73}+\sigma^2).
\end{align*}
By \eqref{e:higherforced},
\begin{align*}
    \int_{r>A_0 d^{\frac13}}\chi(\rho)|uLu|d\mu_\cC \leq C d \int_{A_0d^{\frac13}}^Q  r^{-2}(d^2r^{-7}+\sigma^2r^{-3}) r^6dr \leq C(d^{\frac73}+d\sigma^2).
\end{align*}
Thus by \eqref{e:highertilt} and the Cauchy-Schwarz inequality,
\begin{align*}
    \Theta_N(1)- \Theta_\cC  \leq C \Big(d(\Theta_N(Q)-\Theta_N(1))^{\frac12} +d^{\frac73}+\sigma^2 \Big),
\end{align*}
proving \eqref{e:higherupper}.
\end{proof}

\begin{proof}[Proof of Theorem \ref{t:codim}]
We begin with the proof for the rigidity. Let $M$ be a stationary integral cone as in Theorem \ref{t:codim}. Following a similar idea as in the proof of rigidity of round shrinking cylinders by Colding-Minicozzi \cite{CM20}*{Section 6.4}, we first show that $M$ lies in an $(n+1)$-plane.

By compactness and the constancy theorem, $M$ is sufficiently close
to $\cC$ as a varifold in $B_{2Q}$. Since $M$ is a cone, by
Lemma \ref{l:codimheight},
\begin{align*}
    h_M(1)=h_M(1/2)\leq 2^{-\alpha}h_M(1).
\end{align*}
Thus $h_M(1)=0$ and after a rotation we may assume $M\subset V$. Rotate this plane to $V$ and then take the minimizing rotation in the definition of $d(M)$. The rotated cone is still close to $\cC$, since any limit of the minimizing rotations preserves $\cC$. By homogeneity, we have 
\begin{align*}
    \sup_{M\cap\cA}|a(x)|=Q^3d(M), \quad \sigma=0,\quad \Theta_M(Q)-\Theta_M(1)=0.
\end{align*}
Thus \eqref{e:higherdrop} gives $d(M)=0$, proving the rigidity by constancy.

Now suppose $\cC$ is a multiplicity-one tangent cone of $M$. By Theorem \ref{t:rigidity} and the connectedness argument in the proof of Claim \ref{claim:rig}, every tangent cone is a rotation of $\cC$. Thus we can apply Lemma \ref{l:codimheight} after rotation at every sufficiently small scale. Let $s_j=2^{-j}s_0$, $h_j=h_M(s_j)$ and denote by $\Pi_j=q_j+V_j$, $q_j\perp V_j$, a minimizing plane in \eqref{e:heightdef} at scale $s_j$. We claim that
\begin{align}\label{e:planechange}
    h_{j+1}\leq 2^{-\alpha}h_j, \quad  |\pi_{V_{j+1}}-\pi_{V_j}|+s_j^{-1}|q_{j+1}-q_j|\leq C h_j,
\end{align}
where $\pi_W$ denotes the orthogonal projection onto $W$. The first inequality follows from Lemma \ref{l:codimheight}. For the second one, since $\cC\cap B_{1/2}$ spans $V$, by compactness,
\begin{align*}
    &|\pi_{V_{j+1}}-\pi_{V_j}|^2+s_j^{-2}|q_{j+1}-q_j|^2\\ 
    \leq &Cs_j^{-n-2}\int_{B_{s_j/2}} \left(\dist^2(Y,\Pi_j)+\dist^2(Y,\Pi_{j+1})\right)d\mu_M\\
    \leq &C(h_j^2+h_{j+1}^2)\leq Ch_j^2.
\end{align*} As $|q_j|\leq s_j$ by minimizing over translations, summing \eqref{e:planechange} gives a limiting plane, necessarily $V$ by the given tangent cone. Thus \eqref{e:higherfixed} follows from
\begin{align*}
 |\pi_{V_j}-\pi_V|+s_j^{-1}|q_j|&\leq C\sum_{l\geq j}h_l\leq C h_j,\\
 \sup_{M\cap B_{s_j/2}}|w|^2&\leq C s_j^{-n}\int_{B_{s_j}}|w|^2 d\mu_M \leq C s_j^2 h_j^2\leq C_M s_j^{2+2\alpha}.
\end{align*}

It remains to prove the  uniqueness and \eqref{e:higherexcess}. Since all tangent cones now span $V$, take the rotations in \eqref{d:di-1} and \eqref{d:di-2} in $V$ and write
\begin{align*}
    M_i = Q^i R_iM,\quad d_i =d(Q^iM),\quad E_i= \Theta_M(Q^{-i})-\Theta_\cC,\quad \cE_i = E_{i-1}-E_i.
\end{align*}
Hence we have $d_i \to 0$ and $M_i \to \cC$. As in Lemma \ref{l:Rot-con-d}, choosing the rotations modulo those preserving $\cC$, we have
\begin{align}
    |R_i-R_{i+1}|&\leq C(d_i+d_{i+1}), \notag\\
    \sup_{M_i\cap\cA}|a(x)|&\leq C(d_{i-1}+d_i+d_{i+1}),\quad \sigma_i=\sup_{M_i\cap\cA}|w|\leq C_M Q^{-\alpha i}.\label{e:codimcontrols}
\end{align}
Indeed, if the first estimate fails, dividing the change of $a$ on the common sphere by $|R_i-R_{i+1}|$ and passing to a subsequence gives $r^2\la AX,\nu_C\ra=0$ on the regular part of $\cC\cap\partial B_{1/Q}$, where $A$ is unit skew-symmetric matrix orthogonal to the infinitesimal rotations preserving $\cC$. This is a contradiction since $AX$ is tangent to $\cC$. The second estimate follows from $|Da(x)|\leq C|x|^2$ and \eqref{e:higherfixed}.

Let us finish the proof as in Section 4. Set
\begin{align*}
    \tilde d_i=d_i+Q^{-\alpha i/2},\quad \tilde E_i=E_i+Q^{-4\alpha i/3}.
\end{align*}
Note that $\sigma_i\leq C_M\tilde d_i^2$ and
\begin{align*}
    \tilde E_{i-1}-\tilde E_i =\cE_i+(Q^{4\alpha/3}-1)Q^{-4\alpha i/3}.
\end{align*}
Suppose $4\tilde d_i\geq\tilde d_{i-1}+\tilde d_{i+1}$. If $d_i\geq Q^{-\alpha i/2}$, by \eqref{e:codimcontrols} and \eqref{e:higherdrop},
\begin{align*}
    \tilde d_i^{\frac83} \leq Cd_i^{\frac83} \leq C_M\cE_i \leq C_M(\tilde E_{i-1}-\tilde E_i).
\end{align*}
Otherwise the same estimate follows from $\tilde d_i^{\frac83}\leq CQ^{-4\alpha i/3}$.

On the other hand, for all sufficiently large $i$, taking $d=\tilde d_{i-1}+\tilde d_i+\tilde d_{i+1}$ in \eqref{e:higherupper}, we have
\begin{align*}
    \tilde E_i &\leq C_M \Big(d\cE_i^{\frac12}+d^{\frac73} +\sigma_i^2+Q^{-4\alpha i/3} \Big) \\
    &\leq C_M d  \Big((\tilde E_{i-1}-\tilde E_i)^{\frac12}
     +d^{\frac43} \Big).
\end{align*}
In particular, if $4\tilde d_i\geq\tilde d_{i-1}+\tilde d_{i+1}$,
\begin{align*}
    \tilde E_i\leq C_M(\tilde E_{i-1}-\tilde E_i)^{\frac78}.
\end{align*}

Thus \eqref{e:linear-1}, \eqref{e:linear-2} and \eqref{e:ei-est} hold with $d_i,E_i$ replaced by $\tilde d_i,\tilde E_i$ respectively. Arguing as in Section 4 gives
\begin{align*}
    \sum_i\tilde d_i<\infty,\quad \tilde E_i\leq C_Mi^{-7}.
\end{align*}
By \eqref{e:codimcontrols}, $R_i$ converges, proving uniqueness. The second estimate and monotonicity give \eqref{e:higherexcess}.
\end{proof}

\begin{Rem}\label{r:largercones}
    For $m=p+q>6$, let $C=C_{p,q}$ with $k\ge 1, l\ge 0, n=m+1+k$ and $\cC = C \times \RR^k\subset V = \RR^{n+1} \subset \RR^{n+1+l}$. We note that Theorem \ref{t:main} and \ref{t:rigidity} still hold with the improved estimate
    \begin{equation*}
        0\le \Theta_M(s) - \Theta_\cC \le C_M s^{2\eta}
    \end{equation*}
    for some $\eta>0$ and all sufficiently small $s$. For the hypersurface case see \cites{S94,Sz26}.

    Let $1<\mu <2 $ satisfy $\mu(m-1-\mu) = m$. In Lemma \ref{l:codimspectrum} the first three roots for $\kappa = m$ are $\gamma=-\mu,0,1$. Since $1+\mu$ is not an integer, every degree-one Jacobi field $u$ with $r^{\mu}u$ bounded on the link comes from a rotation. Lemma \ref{l:codimheight} holds as before for some $\alpha>0$. 

    Normalizing the Hardt-Simon leaves so that $h_{\pm1}(r) \sim \pm r^{-\mu}$, we have $a(tx)= t^{1+\mu}a(x)$ for $t>0$, see \cites{HS85,ES23}. In the proof of Proposition \ref{p:codimgraph}, we only need to show that $u_i/d_i \to 0$ away from the axis implies $\sup|a| = o(d_i)$ on smaller annuli. Indeed, working with $r^\mu u_i/d_i$ instead of $r^2u_i/d_i$, since $m-2\mu>2$ and
    \begin{align*}
    r^\mu L(r^{-\mu-1})=-(m-2\mu-2)r^{-3},
    \end{align*}
    we can simply use $d_i^{1/(1+\mu)}/r$ in the barrier argument for \eqref{e:codimphase} and conclude as in \eqref{e:codimmax}.

    For cones, $u_i/d_i$ converges up to a subsequence to a homogeneous Jacobi field of degree one and hence a rotation. Rotating as before gives $d_i=d(M_i)=o(d_i)$, proving rigidity.

    To see the power rate, take $0<\eta<\alpha$ sufficiently small so that one is the only Jacobi degree in $[1-\eta,1+\eta]$. Suppose by contradiction that $Q^{\eta i}d_i$ is unbounded. Arguing as before \eqref{e:samemax}, we again get a homogeneous Jacobi field of degree one, a contradiction by the same argument. Thus $d_i\leq C_M Q^{-\eta i}$ and by \eqref{e:codimcontrols} the rotations converge. The volume ratio estimate follows from the monotonicity formula, using \eqref{e:codimC2} with $r^{-\mu}$ in place of $r^{-2}$ and estimating the part near the axis as in \eqref{e:inside}.
\end{Rem}

\section{Refined rectifiability for the singular set}\label{s:singular}

Let $M$ be a stationary integral $(7+k)$-varifold in an open subset of $\RR^{8+k+\ell}$, $k\geq 1$. Let $\cS$ be the set of interior points $p$ where $C_{3,3}\times\RR^k$ or $C_{2,4}\times\RR^k$ occurs up to rotation as a multiplicity-one tangent cone. Denote the unique tangent cone at $p$ by $\cC_p$ and its axis by $L_p$. We denote by $\pi_L$ the orthogonal projection onto a subspace $L$ and by $\dim_{\cH}$ the Hausdorff dimension.

\begin{Thm}\label{t:singular}
$\cS$ is contained in countably many $k$-dimensional $C^1$ graphs. Moreover, for some $\beta>0$ and $k$-dimensional $C^{1,\beta}$ graphs $G_j$, we have
\begin{equation*}
     \cS \subset  E \cup \bigcup_{j=1}^\infty G_j, \quad E\subset\cS, \quad \dim_{\cH}E\leq k-1.
\end{equation*}
In each covering the graph $G$ through $p$ may be chosen so that $T_pG=L_p$.
\end{Thm}

As a direct consequence, we have the following refined rectifiability result if these two models exhaust the top stratum. We note that it is an open problem whether $C_{3,3}$ and $C_{2,4}$ are the only minimizing hypercones in $R^8$ and thus their cylindrical product arise as the singularity model at the entire top stratum.

\begin{Cor}\label{c:topstratum}
Let $M^{7+k} \subset \RR^{8+k}$ be an $n$-dimensional area-minimizing hypersurface of multiplicity one. Assume that at each interior singular point where some tangent cone splits off $\RR^{k}$, one of the above two cones occurs. Then the singular set satisfies
\begin{equation}
 \Sing (M) \subset E' \cup \bigcup_{j=1}^\infty G_j,\quad
 \dim_{\cH} E'\leq k-1,
\end{equation}
where $G_j$ are as in Theorem \ref{t:singular}.
\end{Cor}

For comparison, countable $k$-rectifiability allows the exceptional set $E'$ of $\cH^k$-measure zero \cites{S93, NV20}. Here we improve the estimate that the exceptional set $E'$ for the $C^{1,\beta}$ covering has Hausdorff dimension at most $k-1$. Similar improvements are obtained in some other geometric equations such as \cites{CM15b,HO25}. 

\begin{proof}[Proof of Corollary \ref{c:topstratum}]
    By assumption, no tangent cone at a point of $\Sing(M)\setminus \cS$ splits off $\RR^k$. Thus $\dim_{\cH}(\Sing(M) \setminus\cS)\leq k-1$ by dimension reduction \cite{F70}. Take $E'=E\cup(\Sing(M)\setminus\cS)$.
\end{proof}

\begin{proof}[Proof of Theorem \ref{t:singular}]

Write $n=7+k$, $M_{p,s}=s^{-1}(M-p)$ and $E_p(s)= \Theta_{M-p}(s)-\Theta_{\cC_p}$. We first show that the estimate
\begin{align}\label{e:axisexcess}
    E_p(s)\leq C_p(-\log s)^{-7} \quad \text{or} \quad E_p(s)\leq C_p s^{2\beta}
\end{align}
gives the $C^1$ or $C^{1,\beta}$ covering, respectively. Here $0<\beta < 1$. The first estimate holds on all of $\cS$ by Theorem \ref{t:codim}. Dividing into countably many subsets we may assume the constant and the radius up to which the estimate holds are uniform.

For $\phi\in C_c^1(B_3)$, by stationarity and monotonicity,
\begin{align*}
    s\frac{d}{ds} \int \phi d\mu_{M_{p,s}}
    &=- \int (n\phi+X\cdot\na\phi) d\mu_{M_{p,s}}
    =- \int X^\perp\cdot\na\phi d\mu_{M_{p,s}}, \\
    \int_{B_3} |X^\perp|^2 d\mu_{M_{p,s}} &\leq C E_p(3s),
\end{align*}
where $X^\perp$ denotes the projection of $X$ onto $(T_X M_{p,s})^\perp$. By the Cauchy-Schwarz inequality and the uniqueness of the tangent cone,
\begin{align}\label{e:testcone}
    \Big| \int \phi d\mu_{M_{p,s}} - \int \phi d\mu_{\cC_p} \Big| \leq C \| \phi \|_{C^1} \int_0^s E_p(3t)^{1/2} \frac{dt}{t} \leq C\|\phi\|_{C^1} \omega(s),
\end{align}
where $\omega(s)= (-\log s)^{-5/2}$ or $s^\beta$, respectively.

Take $p,q$ in the same subset, $s = | q -p |$ small and $e= (q -p)/s$. Since $M_{p,s} = e + M_{q,s}$, \eqref{e:testcone} compares $\cC_p$ and $e+\cC_q$ in $B_1$. For $\phi \in C_c^2(B_1)$ with $\|\phi\|_{C^2} \leq 1$, we have
\begin{align*}
    \int (n\phi + X \cdot \na \phi) d\mu_{\cC_p} =\int (n\phi+(X-e) \cdot \na \phi) d\mu_{e+\cC_q} = 0.
\end{align*}

Subtracting and using \eqref{e:testcone} and similarly using translation invariance along $L_q$, we get
\begin{align*}
    \Big| \int \partial_e \phi d\mu_{\cC_p} \Big| + \sup_{v\in L_q, |v|\le 1} \Big| \int \partial_v \phi d\mu_{\cC_p} \Big| \le C \omega(s).
\end{align*}

Fix a nonnegative radial function $\eta \in C_c^\infty(B_1)$ with $\eta = 1$ on $B_{1/2}$. For $v = e$ or $v \in L_q$ with $|v| \leq 1$, let $w= \pi_{L_p^\perp} v$. Taking $\phi(X) = \eta(X) X \cdot w$ and using stationarity of $\cC_p$, we get
\begin{align*}
    \int \eta |w^\perp|^2 d\mu_{\cC_p} =\int v^\perp\cdot\na\phi d\mu_{\cC_p} =\int\partial_v\phi d\mu_{\cC_p} \leq C|w|\omega(s),
\end{align*}
where we used $X^\perp = 0$ and $v^\perp = w^\perp$ on $\cC_p$. Since
\begin{align*}
    \bigcap_{X \in \cC_p \setminus L_p}T_X \cC_p = L_p,
\end{align*}
by compactness on the unit sphere of $L_p^\perp$, for either cone we have
\begin{align*}
    c|w|^2 \leq \int \eta |w^\perp|^2d\mu_{\cC_p}.
\end{align*}
Thus $\dist(v,L_p) =|w|\leq C\omega(s)$ and hence
\begin{align}\label{e:graphaxes}
    \frac{\dist(q-p, L_p)}{|q-p|} + \|\pi_{L_p} - \pi_{L_q}\| \leq C\omega(|q-p|).
\end{align}

On each sufficiently small piece $K$ fix $p_0\in K$ and let $L = L_{p_0}$. By \eqref{e:graphaxes}, $\pi_L$ is bi-Lipschitz on $K$. Write $p= a + f(a)$ for $a = \pi_Lp$ and $L_p = \{h + D_a h: h \in L\}$, where $f(a) \in L^\perp$ and $D_a: L\to L^\perp$ is linear. Then for $a,b \in \pi_L(K)$, $a \ne b$,
\begin{align*}
    \|D_a - D_b\| + \frac{|f(b) -f(a) -D_a(b-a)|}{|b-a|}\leq C\omega(|a-b|).
\end{align*}
The estimates extend to the closure. The Whitney extension theorem \cites{W34,St70} gives the desired graphs with tangent planes $L_p$.

Next we estimate the expectional susbet.

Fix $0 < 2\beta < \alpha < \alpha_*$ so that $1$ is the only degree in $[1- 2\beta,1+ 2\beta]$ for the Jacobi fields in Lemma \ref{l:codimspectrum}. At $p\in \cS$ translate $p$ to $0$ and rotate $\cC_p$ to $\cC$. Denote by $d_i= d_i(p)$, $R_i$ and $M_i$ the quantities in the proof of Theorem \ref{t:codim} in these coordinates. Let
\begin{align*}
    E= \{p\in\cS: \limsup_{i\to\infty}Q^{2\beta i}d_i(p) = \infty\}.
\end{align*}
Outside $E$, by \eqref{e:codimcontrols} we can take $d = C_p Q^{-2\beta i}$ in \eqref{e:higherupper}, giving the second estimate in \eqref{e:axisexcess} by monotonicity. It remains to prove $\dim_{\cH} E \leq k-1$.

Fix $p\in E$ and $i_0$ sufficiently large. For $j\geq i_0$ let
\begin{align*}
    b_j= \max_{i\geq i_0} Q^{-2\beta|i-j|}d_i,\quad Q^{2\beta j}b_j \geq \max_{i_0 \leq i \leq j}Q^{2 \beta i}d_i \to \infty.
\end{align*}
Any maximizing index $i$ tends to infinity with $j$ and satisfies $b_i=d_i$ by the triangle inequality. We claim that $i=j$ for all large $j$.

Take a sequence $i\to\infty$ with $b_i=d_i$. By the definition of $b_i$ and summing \eqref{e:codimcontrols}, for $i+m\geq i_0$,
\begin{align*}
    d_{i+m}+|R_{i+m}-R_i|&\leq C_\beta Q^{2\beta|m|}d_i,\\
    \sup_{Q^m M_i\cap(\overline B_1 \setminus B_{1/Q})}|a(x)| &\leq C_\beta Q^{2\beta|m|}d_i.
\end{align*}
Moreover, on any fixed annulus $|w|=O(Q^{-\alpha i})=o(d_i)$ by \eqref{e:higherfixed}. Since $a(tx)=t^3a(x)$, by Proposition \ref{p:codimgraph}, passing to a subsequence we get $u_i/d_i\to u_0$ away from the axis with
\begin{align*}
    Lu_0=0,\quad |r^2u_0|\leq C_\beta\rho^3 \max\{\rho^{2\beta},\rho^{-2\beta}\}.
\end{align*}
As in Lemma \ref{l:codimspectrum}, comparing the growth at $0$ and infinity, only the terms of degree in $[1-2\beta,1+2\beta]$ can occur in the expansion of $u_0$. Thus by the choice of $\beta$,
\begin{align*}
    u_0=\la AX,\nu_C\ra+\Phi_P.
\end{align*}

If we replace $R_i$ by $S_i$ with $(S_iR_i^{-1}-\mathrm{Id})/d_i \to B$, the limit becomes $v = u_0 + \la BX, \nu_C \ra$. Recall the definition of $d_j(R)$ in \eqref{d:di-1}. Since $r^2v$ is homogeneous of degree three, for $m=0,\pm1$,
\begin{align}\label{e:samemax}
    \lim_{i\to\infty} \frac{d_{i+m}(S_i)}{d_i} =Q^{3m} \max_{Q^{-m-1} \leq \rho \leq Q^{-m}}|r^2v| = \max_{\rho=1}|r^2v|.
\end{align}
Indeed $a(x)/d_i\to r^2v$ off the axis by \eqref{e:leaferror} and at the axis by \eqref{e:axisphase}, where $r^2v$ extends to $P(y)$. Thus the upper bound follows by taking maximizing points and the lower bound by approximation from the regular part of the open annulus. The last equality follows from homogeneity.

Since $d_i(S_i) \geq d_i$, taking $S_i = \exp(-d_i A) R_i$ gives $P\neq 0$. Taking $S_i=R_{i \pm 1}$ and passing to subsequences gives $\liminf d_{i\pm 1}/d_i\geq1$ by \eqref{e:samemax}. Thus if $i\neq j$ maximizes the expression defining $b_j$ for $j$ large, moving one step towards $j$ strictly increases it, since $d_{i\pm1} > Q^{-2 \beta}d_i$. This proves the claim.

Thus for any sequence of scales $Q^{-i} \to 0$ we can pass to a subsequence as above. If $(x_i, y_i, w_i)\in \Sing M_i$ converges to a nonzero point, then $|x_i| \leq C d_i^{1/3}$ by Proposition \ref{p:codimgraph}. Writing $y_i\to y$, we get by \eqref{e:leafblowup}
\begin{align*}
    d_i^{-1/3} (M_i-(0,y_i,0)) \to H_{P(y)} \times\RR^k .
\end{align*}
If $P(y)\ne 0$, $H_{P(y)}$ is smooth and the convergence is smooth by Allard regularity, a contradiction. Thus $P(y)=0$.

Given any sequence $s\to 0$, take $i$ such that $1/Q < Q^i s\leq 1$. Since $R_i$ converges and $P$ is homogeneous, passing to a subsequence we have for some nonzero homogeneous cubic $P$ on $L_p$,
\begin{align*}
    \sup_{X\in s^{-1}(\Sing M-p) \cap \overline B_1} \dist(X, \{y\in L_p:P(y)=0 \}) \to 0.
\end{align*}
Note that $\dim_{\cH} \{ P = 0 \} \leq k-1$, as each zero of $P$ is a regular zero of $P$ or one of its first or second derivatives. Thus for any $t > k-1$ and all sufficiently small $s$, we can find a finite covering
\begin{align*}
    s^{-1} (\Sing M-p) \cap \overline B_1 \subset \bigcup_{j=1}^N B_{r_j}(Z_j),\quad r_j<1/8, \quad \sum_{j=1}^N(2r_j)^t < 1/2.
\end{align*}
Otherwise a finite open cover of the limiting zero set in $\overline B_1$ contradicts the failure along a sequence. Let $E_l$ be the set of $p \in E$ where this holds for all $s< 1/l$. In each $B_s(p)$ recenter the covering balls meeting $E_l$ at points of $E_l$ and double their radii. Each iteration reduces the sum of the $t$-th powers of the radii by at least half. Thus $\cH^t(E_l\cap B_s(p))=0$. Taking a countable cover and then the union over $l$ gives $\cH^t(E)=0$, finishing the proof.

\end{proof}

\section{Tangent cone at infinity}\label{s:infty}

In this section we prove Theorem \ref{t:infty}. Let $M$ be a stationary integral $n$-varifold in $\RR^{n+1+l}$ with one tangent cone at infinity $C\times \RR^k$. First we note that $M$ lies in some $(n+1)$-plane. The smooth embedded minimal submanifolds, the reduction follows from \cites{W25}. In general, by Theorem \ref{t:rigidity} and Claim \ref{claim:rig}, every tangent cone at infinity is a rotation of $\cC$. Then for $R$ sufficiently large, iterating Lemma \ref{l:codimheight} gives 
\begin{equation*}
    h_M(R)\le 2^{-j\alpha}h_M(2^j R) \le C2^{-j\alpha} \to 0 \text{ as } j \to \infty.
\end{equation*}
Hence $M$ lies in some $(n+1)$ affine space where $\cC$ spans. Therefore, in the following, we assume $M \subset \RR^{n+1}$ and $\cC = C\times \RR^k$. Write $\Gamma = C\cap \mathbb{S}^7$, $\Sigma=\cC \cap \mathbb{S}^n$, $r=|x|$ and $\rho = |X|$ for $X=(x,y) \in \RR^8 \times \RR^k$.

Let us first rule out the degree one Jacobi fields $\Phi_P$ in \eqref{e:non-int-Jac} as the leading term. Write
\begin{align*}
    M_i= Q^{-i}R_iM, \quad d_i=d(Q^{-i}M),
\end{align*}
where $R_i$ are minimizing rotations in $V$ as in \eqref{d:di-1} and \eqref{d:di-2}. By the above, $d_i\to 0$ and $M_i\to \cC$. As in Section \ref{s:codim}, we choose $R_i$ modulo rotations preserving $\cC$ so that \eqref{e:codimcontrols} holds with $\sigma_i= 0$. Let $u_i$ be the graph function of $M_i$ away from the axis.

\begin{Lem}\label{l:inftypower}
Let $\beta$ be as in Section \ref{s:singular}. Then for some rotation $R_\infty$ preserving $\cC$,
\begin{align*}
    d_i+ |R_i-R_\infty| \leq C_M Q^{-2\beta i}.
\end{align*}
In particular, $\cC$ is the unique tangent cone of $M$ at infinity.
\end{Lem}

\begin{proof}
Suppose $Q^{2\beta i} d_i$ is unbounded. Fix $i_0$ sufficiently large. As in the proof of Theorem \ref{t:singular}, for $j\geq i_0$ let
\begin{align*}
    b_j= \max_{i\geq i_0} Q^{-2\beta|i-j|}d_i, \quad Q^{2\beta j}b_j\geq \max_{i_0\leq i\leq j} Q^{2\beta i}d_i\to\infty.
\end{align*}
For any maximizing index $i$, we have $i\to\infty$ as $j\to\infty$ and $d_{i+m} \leq Q^{2\beta|m|}d_i$ for $i+m \geq i_0$. Thus by \eqref{e:codimcontrols} and Proposition \ref{p:codimgraph}, passing to a subsequence,
\begin{align*}
    u_i/d_i\to u_0,\quad Lu_0=0, \quad |r^2u_0|\leq C\rho^3\max\{\rho^{2\beta},\rho^{-2\beta}\}.
\end{align*}
By the choice of $\beta$, $u_0$ is homogeneous of degree one. Arguing as in \eqref{e:samemax} with $m$ replaced by $-m$, we get
\begin{align}\label{e:inftycubic}
    u_0=\la BX,\nu_C\ra+\Phi_P,\quad P\ne 0,\quad \liminf d_{i\pm1}/d_i\geq 1,
\end{align}
where $B$ is skew-symmetric and $P$ is a homogeneous cubic polynomial. Indeed, taking $S_i = \exp(-d_i B) R_i$ in \eqref{e:samemax} gives $P \ne 0$ by the minimality of $d_i$. Taking $S_i = R_{i\pm 1}$ gives the last inequality. Thus $i=j$ for $j$ sufficiently large, since otherwise $d_{i\pm1} > Q^{-2\beta} d_i$ contradicts the choice of $i$. In particular $d_{i+1}/d_i\to 1$. Given any sequence $i \to \infty$, we can now pass to a subsequence as in \eqref{e:inftycubic}.

Note that for \eqref{e:higherdrop} it suffices that $b_+ + b_- \ne 0$. To rule out \eqref{e:inftycubic} we will use $b_++ b_- <0$.

Let $T$ be a homogeneous cubic polynomial on $\RR^k$. Since $\Phi_T$ is homogeneous of degree one, $L(\rho^{-n} \Phi_T)=0$. Take a smooth nonincreasing function $\eta$ equal to one on $[0,1]$ and zero on $[2,\infty)$. For $u=A(-\log\rho)\Phi_P$ as in Section \ref{s:difficulty}, integrating in $\rho$ gives
\begin{align*}
    &\int_\cC u L(\eta(\rho)\rho^{-n} \Phi_T) d\mu_\cC\\
    =&\int_\Sigma \Phi_P \Phi_T \int_0^\infty A(-\log\rho)(\rho \eta''+(1-n) \eta')d\rho\\
    =&n\int_\Sigma \Phi_P \Phi_T \int_0^\infty(-\eta') \left(A-\frac{A'}n\right) (-\log\rho)d\rho.
\end{align*}
Let $A_0$ be as in Proposition \ref{p:codimgraph}. Denote
\begin{align}\label{e:inftyprojection}
    I_i(\Phi_T)= \int_{r>A_0d_i^{1/3}}u_i L(\eta(\rho) \rho^{-n}\Phi_T)d\mu_\cC.
\end{align}
For each $r,y$ we have $\int_\Gamma\la BX,\nu_C\ra=0$. Thus by \eqref{e:codimC2}, \eqref{e:inftycubic} and the above calculation with $A \equiv 1$,
\begin{align*}
    \lim_{i\to\infty}\frac{I_i(\Phi_T)}{d_i}=n \int_\Sigma\Phi_P\Phi_T.
\end{align*}
Note that $P$ may depend on the subsequence. For each $i$ take $T_i$ such that
\begin{align*}
    \int_\Sigma\Phi_{T_i}^2=1, \quad I_i(\Phi_{T_i}) = \max_{ \int_\Sigma\Phi_T^2 = 1}I_i(\Phi_T).
\end{align*}
The convergence above is uniform for $\int_\Sigma\Phi_T^2 = 1$ by finite dimensionality. Thus along the same subsequence $T_i\to cP$, where $c=(\int_\Sigma\Phi_P^2)^{-1/2}$.

Let us compare $I_i(\Phi_{T_i})$ and $I_{i+1}(\Phi_{T_i})$. Write $\chi(\rho) = \eta(\rho/Q)-\eta(\rho)$, $\psi=\chi(\rho)\rho^{-n} \Phi_{T_i}$ and $s_i=Ad_i^{1/3}$ for $A$ sufficiently large. As in Lemma \ref{l:codimdrop}, integrating by parts gives
\begin{align}\label{e:inftydiff}
    I_{i+1} (\Phi_{T_i}) - I_i(\Phi_{T_i}) &=\int_{r>s_i}u_i L \psi d\mu_\cC + O_A(d_i^2)\notag\\
    &=\int_{r=s_i}(\psi\partial_r u_i-u_i\partial_r\psi) +\int_{r>s_i}\psi Lu_i d\mu_\cC + O_A(d_i^2).
\end{align}
By \eqref{e:codimcontrols} and $d_{i+1}/d_i\to1$, write $R_{i+1}R_i^{-1}=\exp B_i$ with $|B_i|\leq Cd_i$. As $|\na u_i|\leq Cd_ir^{-3}$ by \eqref{e:codimC2} and the Hessian of the signed distance to $\cC$ is bounded by $C/r$, for $r>s_i$ and $1\leq\rho\leq2Q$ we have
\begin{align*}
    Qu_{i+1}(X/Q)=u_i(X)+\la B_iX,\nu_C\ra+O(d_i^2r^{-3}),
\end{align*}
where we used that the rotation moves the projection onto $\cC$ by at most $Cd_i$. Since
\begin{align*}
    \int_\Gamma\la B_iX,\nu_C\ra=0,
\end{align*}
changing variables in \eqref{e:inftyprojection} gives the first equality in \eqref{e:inftydiff} with error bounded by
\begin{align*}
    C\left(d_i^2\int_0^{2Q}rdr+d_i\int_0^{s_i}r^2dr\right) \leq C_Ad_i^2.
\end{align*}
Moreover, by \eqref{e:higherforced}, the interior term in \eqref{e:inftydiff} is bounded by
\begin{align*}
    Cd_i^2\int_{s_i}^{2Q}r^{-3}dr\leq CA^{-2}d_i^{\frac43}.
\end{align*}
For the boundary term on $r=s_i$, the contribution from $\partial_r(\chi\rho^{-n})$ is $O_A(d_i^2)$. By \eqref{e:leafblowup} and Allard regularity, as in the proof of \eqref{e:higherdrop},
\begin{align*}
    d_i^{-\frac43} r^6(\Phi_{T_i}\partial_r u_i-u_i\partial_r\Phi_{T_i}) 
    \longrightarrow cP(y)(A^4 h'_{P(y)}(A) + 2A^3 h_{P(y)}(A)) =-c b_{\text{sgn}(P(y))}|P(y)|^{\frac73}+O(A^{-2})
\end{align*}
uniformly on the support of $\chi$, where the limit is zero if $P(y)=0$. Combining the above estimates and letting $i\to\infty$ and then $A\to\infty$, since $P(-y) =-P(y)$ and $\int_0^\infty \chi(t)dt/t=\log Q$, we get
\begin{align*}
    \lim_{i\to\infty} \frac{I_{i+1}(\Phi_{T_i}) -I_i(\Phi_{T_i})}{d_i^{4/3}} =-c\frac{b_++b_-}{2}|\Gamma|\log Q\int_{S^{k-1}}|P|^{7/3}>0.
\end{align*}
Since we can take such a subsequence from any sequence $i\to\infty$, for all sufficiently large $i$,
\begin{align}\label{e:inftysign}
    I_{i+1} (\Phi_{T_{i+1}})\geq I_{i+1}(\Phi_{T_i}) > I_i(\Phi_{T_i})>0.
\end{align}
This contradicts $ |I_i(\Phi_{T_i})|\leq Cd_i \to 0$ by \eqref{e:codimC2}.

Thus $d_i \leq C_M Q^{-2\beta i}$. Summing \eqref{e:codimcontrols} gives $|R_i-R_\infty|\leq C_M Q^{-2\beta i}$ for some rotation $R_\infty$. Since $M_i\to \cC$, rescaling by factors between $1$ and $Q$ gives $R^{-1} M \to R_\infty^{-1}\cC$. Therefore we have $R_\infty^{-1} \cC= \cC$.
\end{proof}

In the following let $M_i=Q^{-i}M$, $u_i$ be its graph function
over $\cC$ and
\begin{align*}
    D_i=\max_{M_i\cap(\overline B_{Q^2}\setminus B_{1/Q})}|a(x)|.
\end{align*}
Recall that $D_{\nu_C}a=1$ on $\Gamma$, so by homogeneity $|a(x)|\sim |x|^2\dist(x,C)$. Since $R_\infty\cC=\cC$, by Lemma \ref{l:inftypower} and \eqref{e:codimcontrols},
\begin{align*}
    D_i\leq C_MQ^{-2\beta i}, \quad \sum_i D_i^{\frac13}<\infty.
\end{align*}

Recall that in the proof of Lemma \ref{l:codimspectrum} the first three roots for $\kappa=6$ are $\gamma=-2,0,1$. Adding nonnegative integers to $\gamma$, the only degrees in $[-2,1)$ are $0,-1,-2$. The corresponding Jacobi fields $\Phi$ with $r^2\Phi$ bounded on $\Sigma$ are respectively
\begin{align}\label{e:inftymodes}
    \la z,\nu_C\ra + \frac{P_2(y)}{r^2}-\frac16\Delta_y P_2, \quad
    \frac{P_1(y)}{r^2}, \quad \frac{P_0}{r^2},
\end{align}
where $z\in\RR^8$ and $P_m$ is a homogeneous polynomial of degree $m$ on $\RR^k$.

\begin{Lem}\label{l:inftyimprove}
Let $\lambda\in\{1,2,3\}$. If $Q^{(\lambda-1)i}D_i\to0$, then
\begin{align*}
    D_i\leq C_M Q^{-\lambda i},\qquad R^\lambda u_R\to u_0,
\end{align*}\nopagebreak
where $u_0$ is a homogeneous Jacobi field of degree $1-\lambda$ and the convergence is smooth on compact subsets of $\cC\cap\{r>0\}$. Moreover, if $u_0=0$, then $Q^{\lambda i}D_i\to 0$.
\end{Lem}

\begin{proof}
Let $\Phi$ be a homogeneous Jacobi field of degree $1-j$, $j=0,1,2,3$, with $r^2\Phi$ bounded on $\Sigma$. Since $L(\rho^{2j-n}\Phi)= 0$, as in \eqref{e:inftyprojection} we let
\begin{align*}
    I_i(\Phi)=\int_{r>A_0 D_i^{1/3}}u_i L(\eta(\rho)\rho^{2j-n}\Phi)d\mu_\cC.
\end{align*}
Here $I_i(\Phi)=0$ if $D_i=0$, and $|I_i(\Phi)|\leq C_\Phi D_i$ by \eqref{e:codimC2}. Let $d=D_i+D_{i+1}>0$ and $s=Ad^{1/3}$ for $A$ sufficiently large. Arguing as in \eqref{e:inftydiff}, we get
\begin{align}\label{e:inftymoment}
    |Q^j I_{i+1}(\Phi)-I_i(\Phi)|\leq C(ds+d^2s^{-2}+d^2)\leq Cd^{4/3}.
\end{align}
Indeed $Qu_{i+1}(X/Q)=u_i(X)$ and $\rho^{2j-n}\Phi$ is homogeneous of degree $1+j-n$. By \eqref{e:codimC2} the boundary term on $r=s$ is bounded by $Cs^6ds^{-5}=Cds$. The estimate of the remaining terms is the same as in \eqref{e:inftydiff}.

Let us first prove $D_i\leq C_M Q^{-\lambda i}$ by contradiction. Take a sequence $s\to\infty$ with $Q^{\lambda s}D_s\to\infty$. Fix $i_0$ sufficiently large and take $i\geq i_0$ maximizing
\begin{align*}
    \min\{Q^{\lambda(i-s)},Q^{(\lambda-1)(i-s)}\}D_i.
\end{align*}
Such $i$ exists since $Q^{(\lambda-1)i}D_i\to0$. By the choice of $i$, $Q^{\lambda i}D_i\geq Q^{\lambda s}D_s\to\infty$ and
\begin{align}\label{e:inftymax}
    Q^{\lambda h}D_h&\leq Q^{\lambda i}D_i\quad\text{for }i_0\leq h\leq i,\notag\\
    Q^{(\lambda-1)h}D_h&\leq Q^{(\lambda-1)i}D_i\quad\text{for }h\geq i.
\end{align}

Since $a(tx)=t^3a(x)$, by \eqref{e:inftymax},
\begin{align*}
    \max_{M_i\cap(\overline B_{Q^{h-i+2}}\setminus B_{Q^{h-i-1}})} |a(x)|
    =Q^{3(h-i)}D_h
    \leq D_i\max\{Q^{(3-\lambda)(h-i)},Q^{(4-\lambda)(h-i)}\}.
\end{align*}
Thus by Proposition \ref{p:codimgraph}, up to a subsequence,
\begin{align*}
    u_i/D_i\to v,\quad Lv=0,\quad |r^2v|\leq C\max\{\rho^{3-\lambda},\rho^{4-\lambda}\}.
\end{align*}
Note that $v\ne0$ as otherwise applying the last part of Proposition \ref{p:codimgraph} on a slightly larger annulus gives $D_i=o(D_i)$.

Expanding $v$ as in Lemma \ref{l:codimspectrum}, the radial part is of the form
\begin{align*}
    b_1\rho^d+b_2\rho^{2-n-d},\quad d\geq-2.
\end{align*}
Since $2-n-d\leq-4$, comparing the growth at $0$ and infinity we get $b_2=0$ and $1-\lambda\leq d\leq2-\lambda$ if $b_1 \ne 0$. Recall that the only possible degrees in this interval are $1-\lambda$ and $2-\lambda$.

For $j=\lambda-1,\lambda$ and $\Phi$ as above, by \eqref{e:codimC2} the integrand in $I_i(\Phi)/D_i$ is bounded by $Cr^{-4}$ on $1\leq\rho\leq2$. Thus letting $i\to\infty$ and using orthogonality on $\Sigma$, we have
\begin{align}\label{e:inftyread}
    \lim_{i\to\infty}\frac{I_i(\Phi)}{D_i} &= \int_\Sigma v\Phi\int_0^\infty (\rho\eta''+(1+2j-n)\eta')d\rho \notag\\
    &=(n-2j)\int_\Sigma v\Phi.
\end{align}
For $j=\lambda-1$, by assumption $Q^{jh}|I_h(\Phi)|\leq C_\Phi Q^{jh}D_h\to0$.Thus summing \eqref{e:inftymoment} from $i$ to infinity, by \eqref{e:inftymax} we get
\begin{align*}
    \frac{|I_i(\Phi)|}{D_i}
    &\leq C\sum_{h=i}^\infty\frac{Q^{j(h-i)}(D_h+D_{h+1})^{4/3}}{D_i} \leq C\sum_{h=i}^\infty D_h^{1/3}\to0.
\end{align*}
For $j=\lambda$, fixing $l\geq i_0$ and summing \eqref{e:inftymoment} from $l$ to $i-1$, we have
\begin{align*}
    \frac{|I_i(\Phi)|}{D_i} &\leq\frac{Q^{\lambda l}|I_l(\Phi)|}{Q^{\lambda i}D_i} +C\sum_{h=l}^{i-1}\frac{Q^{\lambda(h-i)}(D_h+D_{h+1})^{4/3}}{D_i}\\
    &\leq\frac{Q^{\lambda l}|I_l(\Phi)|}{Q^{\lambda i}D_i} +C\sum_{h=l}^\infty D_h^{1/3}.
\end{align*}
Since $Q^{\lambda i}D_i\to\infty$, letting $i\to\infty$ and then $l\to\infty$ gives $I_i(\Phi)/D_i\to0$ as well. Thus by \eqref{e:inftyread}, $v$ is orthogonal to both of its homogeneous terms, a contradiction.

We have proved $D_i\leq C_MQ^{-\lambda i}$. By Proposition \ref{p:codimgraph}, up to a subsequence $Q^{\lambda i}u_i\to u_0$ smoothly away from the axis. Since $|r^2u_0|\leq C\rho^{3-\lambda}$ for all $\rho>0$, $u_0$ is homogeneous of degree $1-\lambda$. Taking $j=\lambda$ in \eqref{e:inftymoment} gives
\begin{align*}
    |Q^{\lambda(i+1)}I_{i+1}(\Phi)-Q^{\lambda i}I_i(\Phi)|\leq CQ^{-\lambda i/3}.
\end{align*}
Hence $Q^{\lambda i}I_i(\Phi)$ converges. As in \eqref{e:inftyread},
\begin{align*}
    (n-2\lambda)\int_\Sigma u_0\Phi=\lim_{i\to\infty}Q^{\lambda i}I_i(\Phi).
\end{align*}
Since $n-2\lambda>0$, this determines $u_0$ uniquely. For $R=Q^it$ with $1\leq t<Q$, by homogeneity,
\begin{align*}
    R^\lambda u_R(X)=t^{\lambda-1}Q^{\lambda i}u_i(tX)\to u_0(X).
\end{align*}
If $u_0=0$, as in the last part of the proof of Proposition \ref{p:codimgraph}, $D_i=o(Q^{-\lambda i})$.
\end{proof}

\begin{proof}[Proof of Theorem \ref{t:infty}]
Uniqueness follows from Lemma \ref{l:inftypower}. Since $D_i\to0$, Lemma \ref{l:inftyimprove} with $\lambda=1$ and \eqref{e:inftymodes} give
\begin{align*}
    Ru_R\to\la z,\nu_C\ra+\frac{P_2(y)}{r^2}-\frac16\Delta_y P_2.
\end{align*}
Translating $M$ by $-z$ in $\RR^8$ changes $u_R$ by
\begin{align*}
    -\frac1R\la z,\nu_C\ra+ o(R^{-1})
\end{align*}
on compact subsets away from the axis. Since $|Da(x)|\leq C|x|^2$, we still have $D_i\leq C_MQ^{-i}$. Thus we may assume $z=0$.

If $P_2=0$, then $R u_R \to 0$ and hence $Q^iD_i \to 0$ by Lemma \ref{l:inftyimprove} with $\lambda=1$. Taking $\lambda=2$ in the same lemma gives
\begin{align*}
    D_i\leq C_MQ^{-2i},\quad R^2u_R\to\frac{P_1(y)}{r^2}.
\end{align*}
Similarly if $P_1=0$, we get $Q^{2i}D_i\to0$ and taking $\lambda=3$,
\begin{align*}
    D_i\leq C_MQ^{-3i},\quad R^3u_R\to\frac{P_0}{r^2}.
\end{align*}

In all three cases, writing $\lambda=3-m$ for $m=0,1,2$, we have on fixed annuli $|a(x)|\leq CR^{-\lambda}$ on $M_R$ and away from the axis,
\begin{align*}
    R^\lambda u_R\to u_0=\frac{P_m(y)}{r^2}-\frac16\Delta_yP_m.
\end{align*}
Note that $P_m\ne0$ unless $m=0$.

Let us now look near the axis. Since $r^2u_0\to P_m(y)$ as $r\to0$, arguing as in \eqref{e:leafblowup}, for any $y_R\to y \ne 0$ we get
\begin{align}\label{e:inftyleaf}
    R^{\lambda/3}(M_R-(0,y_R))\to H_{P_m(y)}\times\RR^k.
\end{align}
Indeed $r^2u_0\to P_m(y)$ at $(0,y)$. Taking $d=R^{-\lambda}$, $r=td^{1/3}$ and $y_c=y_R+d^{1/3}z$ in \eqref{e:codimphase} and letting $R\to\infty$ and then $\delta\to0$, we get on any limit in \eqref{e:inftyleaf}
\begin{align*}
    |a(x)-P_m(y)|\leq C_A/t\quad\text{on }|x|=t
\end{align*}
for $t$ sufficiently large, uniformly in $z\in\RR^k$. Letting $t\to\infty$ in \eqref{e:codimmax} gives $a(x)=P_m(y)$ on the limit. By constancy and multiplicity one for $r$ large we get \eqref{e:inftyleaf}. In particular, as in \eqref{e:axisphase},
\begin{align*}
    R^\lambda a(x_R)\to P_m(y)\quad\text{if }(x_R,y_R)\in M_R,\quad (x_R,y_R)\to(0,y).
\end{align*}
This follows from \eqref{e:inftyleaf} if $R^{\lambda/3}|x_R|$ is bounded and from \eqref{e:codimphase} if $R^{\lambda/3}|x_R|\to\infty$.

As in the proof of \eqref{e:codimmax}, we have
\begin{align*}
    \max_{M\cap\overline B_R}a=\max_{M\cap\partial B_R}a,\quad \min_{M\cap\overline B_R}a=\min_{M\cap\partial B_R}a.
\end{align*}
Indeed a strict inequality for the maximum still holds for $a(x-q)$ with $|q|$ sufficiently small. As in \eqref{e:codimmax} we may choose $q$ so that the maximum $c$ is nonzero. By the strong maximum principle \cite{SW89}, $\spt M$ contains the component of $(q+H_c)\times\RR^k$ in $B_R$ through the contact point, which reaches $\partial B_R$, a contradiction. Similarly for the minimum.

For $m=0$, $r^2u_0=P_0$. Thus by the above and \eqref{e:leaferror} away from the axis,
\begin{align*}
    \sup_{M\cap\partial B_R}|a(x)-P_0|
    =\sup_{M_R\cap\partial B_1}|R^3a(x)-P_0|\to0.
\end{align*}
Letting $R\to\infty$ gives $a\equiv P_0$. Thus by constancy and multiplicity one at infinity, $M=H_{P_0}\times\RR^k$, proving (i).

For $m=1,2$, take $0<|y|<1$ with $P_m(y)\ne0$. Since $H_{P_m(y)}\cap C=\emptyset$, by \eqref{e:inftyleaf},
\begin{align*}
    \sup_{M\cap B_R}\dist(Y,\cC)\geq cR^{1-\frac\lambda3}
    =cR^{\frac m3}.
\end{align*}
On the other hand, recall that $\dist(x,C)^3\leq |x|^2\dist(x,C) \leq C|a(x)|$. Thus by the maximum principle as above,
\begin{align*}
    \sup_{M\cap B_R}\dist(Y,\cC)^3 &\leq C \max_{M\cap\partial B_R}|a(x)|\\
    &=CR^3\max_{M_R\cap\partial B_1}|a(x)| \leq C_MR^m,
\end{align*}
proving (ii) and (iii). As the distance is bounded in (i) and translations do not affect the growth rates, the three cases are mutually exclusive.

Finally let $d=R^{-\lambda}$. By \eqref{e:codimC2} and the estimate near the axis in Lemma \ref{l:codimdrop},
\begin{align*}
    \int_{B_1\setminus B_{1/Q}}(\dist^2(Y,\cC)+|Y^\perp|^2)d\mu_{M_R} \leq Cd^{7/3}+Cd^2\int_{A_0d^{1/3}}^1(r^{-4}+r^{-6})r^6dr\leq C'd^2.
\end{align*}
Before translation this holds with $d=R^{-1}$ since the translation on $M_R$ is $O(R^{-1})$. Summing over the inner and outer annuli respectively gives
\begin{align*}
    \int_{B_1}\dist^2(Y,\cC)d\mu_{M_R}(Y)&\leq C_MR^{-n-2}+C_MR^{-2}\sum_{j\geq0}Q^{-nj},\\
    \Theta_\cC-\Theta_M(R)&\leq C_MR^{-2}\sum_{j\geq0}Q^{-2j}.
\end{align*}
After translation, by \eqref{e:highertilt}, $R^\lambda |Y^\perp|\to |u_0-\rho\partial_\rho u_0|=\lambda |u_0|$ away from the axis. Multiplying the above annular estimate by $R^{2\lambda}$, the part with $r<\ep$ is bounded by $C(d^{1/3}+\ep)$. The contribution from $B_{Q^{j+1}}\setminus B_{Q^j}$ in the monotonicity formula is bounded by $CQ^{-2\lambda j}$. Thus letting $R\to\infty$ and then $\ep\to0$, we get
\begin{align}\label{e:inftydensity}
    \lim_{R\to\infty}R^{2\lambda}(\Theta_\cC-\Theta_M(R))
    =\frac{\lambda^2}{\omega_n}\int_{\cC\setminus B_1}\frac{u_0^2}{\rho^{n+2}}d\mu_\cC
    =\frac{\lambda}{2\omega_n}\int_\Sigma u_0^2.
\end{align}
\end{proof}

\begin{Rem}\label{r:inftyexamples}
All three cases occur for $C=C_{3,3}$. Let $k=1$. If $M$ is a smooth entire minimal graph $y = f(x)$, then $\partial_y u_R$ cannot vanish since the vertical direction is nowhere tangent to $M$. Thus $P_2(y)= c y^2$ with $c \ne 0$ is impossible, since $R\partial_y u_R\to 2 c y/r^2$ changes sign. As $H_a \times \RR$ is not a graph over $\RR^8$, the Bombieri-De Giorgi-Giusti graph \cite{BDG69} gives (ii). See Simon \cite{S87} for exterior minimal graphs and Yipeng Wang \cite{YW26} for the uniqueness of this entire graph up to translation, dilation and reflection. On the other hand the example of Halavati-Spolaor \cite{HaSp26}*{Theorem 1.2} has exactly one singularity and is even in $y$. A product $H_a \times \RR$ is either smooth or singular along a line. Moreover, the translation in $\RR^8$ above preserves the symmetry in $y$, so that $P_1 = 0$. This gives (iii). Taking products with $\RR^{k-1}$ gives the examples for all $k$.
\end{Rem}

\appendix
\section{Graph estimates}\label{a:Lemma proof}
Let us prove Lemma \ref{l:graph-C2} in this appendix for completeness. The proof is essentially given in \cite{Sz26}*{Proposition 6.5}
\begin{Lem}[Graph estimates (Lemma \ref{l:graph-C2})]
    There exists $Q_0,C_0,d_0>0$ such that if for a minimal hypersurface $M$ in $B_{2Q}$ with $0\in M$, $\mu_M(B_{Q})\leq \frac{3}{2}\mu_{C\times \RR^k}(B_{Q})$ and  $|a(x)|\leq d<d_0$ in  $M\cap (B_{Q}\setminus B_{\frac{1}{Q^2}})$ for $Q>Q_0$, then over $\Omega=(C\times \RR^k)\cap (B_{\frac{Q}{2}}\setminus B_{\frac{2}{Q^2}})\cap\{r>(10\cdot C_0d)^{\frac{1}{3}}\}$, $M$ can be written as graph of a function $u$ satisfying \begin{align}
        Lu+Q(u)&=0,\\
      \label{e:u-C2}  |u|+r|\na u|+r^2|\na^2 u|&\leq C_0dr^{-2},\\
        |Q(u)|&\leq C_0d^2r^{-7}.
    \end{align}

\end{Lem}
\begin{proof}
   Let us prove by contradiction. Assume that there are $M_i$ such that  $|a(x)|\leq d_i<\frac{1}{i}$ in  $M_i\cap (B_{Q_i}\setminus B_{\frac{1}{Q_i^2}})$, where $Q_i>i$, but the estimates fail for constant $C_{0,i}>i$. From the Allard compactness of stationary varifolds with bounded mass \cite{A72}, we have that a subsequence of $M_i$ converges to $C\times \RR^k$ as varifolds. Without loss of generality, we assume that $M_i$ converges to $C\times \RR^k$ as varifolds. Also from \cite{A72}, we know that the convergence can be upgraded to $C^{1,\alpha}$ and then to $C^\infty$ on $(C\setminus\{0\})\times \RR^k$. Thus $M_i$ can be written as the graph  of  a function $u_i$ over  $(B_{R_i}\setminus B_{\frac{1}{R_i}})\cap (C\times \RR^k)\cap \{r\geq r_i\}$, where $r_i\to 0$, $R_i\to\infty$ and $u_i\to 0$ in $C^\infty_{\text{loc}}((C\setminus\{0\})\times \RR^k)$. 

Since we know that $|a(x)|\leq d_i<\frac{1}{i}$ on $M_i\cap (B_{Q_i}\setminus B_{\frac{1}{Q_i^2}})$, from \cite{Sz26}*{Proposition 3.3} we have that on $(B_{R_i}\setminus B_{\frac{1}{R_i}})\cap (C\times \RR^k)\cap \{r\geq r_i\}$, 
\begin{align}
    \label{e:u_i est} |u_i|\leq C_0d_i(r^{-2}+d_i^{\frac{1}{3}}\cdot br^{-3}+O(d_i^2r^{-8})).
\end{align}
Furthermore, we note that  the domain of $u_i$ and the estimate  \eqref{e:u_i est} can be extended to $$\Omega_i=(C\times \RR^k)\cap (B_{\frac{Q_i}{2}}\setminus B_{\frac{2}{Q_i^2}})\cap\{r>(10\cdot id_i)^{\frac{1}{3}}\}.$$ Let us prove it by contradiction.  After rescaling $M_i$ by a factor $\frac{1}{\sqrt{|x_i|^2+|y_i|^2}}=\rho_i^{-1}$, where $(x_i,y_i)$ is where graphicality fails and $\frac{d_i^\frac{1}{3}}{\rho_i}\leq \frac{d_i^{\frac{1}{3}}}{|x_i|}\to 0$. Thus the limit is $C\times \RR^k$ as $\frac{d_i^\frac{1}{3}}{\rho_i}\to 0$ and $\frac{1}{\sqrt{|x_i|^2+|y_i|^2}}(x_i,y_i)$ converges to $(x_\infty,y_\infty)\in S^{7+k}$. If $x_\infty\neq \mathbf{0} $, the volume bound, Allard regularity and that $C\times \RR^k$ is smooth near $(x_\infty,y_\infty)$, the convergence can be upgraded to smooth convergence, and in particular contradicts with the failure of graphicality. If $x_\infty=\mathbf{0}$, then we can rescale $M_i-(0,y_i)$ by $|x_i|^{-1}$. And as in this case, $\frac{|x_i|}{\sqrt{|x_i|^2+|y_i|^2}}\to 0$, we have that the limit is also $C\times\RR^k$ while upto a subsequence $\frac{1}{|x_i|}((x_i,y_i)-(0,y_i))\to (\tilde{x}_\infty,0)\in S^7\times \{0\}$ where $C\times \RR^k$ is smooth. So non-graphicality around $(x_i,y_i)$ also contradicts with the Allard regularity, which implies that  $u_i$'s domain extends to $\Omega_i$ and the estimates \eqref{e:u_i est} holds.

Thus we know that for ${E}_{i}:=\frac{u_i}{d_i}$, 
\begin{align}\label{e:vi-c0-est}
    |{E}_{i}|=|\frac{u_i}{d_i}|\leq  C_0r^{-2}.
\end{align}
The following is essentially the same as in the proof of \cite{Sz26}*{Proposition 6.5}. Since $u_i$ corresponds to a minimal hypersurface, we have 
\begin{align}
    L_{C\times \RR^k}u_i+Q(u_i)=0,
\end{align}where $Q$ corresponds to the higher order non-linear term in the equation for minimal graph and from the calculation in \cite{S81}*{(2.14)} we have
\begin{align}
    \label{e:Q-exp}
    |Q(u)|\leq C(\frac{|u|}{r}+|\na u|)(|\na^2 u|+\frac{|\na u|}{r}+\frac{|u|}{r^2}).
\end{align}

And from \eqref{e:u_i est}, rescaling by factor $r^{-1}$ and interior estimates \cite{GT01}*{Theorem 6.2}, we can upgrade the $C^0$ estimate to $C^2$ estimate as 
\begin{align}
    \label{e:u_i-C2-est} |u_i|+r|\na u_i|+r^2|\na^2{u_i|}\leq C_0d_i(r^{-2}+d_i^{\frac{1}{3}}\cdot br^{-3}+O(d_i^2r^{-8})).
\end{align}
Thus by \eqref{e:Q-exp}, we have
\begin{align}
    \label{e:Q-est}
    |Q(u_i)|\leq C_0d_i^2r^{-7}.
\end{align}
But this is a contradiction with the assumption.
\end{proof}

\section{Barrier Arguments}\label{a:barrier}

In this section we will prove Proposition \ref{p:boundary-behavior}, which is essentially proved in \cite{Sz26}*{Proposition 5.6}.

\begin{Pro}[Proposition \ref{p:boundary-behavior}, cf. \cite{Sz26}*{Proposition 5.6}]
   Given a sequence of minimal hypersurfaces $M_i$ satisfying the assumptions of Lemma \ref{l:graph-C2} with $|a(x)|<d_i\to 0$, then upto taking a subsequence, we have for some $Lv=0$ with $|v|\leq C_0r^{-2}$
    \begin{align}
        \frac{u_i}{d_i}&\to v\text{ in $C_{\text{loc}}^\infty((C\times \RR^k)\cap (B_{\frac{Q}{2}}\setminus B_{\frac{2}{Q^2}}))$}\cap\{r\neq 0\}.
    \end{align}
    And we have 
    \begin{enumerate}
        \item If $v=0$, then 
        \begin{align}
            \sup_{M_i\cap (B_\frac{Q}{3}\setminus B_{\frac{3}{Q^2}})}|a(X)|=o(d_i)
        \end{align}
        \item  If $v=\Phi_P,$ where
$    \Phi_P(r,\theta,y)=\frac{P(y)}{r^2}-\frac{1}{6}\Delta_yP,$ and $P$ is a homogeneous cubic polynomial in $\RR^k$.
Then for any $y_i\to y_0\in (\{0\}\times\RR^k)\cap (B_\frac{Q}{3}\setminus B_{\frac{3}{Q^2}})$ we have 
\begin{align}
    d_i^{-\frac{1}{3}}(M_i-(0,y_i))\to H_{P(y_0)}\times \RR^k \text{ as varifolds}.
\end{align}
 \end{enumerate}
 \end{Pro}

To prove this Proposition, we aim to establish the Barrier hypersurface to control the behavior of minimal hypersurfaces. This is a direct application of \cite{Sz26}*{Proposition 7.4}. Let us firstly modify the \cite{Sz26}*{Proposition 7.3} using \cite{Sz26}*{Proposition 5.8} to work for more general $f$ which might change signs.
 \begin{Pro}[Barrier Construction \cite{Sz26}*{Proposition 5.8, Proposition 7.3}]
     Let us consider the Simons Cone $C(S^3\times S^3)$ and denote the Hardt-Simon smoothing as $H$. Given a $C^2$-function $f:\Omega\to \RR$, where $\Omega\subset\RR^k$. Then there is a $C_f>0$ and $r_0,\ep_0>0$ depending on the upper bound of the $C^2$ norm of $f$, such for $0<\ep<\ep_0$, $X$ is defined to be the graph of $-C_f\ep|f(y)|^3F_0-\ep F_1$ over $\ep^{\frac{1}{3}}f(y)^3H$ in the $\{y\}\times \RR^8$ slice, for $r<r_0$ and $y\in \Omega$, where here $F_0,F_1$ is functions defined in \cite{Sz26}*{Lemma 5.7}. Then $X$ has negative mean curvature, except at $\{y=y_0,r=0\}$ where $f(y_0)=0$. At these points the tangent cone of $X$ is the graph of $-\ep r$ over $\RR^k\times C$. In  particular, if a minimal hypersurface lies on the negative side of $X$, then it cannot touch $X$ at an interior point.
 \end{Pro}

\begin{proof}
All the arguments of     \cite{Sz26}*{Proposition 5.8} go through after replacing $\frac{d^2}{dx^2}$ with $\Delta$ on $\RR^k$. The last step is the same as \cite{ES24}*{Lemma 2.4}. 
\end{proof}

Then let us translate Sz{\'e}kelyhidi's barrier arguments using $a(x)$. Note that the characterization using $a$ should be equivalent to Hausdorff distance.  
\begin{Pro}[cf. \cite{Sz26}*{Proposition 5.6}]\label{p:non-concentration}
    Given any $K>1$ and $\gamma\in(0,1)$, there exists $r_0,d_0$ depending on $k,K,\gamma$ such that for a minimal hypersurface $M$ in $B_1$ with 
    \begin{align}
      |a(x)|\leq d<d_0,\, \forall (x,y)\in M\cap (B_1\setminus \overline{B_{\frac{1}{2}}}),
    \end{align}
    and \begin{align}
        h_-(y)\leq a(x)\leq h_+(y),\,\, \forall (x,y)\in M\cap (B_1\setminus \overline{B_{\frac{1}{2}}})\cap \{r= r_0\}
    \end{align}
    where $r=|x|$, $h_+,h_-\in C^2(B_1^k)$ and $\|h_-\|_{C^2}+\|h_+\|_{C^2}\leq Kd$, then 
    \begin{align}
      h_-(y)-\gamma d\leq a(x)\leq   h_+(y)+\gamma d,\,\, \forall (x,y)\in M\cap (B_\frac{4}{5}\setminus \overline{B_{\frac{3}{5}}})\cap \{r\leq r_0\}.
    \end{align}
\end{Pro}

\begin{proof}
    This is essentially the first part of the proof of \cite{Sz26}*{Proposition 5.6}, where \cite{Sz26}*{Proposition 5.8} and \cite{Sz26}*{Proposition 5.10} are used in constructing barrier. The only difference is that we replace $\delta y^3$ with $h_+(y)$ or $h_-(y)$, which is a trivial change as we did not use any property of $\delta y^3$ except it has $C^2$ control.

More precisely, given any $p=(x_0,y_0)\in M\cap (B_\frac{4}{5}\setminus \overline{B_{\frac{3}{5}}})\cap \{r\leq r_0\}$, let us take $\chi_{y_0}=0$ near $y_0$, $\chi_{y_0}=1$ near $\partial B_\frac{1}{20}(y_0)$ and similar as in \cite{Sz26}*{Proposition 5.6}, $\sigma_\gamma:\RR\to\RR$ is a smoothing of $s^{\frac{1}{9}}$ such that
\begin{align}
    |\sigma_\gamma(s)^9-s|\leq \frac{\gamma}{8}.
\end{align}
For example, $\frac{s}{(s^2+(\frac{\gamma}{16})^2)^{\frac{4}{9}}}$ would work. Then use Proposition \ref{p:non-concentration} with 
\begin{align}\label{e:barrier}
    f_{t,y_0}^+(y)=\sigma_\gamma(\frac{h_+(y)}{d}+\frac{\gamma}{2}+(K+2)\chi_{y_0}(y)+t),\,\,t\in[0,K+2]
\end{align}
and denote the graph of $-C_f d\cdot|f_{t,y_0}^+(y)|^3F_0-d\cdot F_1$ over $d^{\frac{1}{3}}f_{t,y_0}^+(y)^3\cdot H_1$ as $X_{t,y_0}^+$. Then from \cite{Sz26}*{Proposition 5.10} with $c=\frac{\gamma}{8}$, $\ep=d$ and choosing the corresponding $r_0$ gives us that on $\{r\leq r_0\}$, $X_{t,y_0}^+$ lies between $(d(f_{t,y_0}^+(y))^9-cd)^{\frac{1}{3}}\cdot H_1$ and $(d(f_{t,y_0}^+(y))^9+cd)^{\frac{1}{3}}\cdot H_1$. That is 
\begin{align}
    |a|_{X_{t,y_0}^+}-d\cdot (f_{t,y_0}^+(y))^9|\leq \frac{\gamma d}{8}.
\end{align}
Combining with the definition of \eqref{e:barrier}
 and that $\sigma_\gamma$ is the smoothing of $s^{\frac{1}{9}}$, we have 
 \begin{align}
     |a|_{X_{t,y_0}^+}-[{h_+(y)}+d(\frac{\gamma}{2}+(K+2)\chi_{y_0}(y)+t)]|\leq \frac{\gamma d}{4}.
 \end{align}

Then in particular we know that on $\{r<r_0\}\times \partial B_\frac{1}{20}(y_0)$, $a|_{X_{t,y_0}^+}>{h_+(y)}+d(\frac{\gamma}{4}+(K+2)+t)$ and on $\{r=r_0\}\times  B_\frac{1}{20}(y_0)$, $a|_{X_{t,y_0}^+}>{h_+(y)}+\frac{\gamma d}{4}>h_+(y)$. So we know that $X_{t,y_0}^+$ indeed lies above $\partial(M\cap (\{r<r_0\}\times B_\frac{1}{20}(y_0)))$ for all $t$. And since  $$a|_{X_{K+2,y_0}^+}>-Kd+d(\frac{\gamma}{2}+K+2)-\frac{\gamma d}{4}>d$$ indeed form an upper barrier for $M\cap (\{r<r_0\}\times B_\frac{1}{20}(y_0))$, from Proposition \ref{p:non-concentration} we can decrease $t$ from  $K+2$ to $0$ and it will always lies above $M\cap (\{r<r_0\}\times B_\frac{1}{20}(y_0))$ as it does on $\partial(M\cap (\{r<r_0\}\times B_\frac{1}{20}(y_0)))$ and cannot touch $M$ in an interior point , as they are barriers. Thus in particular at $(x_0,y_0)$ we know 
\begin{align}
    a(x_0)\leq h(y_0)+\frac{\gamma\cdot 3 d}{4},\,\,(x_0,y_0)\in M\cap (B_\frac{4}{5}\setminus \overline{B_{\frac{3}{5}}})\cap \{r\leq r_0\}
\end{align}
As $(x_0,y_0)$ are arbitrary in  $M\cap (B_\frac{4}{5}\setminus \overline{B_{\frac{3}{5}}})\cap \{r\leq r_0\}$ and the lower barrier is completely the same, we get 
 \begin{align}
      h_-(y)-\gamma d\leq a(x)\leq   h_+(y)+\gamma d,\,\, \forall (x,y)\in M\cap (B_\frac{4}{5}\setminus \overline{B_{\frac{3}{5}}})\cap \{r\leq r_0\}.
    \end{align}

\end{proof}

Now we are ready to give a proof of Proposition \ref{p:boundary-behavior}.
\begin{proof}(of Proposition \ref{p:boundary-behavior})

Let us firstly prove the existence of $v$. Since from \eqref{e:vi-c0-est} we have that $\frac{u_i}{d_i}$ is $C_0$ bounded away from the axis, similar as in \cite{Sz26}*{Proposition 6.5}, by interior estimates, compactness, \eqref{e:vi-c0-est}   and \eqref{e:Q-est}, upto a subsequence ${E}_{i}$ converges $C_{\text{loc}}^\infty$ in $(C\setminus \{0\})\times \RR$ to $v$ satisfying 
\begin{align}\label{e:v-est}
    L_{C\times \RR^k}v=0,\,\,|v|\leq C_0r^{-2}.
\end{align}

Let us then prove the Proposition if $v=0$. Since  by using a rescaling of Proposition \ref{p:non-concentration} and  choosing $\gamma_k=\frac{1}{k}$, combining with that $h_+$ and $h_-$ can be chosen to be $o(d_i)$ once fixed any fixed $r_k$ depending on $k$ by $v=0$, we could conclude that  $|a(x)|\leq (\frac{1}{k}+o(1))d_i $  on $(x,y)\in M_i\cap (B_{\frac{Q}{3}}\setminus \overline{B_{\frac{3}{Q^2}}})$. But since $k$ is arbitrary, by sending $k\to\infty$ we get  \begin{align}
            \sup_{M_i\cap (B_\frac{Q}{3}\setminus B_{\frac{3}{Q^2}})}|a(X)|=o(d_i).
        \end{align}
Finally let us prove the Proposition in the case that  $v=\Phi_P,$ where
$    \Phi_P(r,\theta,y)= \Phi_P(r,y)=\frac{P(y)}{r^2}-\frac{1}{6}\Delta_yP,$ and $P$ is a homogeneous cubic polynomial in $\RR^k$. As $\frac{u_i}{d_i}$ converges to $\Phi_P(r,y)$ in $C_{\text{loc}}^\infty((C\setminus\{0\})\times \RR)$. Since $a=a(d_i\cdot\Phi_P(r_0,y)\nu+r_0v)$, where $|v|=1$ and $v\in C$, satisfies $a=0$ or
\begin{align}
    \frac{d_i}{a^{\frac{1}{3}}}\cdot\Phi_P(r_0,y)\nu+\frac{r_0}{a^{\frac{1}{3}}}v\in H_1.
\end{align}

Thus  from  \cite{Sz26}*{Proposition 3.3}, 
\begin{align}
      \frac{d_i}{a^{\frac{1}{3}}}\cdot \Phi_P(r_0,y)=(\frac{r_0}{a^{\frac{1}{3}}})^{-2}+b(\frac{r_0}{a^{\frac{1}{3}}})^{-3}+O((\frac{r_0}{a^{\frac{1}{3}}})^{-8}),
\end{align}
and thus $ r_0^2\cdot\Phi_P(r_0,y)=\frac{a}{d_i}(1+b\frac{(\frac{a}{d_i})^{\frac{1}{3}}}{(\frac{r_0}{d_i^{\frac{1}{3}}})}+O((\frac{(\frac{a}{d_i})^{\frac{1}{3}}}{(\frac{r_0}{d_i^{\frac{1}{3}}})})^8))$. So we have
\begin{align}
    \frac{a}{d_i}=(P(y)-\frac{r_0^2}{6}\Delta_yP)+O(\frac{d_i^{\frac{1}{3}}}{r_0})=P(y)+O(r_0^2+\frac{d_i^{\frac{1}{3}}}{r_0}),
\end{align}
which in particular also holds when $a=0$.

This implies that we can choose $h_+$ and $h_-$ as   $d_i({P(y)}\pm O(r_0^2+\frac{d_i^{\frac{1}{3}}}{r_0}))$ in {Proposition \ref{p:non-concentration}} and $d=d_i$. Thus from {Proposition \ref{p:non-concentration}},  we can get
\begin{align}
         d_i({P(y)}-C (r_0^2+\frac{d_i^{\frac{1}{3}}}{r_0})-\gamma)\leq a(x)\leq    d_i({P(y)}+C (r_0^2+\frac{d_i^{\frac{1}{3}}}{r_0})+\gamma),\,\,\\ \notag \forall (x,y)\in M_i\cap (B_\frac{4}{5}\setminus \overline{B_{\frac{3}{5}}})\cap \{r\leq r_0\}.
    \end{align}
So after rescaling $M_i$ around $(0,y_i)$ by a factor $d_i^{-\frac{1}{3}}$, where $|y_i|\in (\frac{3}{5}+\ep_0,\frac{4}{5}-\ep_0)$ and $y_i\to y_0$. Also  denote
\begin{align}
    \tilde{M}_{i,y_i}=\frac{M_i-(0,y_i)}{{d_i^{\frac{1}{3}}}}
\end{align} and we can get that 
\begin{align}
      {P(y_i+d_i^{\frac{1}{3}}y)}-C (r_0^2+\frac{d_i^{\frac{1}{3}}}{r_0})-\gamma\leq a(x)\leq   {P(y_i+d_i^{\frac{1}{3}}y)}+C (r_0^2+\frac{d_i^{\frac{1}{3}}}{r_0})+\gamma,\\ \notag\,\, \forall (x,y)\in \tilde{M}_{i,y_i}\cap (B_{\ep_0d_i^{-\frac{1}{3}}})\cap \{r\leq d_i^{-\frac{1}{3}}r_0\}.
    \end{align}
Since $d_i\to 0$, $y_i\to y_0$ and we can then take $\gamma,r_0\to 0$ from $C_{\text{loc}}^\infty$ convergence and {Proposition \ref{p:non-concentration}}, we can get 
\begin{align}
 \tilde{M}_{i,y_i}\cap (B_{\ep_0d_i^{-\frac{1}{3}}})\to H_{\lambda{P(y_0)}}\times \RR\,\,\text{as varifolds}.
\end{align}
From Allard regularity, we know that the convergence can be upgraded to $C^{\infty}$ convergence.

\end{proof}

\end{document}